\documentclass[english]{article}
\usepackage{lmodern}

\usepackage[T1]{fontenc}
\usepackage[utf8]{inputenc}
\usepackage{dsfont}
\usepackage[a4paper]{geometry}
\usepackage{babel}
\usepackage{amsmath}
\usepackage{mathtools}
\usepackage{mleftright}
\mleftright
\usepackage{amsthm}
\usepackage{amssymb}
\usepackage{etoolbox}
\usepackage{needspace}
\BeforeBeginEnvironment{prop}{\Needspace{5\baselineskip}}
\BeforeBeginEnvironment{cor}{\Needspace{5\baselineskip}}
\BeforeBeginEnvironment{lem}{\Needspace{5\baselineskip}}
\usepackage{setspace}
\usepackage{titling}
\usepackage[protrusion=true,expansion=true,tracking=false,kerning=true]{microtype}
\usepackage{enumitem}
\setlist{topsep=3pt plus 1pt,itemsep=2pt plus 1pt,parsep=0pt}
\usepackage{natbib}
\usepackage{caption}
\usepackage{booktabs}
\usepackage{xcolor}
\definecolor{linkblue}{RGB}{15,60,165}
\definecolor{thmnavy}{RGB}{15,50,100}
\definecolor{epiblue}{RGB}{40,85,145}
\newcommand{\epifont}{\fontfamily{EBGaramond-LF}\selectfont}
\definecolor{boxframe}{HTML}{1F6FA2}
\definecolor{boxfill}{HTML}{F2F7FB}
\definecolor{remframe}{HTML}{2F6F4F}
\definecolor{remfill}{HTML}{F1F7F3}
\usepackage{tikz}
\usepackage{graphicx}
\allowdisplaybreaks
\newcommand{\air}{\setlength{\abovedisplayskip}{11.5pt plus 2pt minus 3.5pt}\setlength{\belowdisplayskip}{11.5pt plus 2pt minus 3.5pt}\setlength{\abovedisplayshortskip}{11.5pt plus 2pt minus 3.5pt}\setlength{\belowdisplayshortskip}{11.5pt plus 2pt minus 3.5pt}}
\usepackage[unicode=true,bookmarks=true,breaklinks=false,pdfborder={0 0 0},colorlinks=true,pagebackref=true]{hyperref}
\hypersetup{pdftitle={Convex order under a tail envelope},pdfauthor={El Mahdi Khribch and Badr-Eddine Ch\'erief-Abdellatif},linkcolor=linkblue,citecolor=linkblue,urlcolor=linkblue}
\renewcommand*{\backref}[1]{}
\renewcommand*{\backrefalt}[4]{\ifcase #1 \or \small (cited on page~#2)\else \small (cited on pages~#2)\fi}

\makeatletter
\AtBeginEnvironment{proof}{\setlength{\parskip}{0.3\baselineskip plus 2pt minus 1pt}}
\renewenvironment{proof}[1][\proofname]{\par
  \ifdim\lastskip<\medskipamount\removelastskip\medskip\fi
  \pushQED{\qed}%
  \normalfont\topsep\z@\partopsep\z@\relax
  \trivlist
  \item[\hskip\labelsep\bfseries\color{thmnavy}#1\@addpunct{.}]\ignorespaces
}{%
  \popQED\endtrivlist\@endpefalse
}
\makeatother

\newcommand{\remheadcolor}{thmnavy}
\newtheoremstyle{navyplain}{\topsep}{\topsep}{\itshape}{0pt}{\bfseries\color{thmnavy}}{.}{5pt plus 1pt minus 1pt}{\thmname{#1}\thmnumber{ #2}\thmnote{ {\normalfont\color{black}(#3)}}}
\newtheoremstyle{remstyle}{\topsep}{\topsep}{\normalfont}{0pt}{\bfseries\color{\remheadcolor}}{.}{5pt plus 1pt minus 1pt}{\thmname{#1}\thmnumber{ #2}\thmnote{ {\normalfont\color{black}(#3)}}}
\theoremstyle{navyplain}
\newtheorem{thm}{Theorem}
\newtheorem{prop}{Proposition}
\newtheorem{lem}{Lemma}
\newtheorem{cor}{Corollary}
\theoremstyle{remstyle}
\newtheorem{dfn}{Definition}
\newtheorem{example}{Example}
\newtheorem{remark}{Remark}

\newcommand{\diff}{\mathrm{d}}
\newcommand{\E}{\mathbb{E}}
\newcommand{\Prob}{\mathbb{P}}
\newcommand{\R}{\mathbb{R}}
\newcommand{\one}{\mathds{1}}
\newcommand{\lecx}{\preceq_{\mathrm{cx}}}
\newcommand{\lest}{\preceq_{\mathrm{st}}}
\newcommand{\cls}{\mathcal{C}}
\newcommand{\Up}{M}
\newcommand{\Upflat}{\widetilde{M}}
\newcommand{\SL}{\pi}
\newcommand{\Ebar}{\overline{\E}}
\newcommand{\Wone}{\mathcal{W}_1}
\newcommand{\Fone}{\mathcal{F}_1}
\newcommand{\reg}{\operatorname{reg}}

\newcommand{\Lip}{\operatorname{Lip}}

\usepackage[most]{tcolorbox}
\tcbset{tailbox/.style={enhanced,sharp corners,frame hidden,boxrule=0pt,boxsep=0pt,
  grow to left by=11pt,grow to right by=11pt,left=11pt,right=11pt,top=7pt,bottom=7pt,
  before skip=9pt plus 2pt,after skip=9pt plus 2pt}}
\newtcolorbox{mainbox}{tailbox,breakable=false,colback=boxfill,borderline west={1pt}{0pt}{boxframe}}
\newtcolorbox{defbox}{tailbox,breakable=false,colback=boxfill,borderline west={1pt}{0pt}{boxframe}}
\newtcolorbox{remarkbox}{tailbox,breakable=false,colframe=remframe,colback=remfill,before upper={\renewcommand{\remheadcolor}{remframe}}}

\title{Convex order under a tail envelope}
\author{%
  El Mahdi Khribch\textsuperscript{1,2,$*$}\qquad
  Badr-Eddine Ch\'erief-Abdellatif\textsuperscript{2,3,$\dagger$}
  \\[6pt]
  {\small\textsuperscript{1}Laboratoire de Math\'ematiques d'Orsay, Universit\'e Paris-Saclay}
  \\
  {\small\textsuperscript{2}LPSM, Sorbonne Universit\'e, Universit\'e Paris Cit\'e}
  \\
  {\small\textsuperscript{3}CNRS}%
}
\date{\today}

\begin{document}
\maketitle
\vspace{-14pt}
\begingroup
\renewcommand{\thefootnote}{\fnsymbol{footnote}}
\footnotetext[1]{\href{mailto:el-mahdi.khribch@universite-paris-saclay.fr}{\texttt{el-mahdi.khribch@universite-paris-saclay.fr}}}
\footnotetext[2]{\href{mailto:badr-eddine.cherief-abdellatif@cnrs.fr}{\texttt{badr-eddine.cherief-abdellatif@cnrs.fr}}}
\endgroup

\begin{abstract}
\looseness=-1 Sub-Gaussian and sub-exponential random variables can be defined by a bound on their two-sided tail, used to bound expectations of convex losses, one loss at a time. A comparison with a single law in the convex order bounds all of them at once, and recent work identifies the smallest multiple of a Gaussian or a Laplace law that dominates these classes. We consider an arbitrary tail bound instead, for instance an estimated one: the class of centered random variables $X$ with $\Prob(|X| > t) \le \eta(t)$ for every $t \ge 0$, where the envelope $\eta$ is a given integrable function. We show that this class has a least upper bound in the convex order, the symmetric law $M$ with $\Prob(|M| > t) = 2(\eta(t) \wedge \rho)$, where the split level $\rho$ is such that $\eta \wedge \rho$ has half the integral of $\eta$. Under an integrability condition, the largest expectation of a convex loss over the class, its upper expectation, is the minimum of a convex function of one variable. Over convex $1$-Lipschitz losses, the largest error of replacing the class by its least upper bound is the area of the envelope above $2\rho$, which is also the Wasserstein distance from that law to the class. The least upper bound and the upper expectations of convex Lipschitz losses depend on the envelope in a Lipschitz way, with sharp constants. An explicit element of the class maximizes $\E[e^{\beta X}]$ for all $\beta > 0$, which gives the sharp Chernoff exponent for sums of independent elements. For sums with vector coefficients, the least upper bound gives a contraction principle that does not require symmetric coefficients and extends to suprema of Lipschitz contractions.
\end{abstract}


% epigraph begin
\vspace{8pt}
\begin{center}
\begin{minipage}{0.94\textwidth}
\centering\epifont\itshape\normalsize\color{epiblue}
His eyes are staring, his mouth is open, his wings are spread. [\dots] But a storm is blowing from Paradise [\dots] This storm irresistibly propels him into the future to which his back is turned, while the pile of debris before him grows skyward. This storm is what we call progress.\\[2pt]
\upshape\scshape\small\color{thmnavy} Walter Benjamin, \emph{Theses on the Philosophy of History}, IX, tr.\ H.\ Zohn
\end{minipage}
\end{center}
\vspace{8pt}
% epigraph end

\section{Introduction}
\label{sec:intro}

A tail bound is often all that is known about a centered random variable. It is what a sub-Gaussian or a sub-Gamma assumption gives, and it is also what can be estimated from data: for a centered random variable $X$ and a nonincreasing function $\eta$,
\begin{align}
    \Prob(|X| > t) \le \eta(t) \qquad \text{for every } t \ge 0 .
    \notag
\end{align}
\looseness=-1 The sub-Gaussian and sub-Gamma classes of \citet[Theorems 2.1 and 2.3]{boucheron2013concentration}, and the sub-exponential class of \citet[Proposition 2.7.1]{vershynin2018high}, have equivalent formulations of this form, up to universal constant factors. What one needs from such a bound is rarely the tail itself. It is the expectation of a convex function of $X$: an absolute or an exponential moment, the stop-loss transform $\E\left[(X - t)_+\right]$ at a threshold $t$, or one particular loss, with a bound that holds uniformly over the centered $X$ that satisfy the tail bound.

The tail bound does not give these expectations directly, and each loss has to be bounded separately. Integrating it gives, for $t \ge 0$,
\begin{align}
    \E[X^2] &= \int_0^\infty 2s\,\Prob(|X| > s)\,\diff s \le \int_0^\infty 2s\,\eta(s)\,\diff s,
    \label{eq:introsq} \\
    \E\left[(X - t)_+\right] &\le \int_t^\infty \Prob(|X| > s)\,\diff s \le \int_t^\infty \eta(s)\,\diff s .
    \label{eq:intro}
\end{align}
The first bound is an equality when the two-sided tail of $X$ is $\eta$. The second is not sharp in general: at $t = 0$, a centered $X$ has $\E[X_+] = \E\left[|X|\right]/2$, which is at most half of the bound, and for the envelopes defined below this half is attained, see Section~\ref{sec:lub}. The tail bound controls the mass at each distance from the origin, and centering constrains how it is shared between the two half-lines; the bound \eqref{eq:intro} ignores the centering.

A comparison with a single law in the convex order replaces these separate computations: it bounds every convex loss at once \citep{shaked2007stochastic}. For integrable $X$ and $Z$, $X \lecx Z$ when
\begin{align}
    \E[f(X)] \le \E[f(Z)]
    \qquad \text{for every convex } f \colon \R \to \R,
    \label{eq:cx}
\end{align}
both sides being well defined in $(-\infty, \infty]$, since a convex $f$ lies above an affine function, which is integrable under $X$ and $Z$. Taking $f(x) = x$ and $f(x) = -x$ gives $\E[X] = \E[Z]$. A remarkable result of \citet{vanhandel2025subgaussian}, deduced from a comparison principle of \citet[Corollary 2]{liu2025lifting}, shows that a random vector $X$ in $\R^n$ with
\begin{align}
    \E[X] = 0
    \qquad \text{and} \qquad
    \Prob\bigl(|\langle v, X \rangle| > t\bigr) \le 2e^{-t^2/2}
    \quad \text{for every unit vector } v \in \R^n \text{ and every } t \ge 0
    \notag
\end{align}
\looseness=-1 is dominated by $cG$, where $G$ is a standard Gaussian vector in $\R^n$ and $c$ is a constant independent of the dimension: $\E[f(X)] \le \E[f(cG)]$ for every convex function $f$ on $\R^n$. By Strassen's theorem, this domination is equivalent to a coupling with $X = c\,\E[G \mid X]$ \citep[Corollary 1.2]{vanhandel2025subgaussian}. For $1$-homogeneous convex functions, it follows from the majorizing measure theorem of \citet{talagrand1987regularity}, see \citet[Theorem 2.10.11]{talagrand2021upper}. See also \citet{song2026short} for a short proof under the moment generating function definition of sub-Gaussian vectors, and \citet{hua2026talagrand} for the structure of the laws dominated by a standard Gaussian vector.

\looseness=-1 In dimension one, the least constant is known for several classes. Under the Gaussian tail bound it is identified by \citet[Theorem 1]{davispower2026sharp}, who also treat the exponential tail bound $2e^{-t}$, with a multiple of the Laplace law as dominating law (their Theorem 16). \citet[Theorem 1]{zhang2026sharpmgf} identifies it when the moment generating function of $X$ is bounded by that of a standard Gaussian variable, a condition that implies the Gaussian tail bound (Section~\ref{sec:discussion}). \citet{khribch2026subgamma} determine the least multiples of the Laplace law that dominate the sub-exponential and sub-Gamma classes defined through the moment generating function. In each of these works, the dominating law is fixed in advance, Gaussian or Laplace. Only Section 3 of \citet{davispower2026sharp}, a step toward their two theorems, is written for a general continuous tail bound. Fixing the law has a cost: for the centered variables with the Gaussian tail bound, the largest second moment is $\approx 3.386$, whereas the least multiple of a standard Gaussian variable that dominates them has second moment $\approx 5.334$, see Table~\ref{tab:classical}.

A natural question is thus what happens when the only information is an arbitrary tail bound, for instance one estimated from data. Let $\eta$ be an \emph{envelope}, a nonincreasing right-continuous function on $[0,\infty)$ with values in $[0,1]$ and positive finite integral
\begin{align}
    \mu \coloneqq \int_0^\infty \eta(t)\,\diff t \in (0,\infty),
    \label{eq:mass}
\end{align}
and consider its class
\begin{align}
    \cls(\eta)
    \coloneqq \Bigl\{ X \colon \E[X] = 0
    \ \text{ and } \
    \Prob(|X| > t) \le \eta(t)
    \ \text{ for every } t \ge 0 \Bigr\},
    \label{eq:class}
\end{align}
where $X \in \cls(\eta)$ means that the law of $X$ belongs to the class. Is there a random variable larger than every element of this class in the convex order? If so, is there a smallest one, what is it, and how far is it from the class? For a given convex loss, what is the largest value of its expectation over the class? The last question arises in actuarial science \citep{denuit2005actuarial}, option pricing \citep{lo1987semi} and distributionally robust optimization \citep{delage2010distributionally, esfahani2018data}, where one loss is evaluated under partial information on the law. A law that dominates the class does not answer it. For instance, the right side of \eqref{eq:introsq}, when finite, is the largest second moment over the class, and every law that dominates the class has a larger one unless $\eta$ is rectangular, equal to $\gamma\,\one\left(t < T\right)$ for some constants $\gamma$ and $T$, see Section~\ref{sec:price}. In this paper we answer these questions for every envelope.

\looseness=-1 Each of these questions has a counterpart in another literature, which makes the answer of wider interest. Indeed, a least upper bound is a supremum in the lattice of the convex order \citep{kertz1992stochastic}, and a law that Brownian motion can reach from every element of the class \citep{obloj2004skorokhod}. The largest expectation of one loss is the worst case of distributionally robust optimization and of option pricing, and \citet{mao2026model} study its gap with the value at the supremum of the class, in robust risk evaluation, under the name of model aggregation. The distance between the class and its upper bound is a Wasserstein distance \citep{gozlan2017kantorovich, alfonsi2020sampling}, and, for sums, the contraction principle of probability in Banach spaces looks for the same comparison law \citep{ledoux1991probability}.

Integrability is not part of the definition \eqref{eq:class}, but every element is integrable: by Tonelli's theorem,
\begin{align}
    \E\left[|X|\right] = \int_0^\infty \Prob(|X| > t)\,\diff t \le \mu .
    \label{eq:intmass}
\end{align}
The finiteness of $\mu$ is needed for an upper bound to exist, since otherwise the symmetric laws with two-sided tails $\eta\,\one\left(t < n\right)$, $n \ge 1$, are elements with unbounded absolute means. Right-continuity and values in $[0,1]$ are no restriction: $\eta$ and $t \mapsto 1 \wedge \eta(t+)$ define the same class.

The answers are expressed through the split level $\rho$, defined by the condition that the clipped envelope $\eta \wedge \rho$ has integral $\mu/2$, the largest value of $\E[X_+]$ over the class:
\begin{align}
    \int_0^\infty \bigl(\eta(t) \wedge \rho\bigr)\,\diff t = \frac{\mu}{2};
    \label{eq:split}
\end{align}
this level exists and is unique, see Section~\ref{sec:lub}. We denote by $\Up$ the symmetric law with two-sided tail
\begin{align}
    \Prob(|\Up| > t) = 2\bigl(\eta(t) \wedge \rho\bigr),
    \qquad t \ge 0,
    \label{eq:upsilon}
\end{align}
see Definition~\ref{dfn:split}.

In fact, the law of an element $X$ of the class is determined by two choices. The first is its two-sided tail $t \mapsto \Prob(|X| > t)$, which can be any two-sided tail below $\eta$. The second is the conditional law of the sign of $X$ given $|X|$, under the constraint that the mean vanishes. The expectation of an even loss, such as the second moment, depends on the first choice only, while the stop-loss transform depends on both. For a given convex loss, the results below show that the first choice can be taken equal to the envelope, and that the signs are then chosen by a median rule.

\paragraph{Our results.} The first two questions have the same answer: the law $\Up$ of \eqref{eq:upsilon} is the least upper bound of the class in the convex order (Theorem~\ref{thm:lub}). By the theorem of \citet{strassen1965existence} recalled in \eqref{eq:strassen}, this means that every element of the class is, in law, a conditional expectation of $\Up$, and that no smaller law has this property. At every threshold, the stop-loss transform of $\Up$ is the largest over the class, and it is attained by one of two elements, $X^\star$ and $-X^\star$, the extremal elements of Proposition~\ref{prop:witnesses}: the right tail of $X^\star$ is the clipped envelope $\eta \wedge \rho$, and its left tail is the remainder $(\eta - \rho)_+$. The law $\Up$ belongs to the class if and only if the envelope is rectangular (Proposition~\ref{prop:rectangle}). The envelope itself matters because every element of the class is dominated in the convex order by a full element, one whose two-sided tail is the envelope (Proposition~\ref{prop:spread}), through an explicit martingale coupling and the conditional Jensen inequality.

The third question is about one loss at a time. For a convex loss that satisfies the integrability condition of Section~\ref{sec:value}, the largest expectation over the class, which we call the upper expectation, is the minimum of a convex function of one real variable, and it is attained by a full element whose signs follow a median rule (Theorem~\ref{thm:value}). For a hinge $(x - t)_+$, one of the two extremal elements is a maximizer (Corollary~\ref{cor:scores}), whereas for some convex losses neither of them is (Example~\ref{ex:threeradii}). This is why $\Up$, which gives the right stop-loss transform at every threshold, does not in general give the right expectation of every loss, and why the error made by replacing the class with $\Up$ is worth measuring. It is the integral $\Delta_\eta$ of the part of the envelope above $2\rho$: the largest amount by which the expectation of a convex $1$-Lipschitz loss under $\Up$ exceeds its upper expectation, and the Wasserstein distance from $\Up$ to the class (Theorem~\ref{thm:price}). It is also the smallest regret over the elements $Y$ of the class, where the regret of $Y$ is the largest difference, over the same losses, between the upper expectation of a loss and its expectation under $Y$. This error vanishes if and only if the envelope is rectangular (Corollary~\ref{cor:zeroprice}). The theorem is a counterpart, for the class of an envelope, of the weak-transport duality between Wasserstein projections in the convex order and convex $1$-Lipschitz losses \citep{gozlan2017kantorovich, alfonsi2020sampling}, see Section~\ref{sec:price}. Since an envelope is often estimated, we also show that $\Up$ and the upper expectations of convex Lipschitz losses are Lipschitz functions of the envelope for the $L^1$ distance (Theorem~\ref{thm:stability}), with the sharp constants $3$ for the least upper bound in Wasserstein distance and $2$ for the upper expectations of convex $1$-Lipschitz losses.

The last part says what the comparison gives. When the tail bound is $c$ times the two-sided tail of a symmetric law $B$, the benchmark, every element of the class is dominated by $(2c \vee 1)B$ (Corollary~\ref{cor:dilation}), and no smaller factor is valid for every symmetric benchmark (Proposition~\ref{prop:sharp}). Example~\ref{ex:classical} recovers, as lower bounds, the constants of \citet[Theorems 1 and 16]{davispower2026sharp} for the Gaussian and exponential envelopes through $\Up$ and the tangent line \eqref{eq:tangentline} of their argument. For sums of independent elements, the extremal element $X^\star$ maximizes $\E[e^{\beta X}]$ for every $\beta > 0$ over the class (Proposition~\ref{prop:mgf}), which gives the Chernoff bound with the sharp exponent, the Cramér transform of $X^\star$ (Corollary~\ref{cor:sums}), and the least upper bound of such sums is described in Proposition~\ref{prop:sumlub}. For sums with vector coefficients, $\Up$ gives a contraction principle for centered coefficients that avoids symmetrization (Corollary~\ref{cor:contraction}) and extends to suprema of Lipschitz contractions (Corollary~\ref{cor:lipschitz}); its gain over the factor $2$ depends on the envelope, and is largest for small tail ratios (Corollary~\ref{cor:benchform} and Proposition~\ref{prop:normfactor}).

\paragraph{Related work.} \looseness=-1 Our questions and our answers connect with a range of literatures and fields, which shed light on our findings and on why they matter. In fact, least upper bounds belong to the lattice structure of the convex order on the line, which goes back to \citet{kertz1992stochastic}, with complete lattices in \citet{kertz2000complete}; see also \citet{muller2006stochastic} and \citet{nendel2020note}. In this structure, a family of laws with a common mean that is bounded above in the convex order has a least upper bound, whose stop-loss transform is the pointwise supremum of theirs \citep[Proposition 3.9]{brueckerhoff2022shadow}. For the class of an envelope, Proposition~\ref{prop:witnesses} gives this supremum for every envelope. Section 3 of \citet{davispower2026sharp} contains the corresponding stop-loss bound on $[0,\infty)$ for continuous envelopes, as a tool for the Gaussian and the exponential envelopes. The least upper bound, the upper expectation of a convex loss and their consequences are not treated there for a general envelope. The same order has a Brownian description. In the language of the Skorokhod embedding problem, a centered law has the potential function $t \mapsto -\E\left[|X - t|\right] = -2\SL_X(t) - t$, with the stop-loss transform of \eqref{eq:stoploss}. The convex order of centered laws is then the reverse order of their potentials, and the potential of $\Up$ is the lower envelope of the potentials of the elements of the class. In this language, $X \lecx Z$ means that Brownian motion started with the law of $X$ can be stopped with the law of $Z$ by a stopping time for which the stopped process is uniformly integrable \citep[Proposition 8.1]{obloj2004skorokhod}. The criterion for the stopped laws of a general Markov process goes back to \citet{rost1971stopping}. Theorem~\ref{thm:lub} identifies the smallest law, in the convex order, that Brownian motion can reach from every element of the class by such a stopping time. The tangent line \eqref{eq:tangentline} is a step of the construction of \citet{chacon1976one}, which stops Brownian motion when it leaves successive intervals.

\looseness=-1 For sums, probability in Banach spaces offers the contraction principle, which turns a tail domination into a comparison of convex functionals for symmetric variables \citep[Lemma 4.6]{ledoux1991probability}, and symmetrization reduces centered variables to symmetric ones at the cost of a factor $2$ \citep[Lemma 6.3]{ledoux1991probability}. For a single real variable, the two give the factor $2(c \vee 1)$ of Section~\ref{sec:bench}.

In robust risk evaluation, \citet{mao2026model} distinguish the largest value of a risk measure over a set of laws from its value at the supremum of the set in a stochastic order, an approach they call model aggregation. In their terms, $\Up$ is the aggregate of the class for the increasing convex order \citep[Proposition 1(b)]{mao2026model}, and Theorem~\ref{thm:price} measures the difference between the two approaches over convex $1$-Lipschitz losses. In model-independent pricing, the price of a payoff that depends on the path is bounded over the martingale models with given marginal laws, through Skorokhod embeddings for an option on the maximum of the path and a given law at the final date \citep{hobson1998robust}, and through martingale transport for payoffs that depend on finitely many dates, with given laws at these dates \citep{beiglbock2013model}. Theorem~\ref{thm:value} solves the problem with one date, when the information is a zero mean and a tail envelope. Its first formula is a superhedging duality. For every $\lambda$, the function $h_\lambda(r) \coloneqq \max\{f(r) - \lambda r, f(-r) + \lambda r\}$ is even and convex, hence nondecreasing on $[0,\infty)$, and $f(x) \le \lambda x + h_\lambda(|x|)$. Since $\E[X] = 0$ and $|X|$ has a tail at most $\eta$, that of the radius $R$ of the envelope, this gives $\E[f(X)] \le \E[h_\lambda(R)]$ for every element $X$. In these terms, $\Up$ is the law that gives the lowest price to every convex payoff among the laws that dominate the class, and Theorem~\ref{thm:price} measures how much its prices of convex $1$-Lipschitz payoffs exceed their largest prices over the class.

In robust statistics, upper expectations over sets of laws defined by $2$-alternating capacities are Choquet integrals \citep{huber1973minimax}. Without the centering, the tail bound defines such a capacity, a possibility measure of imprecise probability \citep{troffaes2013connection}, and $\E[h_\lambda(R)]$ is its Choquet integral at $f(x) - \lambda x$. The median rule of Theorem~\ref{thm:value} is built on an optimal multiplier $\lambda$ of the mean constraint; for bands of distribution functions without it, see \citet{utkin2009computing}.

\looseness=-1 In actuarial science, sharp bounds on the stop-loss transform under moment, range and shape information are classical: the bound for a given mean and variance on the whole line is due to \citet{bowers1969upper}, as recalled by \citet[p.~229]{hurlimann2008extremal}, and \citet{devylder1982analytical} treat a given range, unimodal laws and symmetric laws. For a given mean, variance and range, \citet{hurlimann1996improved} turns the sharp bound into a law, the stop-loss ordered maximal distribution, whose stop-loss transform is the bound. On the whole line, for mean $0$ and variance $\sigma^2$, the maximal law and its stop-loss transform are
{\air%
\begin{align}
    \Prob(Z \le x) = \frac12\biggl(1 + \frac{x}{\sqrt{\sigma^2 + x^2}}\biggr),
    \qquad
    \SL_Z(t) = \frac{\sqrt{\sigma^2 + t^2} - t}{2},
    \qquad x, t \in \R,
    \notag
\end{align}}%
see \citet[Chapter IV, (3.12)]{hurlimann2008extremal} for $\sigma = 1$. This law is the mean--variance aggregate of \citet[Proposition 4]{mao2026model}, and the bound appears, for nonnegative variables, in the solution that \citet{bertsimas2002relation} attribute to \citet{scarf1958minmax}. Theorem~\ref{thm:lub} and Proposition~\ref{prop:witnesses} give the sharp bound and the maximal law when the information is a zero mean and a tail envelope, and two elements then attain the bound, each at every threshold of a half-line.

\paragraph{Outline of the paper.} Section~\ref{sec:main} states the main results, Section~\ref{sec:discussion} puts them in perspective and lists open directions, and Appendices~\ref{sec:prooftransforms} to~\ref{sec:proofsums} contain the proofs.

\paragraph{Notation.} For real $x$ and $y$, $x \wedge y$ and $x \vee y$ are the minimum and the maximum, $x_+$ and $x_-$ the positive and the negative parts of $x$, and $\one\left(A\right)$ the indicator of a set or an event $A$:
\begin{align}
    x_+ \coloneqq x \vee 0,
    \qquad
    x_- \coloneqq (-x) \vee 0,
    \qquad
    \one\left(A\right) \coloneqq 1 \ \text{ if } A \text{ holds, and } 0 \text{ otherwise}.
    \notag
\end{align}
For an integrable real random variable $X$, the stop-loss transform, named after its use in actuarial science \citep{muller2002comparison, denuit2005actuarial}, is
\begin{align}
    \SL_X(t) \coloneqq \E\left[(X - t)_+\right], \qquad t \in \R .
    \label{eq:stoploss}
\end{align}
The right tail $t \mapsto \Prob(X > t)$ of $X$ is its survival function, and $t \mapsto \Prob(|X| > t)$ its two-sided tail; both are right-continuous. The law of $X$ is symmetric when $X$ and $-X$ have the same law, in other words when $\Prob(X > t) = \Prob(X < -t)$ for every $t \in \R$. We write $X' \sim X$ when $X'$ has the law of $X$. By a slight abuse of language, a random variable may stand for its law, in particular for the radius $R$, the least upper bound $\Up$, the extremal element $X^\star$ and the symmetric full element $S$ defined below. Numerical values are rounded to three decimals, and $\approx$ marks a rounded value. The radius of the envelope is a nonnegative random variable $R$ with $\Prob(R > t) = \eta(t)$ for every $t \ge 0$, whose law is unique; by Tonelli's theorem, as in \eqref{eq:intmass}, $\E[R] = \mu$. For a function $f$ on $\R$, the Lipschitz constant and the class of convex $1$-Lipschitz functions are
{\air%
\begin{align}
    \Lip(f) \coloneqq \sup_{x \ne y} \frac{|f(x) - f(y)|}{|x - y|},
    \qquad
    \Fone \coloneqq \bigl\{ f \colon \R \to \R \ \text{ convex with } \ \Lip(f) \le 1 \bigr\}.
    \notag
\end{align}}%

\section{Main results}
\label{sec:main}

\subsection{Convex order and stop-loss transforms}
\label{sec:prelim}

For integrable $X$ and $Z$, the convex order \eqref{eq:cx} reduces to a comparison of means and of the stop-loss transforms \eqref{eq:stoploss} at every threshold:
\begin{align}
    X \lecx Z
    \quad \text{if and only if} \quad
    \E[X] = \E[Z]
    \ \text{ and } \
    \SL_X(t) \le \SL_Z(t) \ \text{ for every } t \in \R,
    \label{eq:slcriterion}
\end{align}
see \citet[(3.A.5)--(3.A.7) and Theorem 3.A.1]{shaked2007stochastic}, or \citet[Proposition 4]{davispower2026sharp} for the same criterion stated for integrable laws. Its proof uses the fact that every convex function is a limit of positive combinations of the hinges $(x - t)_+$ and of the function $-x$ \citep[p.~110]{shaked2007stochastic}; Lemma~\ref{lem:hinges} in Appendix~\ref{sec:prooftransforms} gives an exact form, with the hinges $(x - t)_+$ and $(t - x)_+$.

The convex order also has a probabilistic form: for integrable $X$ and $Z$, $X \lecx Z$ if and only if there are $X' \sim X$ and $Z' \sim Z$ on a common probability space with
\begin{align}
    \E[Z' \mid X'] = X',
    \label{eq:strassen}
\end{align}
see \citet[Theorem 8]{strassen1965existence} and \citet[Theorem 3.A.4]{shaked2007stochastic}. Sufficiency is the conditional Jensen inequality, and necessity is Strassen's theorem. So $X \lecx Z$ means that $X$ is, in law, an average of $Z$. The next lemma lists basic properties of the transforms.

\begin{lem}[Basic properties of the transforms]
\label{lem:calculus}
Let $X$ be an integrable real random variable. Then $\SL_X$ is nonnegative, nonincreasing and convex, with right derivative $-\Prob(X > t)$ at every $t \in \R$, and
{\air%
\begin{align}
    \SL_X(t) = \int_t^\infty \Prob(X > s)\,\diff s,
    \qquad
    \SL_{\kappa X}(t) = \kappa\,\SL_X(t/\kappa),
    \qquad t \in \R, \ \kappa > 0.
    \label{eq:layercake}
\end{align}}%
If moreover $\E[X] = 0$, then, for every $u \in \R$ and $t \in \R$,
\begin{align}
    \SL_X(-u) = u + \SL_{-X}(u),
    \qquad
    \E\left[|X - t|\right] = 2\SL_X(t) + t.
    \label{eq:reflect}
\end{align}
If $Z$ is an integrable real random variable with a symmetric law, then $\E[Z] = 0$, $\SL_{-Z} = \SL_Z$, and
\begin{align}
    \E\left[(|Z| - t)_+\right] = 2\SL_Z(t),
    \qquad t \ge 0.
    \label{eq:symm}
\end{align}
The first identity in \eqref{eq:layercake} also holds, with both sides in $[0, \infty]$, for every real random variable $X$.
\end{lem}

Lemma~\ref{lem:calculus} shows, by \eqref{eq:reflect}, that the transforms on the two half-lines determine each other, and that the transform at $t$ gives the expected absolute loss $\E\left[|X - t|\right]$.

On integrable laws, $\lecx$ is a partial order: if $X \lecx Z$ and $Z \lecx X$, then $\SL_X = \SL_Z$ by \eqref{eq:slcriterion}, and $X \sim Z$, since the right derivatives of the two transforms coincide by Lemma~\ref{lem:calculus}. An integrable $Z$ is an upper bound of a set $\mathcal{A}$ of integrable laws when $X \lecx Z$ for every $X \in \mathcal{A}$, and a least upper bound, or supremum, when moreover $Z \lecx Z'$ for every upper bound $Z'$. A least upper bound is unique when it exists, and it is the convex supremum of \citet[Definition 3.8]{brueckerhoff2022shadow}.

\subsection{The least upper bound of the class}
\label{sec:lub}

The stop-loss transform of an element is an area under its right tail, by \eqref{eq:layercake}. The right tail $p(t) \coloneqq \Prob(X > t)$, $t \ge 0$, of an element $X$ of the class is nonincreasing with $p \le \eta$, and, by \eqref{eq:layercake} at $t = 0$ and $\E[X] = 0$,
{\air%
\begin{align}
    \int_0^\infty p(t)\,\diff t = \E[X_+] = \E[X_-] = \frac{\E\left[|X|\right]}{2} \le \frac{\mu}{2}.
    \label{eq:halfmass}
\end{align}}%

\begin{defbox}
\begin{dfn}[Split level and the law $\Up$]
\label{dfn:split}
Let $\eta$ be an envelope with integral $\mu$, see \eqref{eq:mass}. Its \emph{split level} is the unique $\rho \in (0,1/2]$ that satisfies \eqref{eq:split}, and $\Up$ is the symmetric law with two-sided tail \eqref{eq:upsilon}.
\end{dfn}
\end{defbox}

\begin{figure}[t]
\centering
\includegraphics[width=\textwidth]{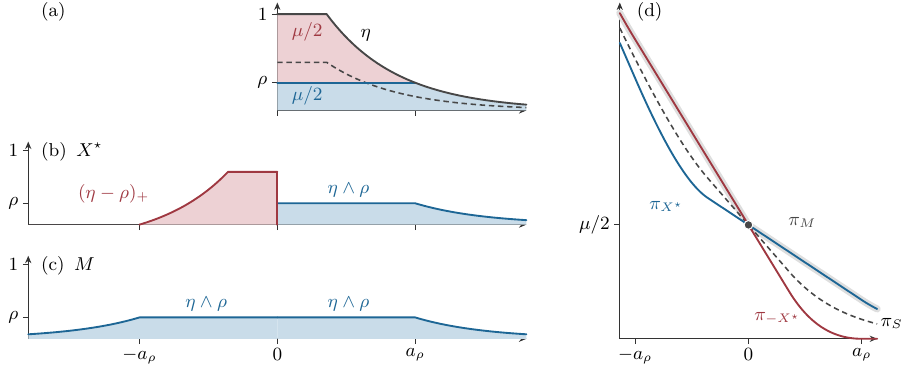}
\caption{The least upper bound, for the exponential envelope \eqref{eq:expenv}. (a) The split level $\rho$ cuts the envelope $\eta$ into two regions of area $\mu/2$, the clipped envelope $\eta \wedge \rho$ and the remainder $(\eta - \rho)_+$. The right tail $\eta/2$ of the symmetric full element $S$ (dashed) has the same area, and no more area beyond any threshold. (b) The extremal element $X^\star$ has the clipped envelope as its right tail and the remainder, moved to the negative half-line, as its left tail; it is centered since the two areas are equal. (c) The least upper bound $\Up$ has the clipped envelope as its tail on both half-lines. (d) The stop-loss transform of $\Up$ is the pointwise maximum of those of $X^\star$ and $-X^\star$, and that of $S$ lies below it (dashed).}
\label{fig:envelope}
\end{figure}

The split level is defined by an area rather than by a crossing point, so it exists for every envelope, including those with jumps or constant parts and the rectangular ones, see Appendix~\ref{sec:prooflub}; by \eqref{eq:split}, $\E\left[|\Up|\right] = \mu$. We denote by $a_\rho$ the point where the envelope $\eta$ crosses the level $\rho$:
\begin{align}
    a_\rho \coloneqq \inf\{t \ge 0 \colon \eta(t) \le \rho\} .
    \notag
\end{align}
When $\eta(a_\rho) = \rho$, for instance when $\eta$ is continuous, the condition \eqref{eq:split} says that the radii larger than $a_\rho$, of probability $\rho$, carry half of the mean $\mu$ of the radius $R$. In quantile terms, $\Up$ has the quantile function of $R$ above the level $1 - \rho$, its mirror image below $\rho$, and the value $0$ in between. Figure~\ref{fig:envelope} shows these objects for the exponential envelope
\begin{align}
    \eta(t) = 1 \wedge 2e^{-t}, \qquad t \ge 0,
    \label{eq:expenv}
\end{align}
the clipped envelope $\eta \wedge \rho$ in panel (a) and the tails of $\Up$ in panel (c). The next theorem identifies the least upper bound of the class.

\begin{mainbox}
\begin{thm}[The least upper bound]
\label{thm:lub}
Let $\eta$ be an envelope with split level $\rho$, and let $\Up$ be the law of Definition~\ref{dfn:split}. Then
\begin{align}
    X \lecx \Up \qquad \text{for every } X \in \cls(\eta),
    \label{eq:lub1}
\end{align}
and, for every integrable $Z$ such that $X \lecx Z$ for every $X \in \cls(\eta)$,
\begin{align}
    \Up \lecx Z.
    \label{eq:lub2}
\end{align}
Moreover, the stop-loss transform of $\Up$ satisfies
{\air%
\begin{align}
    \SL_\Up(t) = \int_t^\infty \bigl(\eta(s) \wedge \rho\bigr)\,\diff s, \qquad t \ge 0.
    \notag
\end{align}}%
\end{thm}
\end{mainbox}

Theorem~\ref{thm:lub} shows that $\Up$ is the smallest law that dominates the class. Its proof compares areas under right tails, as the proof of \citet[Lemma 8]{davispower2026sharp} does for continuous envelopes; the two cases below do not need continuity. By \eqref{eq:slcriterion}, the domination \eqref{eq:lub1} reduces to $\SL_X \le \SL_\Up$. For $t \ge 0$, by \eqref{eq:layercake} and the last claim of the theorem, $\SL_X(t)$ and $\SL_\Up(t)$ are the areas beyond $t$ under the right tail $p$ of \eqref{eq:halfmass} and under the clipped envelope $\eta \wedge \rho$.

The comparison depends on whether $p(t)$ is below $\rho$. If $p(t) \le \rho$, then $p$ lies below $\eta \wedge \rho$ beyond $t$, since $p$ is nonincreasing and below $\eta$. If $p(t) > \rho$, then $p \ge \eta \wedge \rho$ on $[0, t]$, so the area under $p$ on $[0, t]$ is at least that under $\eta \wedge \rho$. The total area under $p$ is at most $\mu/2$ by \eqref{eq:halfmass}, which is the total area under $\eta \wedge \rho$ by \eqref{eq:split}, so the area under $p$ beyond $t$ is at most that under $\eta \wedge \rho$. Among the right tails allowed by \eqref{eq:halfmass}, the clipped envelope has the largest area beyond every threshold, see Figure~\ref{fig:envelope}(a). For negative thresholds, one applies this to $-X$, also an element, by the first identity in \eqref{eq:reflect}; see Appendix~\ref{sec:prooflub}. The next proposition gives two elements of the class that attain $\SL_\Up$, one on each half-line.

\begin{prop}[Two extremal elements]
\label{prop:witnesses}
Let $\eta$ be an envelope with split level $\rho$, and let $X^\star$ be the law with one-sided tails
\begin{align}
    \Prob(X^\star > t) = \eta(t) \wedge \rho,
    \qquad
    \Prob(X^\star < -t) = \bigl(\eta(t) - \rho\bigr)_+,
    \qquad t \ge 0,
    \label{eq:witness}
\end{align}
and $\Prob(X^\star = 0) = 1 - \eta(0)$. Then $X^\star$ and $-X^\star$ belong to $\cls(\eta)$, their two-sided tail is $\eta$, and
\begin{align}
    \SL_{\Up}(t) = \SL_{X^\star}(t) \vee \SL_{-X^\star}(t),
    \qquad t \in \R,
    \label{eq:join}
\end{align}
with $\SL_{\Up} = \SL_{X^\star}$ on $[0,\infty)$ and $\SL_{\Up} = \SL_{-X^\star}$ on $(-\infty,0]$. Consequently, for every integrable $Z$,
\begin{align}
    X \lecx Z \ \text{ for every } X \in \cls(\eta)
    \quad \text{if and only if} \quad
    X^\star \lecx Z \ \text{ and } \ {-X^\star} \lecx Z,
    \label{eq:criterion}
\end{align}
and, if moreover the law of $Z$ is symmetric, both sides of \eqref{eq:criterion} are equivalent to $\SL_\Up(t) \le \SL_Z(t)$ for every $t \ge 0$.
\end{prop}

Proposition~\ref{prop:witnesses} gives the second half of Theorem~\ref{thm:lub}, \eqref{eq:lub2}: if $Z$ dominates the class, then $\SL_Z \ge \SL_{X^\star} \vee \SL_{-X^\star} = \SL_\Up$, see Figure~\ref{fig:envelope}(d). In the language of lattices, $\Up$ is the join of $X^\star$ and $-X^\star$ in the convex order, their least upper bound, and the join of the class.

The element $X^\star$ puts the radii larger than $a_\rho$ on the positive half-line and those smaller than $a_\rho$ on the negative one, a radius equal to $a_\rho$ being shared between the two. Its positive and negative parts both have mean $\mu/2$, the areas of the two regions of Figure~\ref{fig:envelope}(a), which is why it is centered. A hinge $(x - t)_+$ with $t \ge 0$ vanishes on the negative half-line and grows with $x$ on the positive one, so it gains from a large right tail. The right tail of $X^\star$ is the clipped envelope, and beyond $a_\rho$ it is the largest tail allowed, $\eta$, see Figure~\ref{fig:envelope}(b).

\begin{figure}[!t]
\centering
\includegraphics[width=\textwidth]{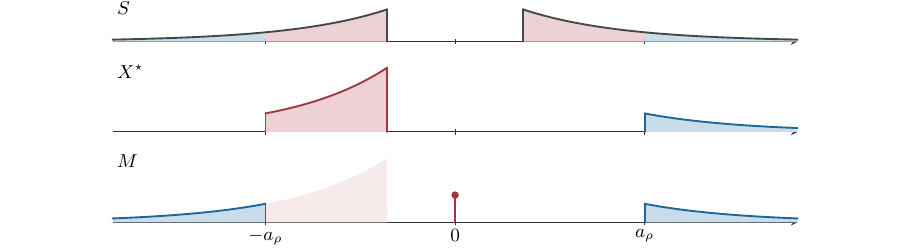}
\caption{Moving the mass, for the exponential envelope. In each panel, the mass at a distance greater than $a_\rho$ from the origin is drawn in blue, and the rest in red. Top: the density of the symmetric full element $S$. Changing the sign of its blue mass on the negative half-line and of its red mass on the positive half-line gives the extremal element $X^\star$ (middle). Bottom: the law of the least upper bound $\Up$. It is obtained from $X^\star$ by spreading its red mass, drawn in light red, with the same mean, to the origin and beyond $-a_\rho$; the atom at the origin is drawn as a bar.}
\label{fig:mass}
\end{figure}

For the exponential envelope, Figure~\ref{fig:mass} compares $X^\star$ and $\Up$ with the symmetric full element $S$, the symmetric law with two-sided tail $\eta$ (Section~\ref{sec:spread}). The law $X^\star$ is that of $S$ with its sign changed on $(-\infty, -a_\rho) \cup (0, a_\rho)$, so that the mass of $S$ on these two intervals moves to the opposite half-line. The law $\Up$ is not obtained from $S$ by changing signs: it has the right tail of $X^\star$ on both half-lines and the remaining mass $1 - 2\rho$ at the origin. Since $2(\eta \wedge \rho) > \eta$ where $0 < \eta < 2\rho$, the law $\Up$ belongs to the class only when $\eta$ takes no value in $(0, 2\rho)$; Proposition~\ref{prop:rectangle} identifies these envelopes.

\begin{prop}[Rectangular envelopes]
\label{prop:rectangle}
Let $\eta$ be an envelope with split level $\rho$, and let $\Up$ be the least upper bound of its class. The following are equivalent:
\begin{enumerate}
\item[(i)] $\Up \in \cls(\eta)$;
\item[(ii)] $\eta$ takes no value in $(0, 2\rho)$;
\item[(iii)] $\eta$ is rectangular: for some $\gamma \in (0,1]$ and $T \in (0,\infty)$,
\begin{align}
    \eta(t) = \gamma\,\one\left(t < T\right), \qquad t \ge 0.
    \label{eq:rectangle}
\end{align}
\end{enumerate}
In this case $\rho = \gamma/2$, and $\Up$ puts mass $\gamma/2$ at each of $\pm T$ and $1 - \gamma$ at $0$. If $\eta$ is not rectangular, then no $Z \in \cls(\eta)$ satisfies $X \lecx Z$ for every $X \in \cls(\eta)$.
\end{prop}

Proposition~\ref{prop:rectangle} shows that the class has a largest element only for the rectangular envelopes \eqref{eq:rectangle}. The conditions in \eqref{eq:class} then read $\E[X] = 0$, $|X| \le T$ almost surely and $\Prob(X \ne 0) \le \gamma$, and $\Up$ puts all the allowed mass at $\pm T$. For $\gamma = 1$, this is the two-point law of \citet[Theorem 3.A.24]{shaked2007stochastic}, the largest law in the convex order with a given mean and a given bounded support; Theorem~\ref{thm:lub} replaces the support constraint by a tail envelope. For every envelope the class has maximal elements, identified in Corollary~\ref{cor:maximal}.

The centering can be replaced by a prescribed mean. For a real $m$, let
\begin{align}
    \cls_m(\eta)
    \coloneqq \Bigl\{ X \colon \E[X] = m
    \ \text{ and } \
    \Prob(|X| > t) \le \eta(t)
    \ \text{ for every } t \ge 0 \Bigr\},
    \label{eq:classm}
\end{align}
so that $\cls_0(\eta) = \cls(\eta)$. The bound \eqref{eq:intmass} does not use the centering, so an element has $|m| \le \E\left[|X|\right] \le \mu$. The class is empty when $|m| > \mu$, and we assume $|m| \le \mu$. Since $\E[X_+] - \E[X_-] = m$ and $\E[X_+] + \E[X_-] \le \mu$, the two half-lines have different bounds, in place of \eqref{eq:halfmass}:
{\air%
\begin{align}
    \E[X_+] \le \frac{\mu + m}{2},
    \qquad
    \E[X_-] \le \frac{\mu - m}{2}.
    \label{eq:halfmassm}
\end{align}}%
The next proposition clips the envelope at one level on each half-line, to match these two bounds.

\begin{prop}[Prescribed mean]
\label{prop:mean}
Let $\eta$ be an envelope with integral $\mu$, and let $m \in [-\mu, \mu]$. Let $\rho_+$ and $\rho_-$ be the smallest levels in $[0,1]$ such that
{\air%
\begin{align}
    \int_0^\infty \bigl(\eta(t) \wedge \rho_+\bigr)\,\diff t = \frac{\mu + m}{2},
    \qquad
    \int_0^\infty \bigl(\eta(t) \wedge \rho_-\bigr)\,\diff t = \frac{\mu - m}{2}.
    \label{eq:splitm}
\end{align}}%
These levels exist, each equation has a unique solution when $|m| < \mu$, and $\rho_+ + \rho_- \le \eta(0)$. Let $\Up_m$ be the law with one-sided tails
\begin{align}
    \Prob(\Up_m > t) = \eta(t) \wedge \rho_+,
    \qquad
    \Prob(\Up_m < -t) = \eta(t) \wedge \rho_-,
    \qquad t \ge 0,
    \label{eq:upm}
\end{align}
and $\Prob(\Up_m = 0) = 1 - \rho_+ - \rho_-$. Then $\cls_m(\eta)$ is not empty, and $\Up_m$ is its least upper bound in the convex order: $\Up_m$ dominates every element of $\cls_m(\eta)$, and every integrable $Z$ that dominates all of them dominates $\Up_m$. Moreover, for every $t \ge 0$,
{\air%
\begin{align}
    \SL_{\Up_m}(t) = \int_t^\infty \bigl(\eta(s) \wedge \rho_+\bigr)\,\diff s,
    \qquad
    \SL_{\Up_m}(-t) = m + t + \int_t^\infty \bigl(\eta(s) \wedge \rho_-\bigr)\,\diff s.
    \label{eq:slupm}
\end{align}}%
The first value is the stop-loss transform at $t$ of the element $X_m^+$ with right tail $\eta \wedge \rho_+$ and left tail $(\eta - \rho_+)_+$. The second is the stop-loss transform at $-t$ of the element $X_m^-$ with left tail $\eta \wedge \rho_-$ and right tail $(\eta - \rho_-)_+$.
\end{prop}

Proposition~\ref{prop:mean} extends Theorem~\ref{thm:lub} and Proposition~\ref{prop:witnesses} to a prescribed mean: for $m = 0$, the two levels equal $\rho$, and $\Up_0 = \Up$, $X_0^+ = X^\star$ and $X_0^- = -X^\star$. For $m \ne 0$, the envelope is clipped at a different level on each half-line, the higher one on the side of the mean, and $\Up_m$ is not symmetric. At $m = \mu$, the levels are $\eta(0)$ and $0$, and the class contains only the law of the radius $R$, since $\E[X] = \mu \ge \E\left[|X|\right]$ forces $X \ge 0$ and equality in \eqref{eq:intmass}. The proof, in Appendix~\ref{sec:prooflub}, is that of Theorem~\ref{thm:lub} with the bounds \eqref{eq:halfmassm}. The inequality $\rho_+ + \rho_- \le \eta(0)$, which replaces $\rho \le 1/2$, ensures that \eqref{eq:upm} defines a law.

The two tails share the envelope, which is why both are clipped. With a separate bound on each tail, at most one is clipped, as the next proposition states.

\begin{prop}[Separate bounds on the two tails]
\label{prop:septails}
Let $\eta_+$ and $\eta_-$ be nonnegative, nonincreasing and right-continuous functions on $[0,\infty)$ with finite integrals $\mu_+$ and $\mu_-$ and $\eta_+(0) + \eta_-(0) \le 1$, and let $-\mu_- \le m \le \mu_+$. Among the laws with mean $m$, right tail at most $\eta_+$ and left tail at most $\eta_-$ on $[0,\infty)$, the largest in the convex order is the one with tails
\begin{align}
    \eta_+ \wedge \rho_+
    \quad \text{and} \quad
    \eta_- \wedge \rho_-,
    \qquad \text{of integrals} \qquad
    \mu_+ \wedge (\mu_- + m)
    \quad \text{and} \quad
    \mu_- \wedge (\mu_+ - m),
    \label{eq:septails}
\end{align}
with $\rho_+$ and $\rho_-$ the smallest such levels.
\end{prop}

Proposition~\ref{prop:septails} adapts Proposition~\ref{prop:mean} to two separate envelopes, and the proof is in Appendix~\ref{sec:prooflub}.

\subsection{Spreading an element to the envelope}
\label{sec:spread}

An element can be replaced by an element whose two-sided tail is the envelope without decreasing the expectation of any convex loss. For convex $f$, $r > 0$ and $x \in [-r, r]$,
{\air%
\begin{align}
    f(x) \le \frac{r + x}{2r}\,f(r) + \frac{r - x}{2r}\,f(-r),
    \label{eq:twopoint}
\end{align}}%
where the right side is the mean of $f$ under the law on $\{-r, r\}$ with mean $x$. Proposition~\ref{prop:spread} applies \eqref{eq:twopoint} to every element of the class.

\begin{prop}[Spreading to the envelope]
\label{prop:spread}
Let $\eta$ be an envelope and $X \in \cls(\eta)$. On an enlargement of the probability space there exist $R \ge 0$ with $\Prob(R > t) = \eta(t)$ for every $t \ge 0$ and $|X| \le R$ almost surely, and a random variable $Y$ with values in $\{-R, R\}$ such that
\begin{align}
    \E[Y \mid X, R] = X.
    \label{eq:spreadmean}
\end{align}
In particular $Y \in \cls(\eta)$, $\Prob(|Y| > t) = \eta(t)$ for every $t \ge 0$, and $X \lecx Y$.
\end{prop}

By Proposition~\ref{prop:spread}, for convex losses one may restrict attention to the \emph{full} elements of the class, the elements $Y$ with
\begin{align}
    \Prob(|Y| > t) = \eta(t) \qquad \text{for every } t \ge 0.
    \label{eq:full}
\end{align}

The proof in Appendix~\ref{sec:proofspread} couples $|X|$ and $R$ by a quantile transform, so that $|X| \le R$, and then replaces the point $X$ by a point $Y$ equal to $R$ with probability $(R + X)/(2R)$ and to $-R$ otherwise, as in \eqref{eq:twopoint}. The conditional Jensen inequality, illustrated in Figure~\ref{fig:spread} in the appendix, gives $X \lecx Y$. By Strassen's theorem \eqref{eq:strassen}, every pair $X \lecx Y$ admits a coupling of this kind; here it is explicit.

The symmetric full element is $S \coloneqq \xi R$, with $\xi$ uniform on $\{-1, 1\}$ and independent of $R$; the top panel of Figure~\ref{fig:mass} shows its density for the exponential envelope. The next corollary identifies the maximal elements of the class.

\begin{cor}[Maximal elements]
\label{cor:maximal}
Let $\eta$ be an envelope and $X \in \cls(\eta)$. Then $X$ is full, in the sense of \eqref{eq:full}, if and only if $X$ is maximal in $\cls(\eta)$ for the convex order: for every random variable $Z$,
\begin{align}
    Z \in \cls(\eta) \ \text{ and } \ X \lecx Z
    \quad \Longrightarrow \quad
    Z \sim X.
    \notag
\end{align}
\end{cor}

Corollary~\ref{cor:maximal} shows that the maximal elements are the full ones, and these differ only by the conditional law of the sign given the radius. We call \emph{full law} every law with two-sided tail $\eta$, centered or not. It is the law of $\xi R$, where $\xi \in \{-1,1\}$ is a random sign that may depend on $R$, and its \emph{sign rule} is the measurable function $\theta$ on $(0,\infty)$ with values in $[0,1]$ given by
\begin{align}
    \theta(r) \coloneqq \Prob(\xi = 1 \mid R = r) .
    \label{eq:signrule}
\end{align}

Since $\E[\xi \mid R] = 2\theta(R) - 1$ on $\{R > 0\}$ by \eqref{eq:signrule}, and $\E[R] = \mu$, centering reads
{\air%
\begin{align}
    \E[\xi R] = 2\,\E\left[R\,\theta(R)\right] - \mu = 0,
    \qquad \text{or} \qquad
    \E\left[R\,\theta(R)\right] = \frac{\mu}{2},
    \label{eq:budget}
\end{align}}%
and $\E\left[R\,\theta(R)\right]$ is the mean of the positive part of the full law. Let $\nu$ be the \emph{size-biased law} of $R$, the measure on $(0,\infty)$ given by
{\air%
\begin{align}
    \nu(\diff r) \coloneqq \frac{r\,\Prob(R \in \diff r)}{\mu},
    \notag
\end{align}}%
a probability measure since $\E[R] = \mu$, which weights each radius by its share of the mean $\mu$. In terms of $\nu$, the constraint \eqref{eq:budget} reads $\int \theta\,\diff\nu = 1/2$, and a sign rule that satisfies it is called \emph{centered}.

The symmetric full element $S$ has the rule $\theta \equiv 1/2$. The extremal element $X^\star$ has a rule $\theta^\star$ equal to $1$ on $(a_\rho, \infty)$ and to $0$ on $(0, a_\rho)$, as shown in Appendix~\ref{sec:proofvalue}. When the left limit $\eta(a_\rho-)$ exceeds $\eta(a_\rho)$, so that $R$ has an atom at $a_\rho$, the value $\theta^\star(a_\rho)$ is the part of this atom that $X^\star$ puts on the positive half-line, given by \eqref{eq:thetastaratom} in Appendix~\ref{sec:proofvalue}.

\subsection{The upper expectation of a convex loss}
\label{sec:value}

Let $f$ be a convex function from $\R$ to $\R$. Its \emph{upper expectation} is its largest expectation over the class,
{\air%
\begin{align}
    \Ebar_\eta f \coloneqq \sup_{X \in \cls(\eta)} \E[f(X)].
    \label{eq:ebar}
\end{align}}%
We say that $f$ is \emph{integrable at the envelope} when
\begin{align}
    \E\left[|f(R)| + |f(-R)|\right] < \infty .
    \label{eq:fint}
\end{align}
This is the case for every Lipschitz $f$, since $R$ is integrable; for $f(x) = |x|^p$ it reads $\E\left[R^p\right] < \infty$, and for $f(x) = e^{\beta x}$ it reads $\E\left[e^{|\beta| R}\right] < \infty$. Under \eqref{eq:fint}, $\E\left[|f(X)|\right] < \infty$ for every $X \in \cls(\eta)$, by \eqref{eq:fxint}. Conversely, if \eqref{eq:fint} fails, then $\Ebar_\eta f = +\infty$, since $\E[f(S)]$, the average of $\E[f(R)]$ and $\E[f(-R)]$, is then $+\infty$ for the symmetric full element $S$ of Section~\ref{sec:spread}.

\paragraph{Linearity in the sign rule.} By Proposition~\ref{prop:spread}, the supremum in \eqref{eq:ebar} may be taken over the full elements, the laws of $\xi R$ with a sign rule $\theta$ satisfying \eqref{eq:budget}. Conditioning on $R$, the full element $Y$ with sign rule $\theta$ has
\begin{align}
    \E[f(Y)] = \E[f(-R)] + \E\left[\theta(R)\bigl(f(R) - f(-R)\bigr)\right].
    \label{eq:linear}
\end{align}
The expectation \eqref{eq:linear} is affine in $\theta$, and the constraint \eqref{eq:budget} is linear in $\theta$.

\paragraph{The chord slope.} The \emph{chord slope} of $f$ is
{\air%
\begin{align}
    s_f(r) \coloneqq \frac{f(r) - f(-r)}{2r}, \qquad r > 0.
    \label{eq:score}
\end{align}}%
It is the slope of the chord of the graph of $f$ between $-r$ and $r$. Raising $\theta(r)$ by $h$ raises the conditional loss by $h\bigl(f(r) - f(-r)\bigr)$ and the conditional mean by $2rh$, so $s_f(r)$, the ratio of the two, is the gain in loss per unit of mean at radius $r$. For $f$ integrable at the envelope, the second term in \eqref{eq:linear} is $2\mu \int \theta\,s_f\,\diff\nu$, by the definitions of the chord slope and of $\nu$, see \eqref{eq:objective} in Appendix~\ref{sec:proofvalue}. The problem is to maximize $\int \theta\,s_f\,\diff\nu$ over the measurable $\theta$ with values in $[0,1]$ and $\int \theta\,\diff\nu = 1/2$. The positive signs should go to the radii with the largest chord slopes, which need not be the largest radii, and the constraint makes the threshold a median of $s_f$ under $\nu$. The next theorem states the solution.

\begin{mainbox}
\begin{thm}[The upper expectation of a convex loss]
\label{thm:value}
Let $\eta$ be an envelope with integral $\mu$, radius $R$ and size-biased law $\nu$, and let $f \colon \R \to \R$ be convex and integrable at the envelope, with chord slope $s_f$. Then $\Ebar_\eta f$ is finite and
{\air%
\begin{align}
    \Ebar_\eta f
    &= \min_{\lambda \in \R}
    \E\left[ \max\bigl\{ f(R) - \lambda R,\ f(-R) + \lambda R \bigr\} \right]
    \notag\\
    &= \frac{\E[f(R)] + \E[f(-R)]}{2}
    + \mu \min_{\lambda \in \R} \int \bigl| s_f(r) - \lambda \bigr|\,\nu(\diff r).
    \label{eq:value}
\end{align}}%
The minimizing $\lambda$ are the medians of $s_f$ under $\nu$, the $\lambda \in \R$ with $\nu\left( s_f > \lambda \right) \le 1/2$ and $\nu\left( s_f < \lambda \right) \le 1/2$. A \emph{maximizer} is an element $X$ of $\cls(\eta)$ with $\E[f(X)] = \Ebar_\eta f$. For every median $\lambda$, the full law with the median sign rule
\begin{align}
    \theta_\lambda(r) =
    \begin{cases}
        1 & \text{if } s_f(r) > \lambda, \\
        0 & \text{if } s_f(r) < \lambda, \\
        q & \text{if } s_f(r) = \lambda,
    \end{cases}
    \qquad
    q = \frac{1/2 - \nu\left( s_f > \lambda \right)}{\nu\left( s_f = \lambda \right)},
    \label{eq:medianrule}
\end{align}
with any $q \in [0,1]$ when $\nu\left( s_f = \lambda \right) = 0$, is a maximizer. A full law is a maximizer if and only if its sign rule is centered and equals $1$ on $\{s_f > \lambda\}$ and $0$ on $\{s_f < \lambda\}$ outside a $\nu$-null set.
\end{thm}
\end{mainbox}

\paragraph{The two formulas.} Theorem~\ref{thm:value} gives two formulas for $\Ebar_\eta f$. In the first, $\lambda$ is a Lagrange multiplier for \eqref{eq:budget}. The supremum \eqref{eq:ebar} is a transport problem with one linear constraint, the centering, and the first formula is its dual \citep{zaev2014monge}. At radius $r$ the positive sign gives $f(r) - \lambda r$ and the negative sign $f(-r) + \lambda r$. Under a centered rule the terms in $\lambda$ cancel in $\E[f(Y)]$, and taking the larger of the two values at every radius gives an upper bound, attained by the median rule. In the second, the identity
\begin{align}
    \theta f(r) + (1 - \theta) f(-r)
    = \frac{f(r) + f(-r)}{2} + (2\theta - 1)\, r\, s_f(r),
    \qquad \theta \in [0,1],
    \notag
\end{align}
separates the even part of $f$, the conditional loss when the two signs are equally likely, from the effect of the sign. In expectation, the first term is $\E[f(S)]$, and the second, $\mu$ times the mean absolute deviation of the chord slope about its median under $\nu$, is the gain over $S$ from choosing the signs. Four consequences follow, proved in Appendix~\ref{sec:proofvalue}.

\begin{cor}[Even losses, hinges, monotone chord slopes]
\label{cor:scores}
Let $\eta$ be an envelope and let $f \colon \R \to \R$ be convex and integrable at the envelope.
\begin{enumerate}
\item[(i)] If $f$ is even, then $s_f = 0$ and $\Ebar_\eta f = \E[f(R)]$, attained by every full element; for $p \ge 1$ with $\E\left[R^p\right] < \infty$,
\begin{align}
    \Ebar_\eta |x|^p = \E\left[R^p\right] = p\int_0^\infty t^{p-1}\eta(t)\,\diff t .
    \notag
\end{align}
\item[(ii)] If $f(x) = (x - t)_+$ with $t \ge 0$, then the chord slope
\begin{align}
    s_f(r) = \frac{(r - t)_+}{2r} = \frac{(1 - t/r)_+}{2},
    \qquad r > 0,
    \notag
\end{align}
is nondecreasing in $r$, and $X^\star$ maximizes both $(x - t)_+$ and $(t - x)_+$; for $t \le 0$, so does $-X^\star$.
\item[(iii)] More generally, if $s_f$ is nondecreasing, then $X^\star$ is a maximizer, for instance for $x_+^p$ with $p \ge 1$ and $e^{\beta x}$ with $\beta > 0$, with chord slopes $r^{p-1}/2$ and $\sinh(\beta r)/r$, when integrable at the envelope.
\item[(iv)] A maximizer need not be full. If $f(x) = (x - t)_+$ with $t \ge 0$ and $\eta(t) < \rho$, then some maximizer is not full. If $f(x) = |x|$, or $f(x) = (x - t)_+$ with $0 \le t < a_\rho$, then every maximizer is full.
\end{enumerate}
\end{cor}

Corollary~\ref{cor:scores} shows that $X^\star$ maximizes every loss with a nondecreasing chord slope. Convexity alone does not make the chord slope monotone, as the next example shows.

\begin{example}[Three radii]
\label{ex:threeradii}
Let $R$ take the values $1$, $2$ and $4$ with probabilities $4/9$, $4/9$ and $1/9$, so that $\mu = 16/9$, and let $f(x) = (x - 2)_+ + (x + 1)_+$; since $f$ vanishes on $(-\infty, -1]$, $s_f(r) = f(r)/(2r)$ for $r \ge 1$. The radii, their probabilities, the chord slopes and the size-biased weights are
\begin{align}
    \begin{array}[b]{@{}lccc@{}}
        \toprule
        r & 1 & 2 & 4 \\
        \midrule
        \Prob(R = r) & 4/9 & 4/9 & 1/9 \\
        s_f(r) & 1 & 3/4 & 7/8 \\
        \nu\left( \{r\} \right) & 1/4 & 1/2 & 1/4 \\
        \bottomrule
    \end{array}
    \notag
\end{align}
The medians of the chord slope under $\nu$ form the interval $[3/4, 7/8]$, and every median gives the same rule \eqref{eq:medianrule}, which is centered and is not a threshold on the radius:
\begin{align}
    \theta = (1, 0, 1),
    \qquad
    \E\left[R\,\theta(R)\right] = 1 \cdot \frac{4}{9} + 4 \cdot \frac{1}{9} = \frac{8}{9} = \frac{\mu}{2}.
    \notag
\end{align}
The envelope equals $1$, $5/9$ and $1/9$ on $[0,1)$, $[1,2)$ and $[2,4)$, and $0$ beyond, so $\eta \wedge u$ has integral $2u + 2/9$ for $u \in [1/9, 5/9]$, $\rho = 1/3$ and $a_\rho = 2$. The extremal element $X^\star$ has the rule $\theta^\star = (0, 1/2, 1)$, the value at $a_\rho = 2$ being $(1/3 - 1/9)/(5/9 - 1/9) = 1/2$ by \eqref{eq:thetastaratom}. The upper expectation and the values at the two extremal elements are
\begin{align}
    \Ebar_\eta f &= \frac{4}{9}\, f(1) + \frac{4}{9}\, f(-2) + \frac{1}{9}\, f(4)
    = \frac{8}{9} + 0 + \frac{7}{9} = \frac{15}{9},
    \notag \\
    \E[f(X^\star)] &= \frac{1}{9}\, f(4) + \frac{4}{9}\,\frac{f(2) + f(-2)}{2} + \frac{4}{9}\, f(-1)
    = \frac{7}{9} + \frac{6}{9} + 0 = \frac{13}{9},
    \notag \\
    \E[f(-X^\star)] &= \frac{4}{9}\, f(1) + \frac{4}{9}\,\frac{f(2) + f(-2)}{2} + \frac{1}{9}\, f(-4)
    = \frac{8}{9} + \frac{6}{9} + 0 = \frac{14}{9}.
    \notag
\end{align}
The hinge $(x - 2)_+$ has upper expectation $2/9$, attained by $X^\star$ and by the full law with the rule $\theta = (1, 0, 1)$ found above, and the hinge $(x + 1)_+$ has upper expectation $14/9$, attained by $-X^\star$. Their sum has upper expectation $15/9$, attained by neither extremal element, whose values for this sum are $13/9$ and $14/9$.
\end{example}

\begin{remark}[Computation]
\label{rem:computation}
Let $f$ be convex. For a radius with finitely many values, a maximizer of $f$ is obtained by assigning positive signs to the values in decreasing order of the chord slope until the constraint \eqref{eq:budget} is met, the last value receiving a positive sign with the probability that makes the constraint hold. The first formula in \eqref{eq:value}, at a median $\lambda$, confirms that this law attains $\Ebar_\eta f$. In practice, a general envelope can be approximated in $L^1$ by step envelopes, and, if $\Lip(f) \le K$, Theorem~\ref{thm:stability} bounds the resulting error on $\Ebar_\eta f$ by $2K$ times the $L^1$ distance between the two envelopes.
\end{remark}

\subsection{The price of one law}
\label{sec:price}

For a convex loss $f$, Theorem~\ref{thm:lub} gives $\Ebar_\eta f \le \E[f(\Up)]$, and we call the difference $\E[f(\Up)] - \Ebar_\eta f$ the \emph{gap} of $f$. Three questions are natural. What is the largest gap of a convex $1$-Lipschitz loss? What is the Wasserstein distance from $\Up$ to the class? How close to the upper expectations can an element of the class be, if it is chosen before the loss is known?

\paragraph{The Lipschitz normalization.} The class $\Fone$ fixes the scale of the losses, since the gap of $cf$ is $c$ times the gap of $f$ for $c > 0$. Its elements are integrable under every integrable law. For integrable real random variables $X$ and $Y$, the Wasserstein distance of order one is
\begin{align}
    \Wone(X, Y) \coloneqq \inf_{X' \sim X,\ Y' \sim Y} \E\left[|X' - Y'|\right],
    \notag
\end{align}
the infimum being over all pairs of random variables on a common probability space with these laws \citep{villani2009optimal}, and the expectations of the elements of $\Fone$ are controlled by it:
\begin{align}
    |f(x)| \le |f(0)| + \Lip(f)\,|x|,
    \qquad
    \bigl| \E[f(X)] - \E[f(Y)] \bigr| \le \Lip(f)\,\Wone(X, Y),
    \label{eq:lipbound}
\end{align}
the second bound being proved in Appendix~\ref{sec:proofprice}.

\begin{figure}[b]
\centering
\includegraphics[width=\textwidth]{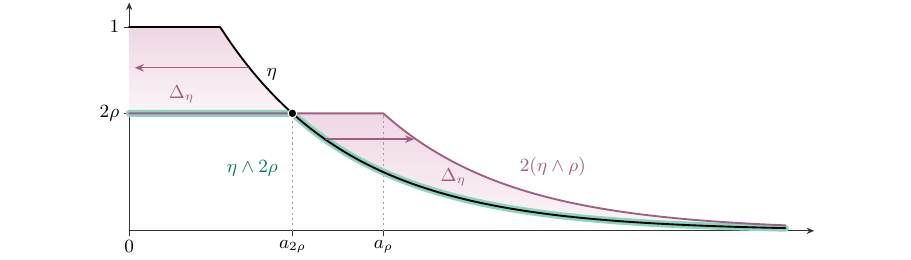}
\caption{The price of one law, for the exponential envelope. Compared with the envelope $\eta$, the two-sided tail $2(\eta \wedge \rho)$ of $\Up$ lacks the part of $\eta$ above $2\rho$, of area $\Delta_\eta$, on the left, and exceeds $\eta$ by the same area beyond $a_{2\rho}$, on the right. The horizontal arrows go from $\eta$ to this tail at a fixed level: toward the origin before $a_{2\rho}$, away from it after. The law $\Upflat$, with two-sided tail $\eta \wedge 2\rho$ (green), is an element of the class closest to $\Up$, at Wasserstein distance $\Delta_\eta$.}
\label{fig:price}
\end{figure}

The price of replacing the class by $\Up$ is the integral of the part of the envelope above twice the split level, the shaded area on the left of Figure~\ref{fig:price},
\begin{align}
    \Delta_\eta \coloneqq \int_0^\infty \bigl(\eta(t) - 2\rho\bigr)_+\,\diff t ,
    \label{eq:defect}
\end{align}
and the loss and the law that attain it in Theorem~\ref{thm:price} are defined by
\begin{align}
    a_{2\rho} \coloneqq \inf\{t \ge 0 \colon \eta(t) \le 2\rho\},
    \qquad
    g_\eta(x) \coloneqq (|x| - a_{2\rho})_+,
    \qquad
    \Prob(|\Upflat| > t) = \eta(t) \wedge 2\rho,
    \label{eq:priceobjects}
\end{align}
where $\Upflat$ is symmetric; it is an element of the class, since $\eta \wedge 2\rho \le \eta$. The third question involves the \emph{regret} of an element $Y \in \cls(\eta)$,
\begin{align}
    \reg_\eta(Y) \coloneqq \sup_{f \in \Fone} \bigl[\Ebar_\eta f - \E[f(Y)]\bigr].
    \label{eq:regret}
\end{align}
The next theorem gives the three answers.

\begin{mainbox}
\begin{thm}[The price of one law]
\label{thm:price}
Let $\eta$ be an envelope with integral $\mu$ and split level $\rho$, let $\Up$ be the law of Definition~\ref{dfn:split}, and let $\Delta_\eta$, $g_\eta$ and $\Upflat$ be given by \eqref{eq:defect} and \eqref{eq:priceobjects}. Then
\begin{align}
    \Delta_\eta
    = \max_{f \in \Fone} \bigl[\E[f(\Up)] - \Ebar_\eta f\bigr]
    = \min_{X \in \cls(\eta)} \Wone(\Up, X)
    = \min_{Y \in \cls(\eta)} \reg_\eta(Y).
    \label{eq:price}
\end{align}
The loss $g_\eta$ attains the maximum. The law $\Upflat$ attains both minima, and the symmetric full element $S$ attains the last one as well. Moreover,
{\air%
\begin{align}
    \Delta_\eta
    = \mu - \int_0^\infty \bigl(\eta \wedge 2\rho\bigr)
    = \frac12 \int_0^\infty \bigl| 2(\eta \wedge \rho) - \eta \bigr|
    = \Wone(\Up, \Upflat) = \frac12\Wone(\Up, S),
    \label{eq:deltaidentities}
\end{align}}%
and, for every $Y \in \cls(\eta)$,
{\air%
\begin{align}
    \reg_\eta(Y) = 2\sup_{t \in \R}\bigl[\SL_\Up(t) - \SL_Y(t)\bigr].
    \label{eq:regretformula}
\end{align}}%
\end{thm}
\end{mainbox}

Theorem~\ref{thm:price} shows that the three questions have the same answer, $\Delta_\eta$. This is not clear from the definitions, since the first quantity compares $\Up$ with the upper expectation of each loss, the second compares $\Up$ with each element of the class, and the third does not involve $\Up$. Figure~\ref{fig:price} shows where $\Delta_\eta$ comes from: compared with $\eta$, the two-sided tail of $\Up$ has $\Delta_\eta$ less area on $[0, a_{2\rho})$ and $\Delta_\eta$ more area beyond $a_{2\rho}$. The element $\Upflat$, with the two-sided tail of $\Up$ on $[0, a_{2\rho})$ and that of $\eta$ beyond, is at distance $\Delta_\eta$ from $\Up$, so the gap of every $f \in \Fone$ is at most $\Delta_\eta$ by \eqref{eq:lipbound}. The loss $g_\eta$ vanishes on $(-a_{2\rho}, a_{2\rho})$, where the tail of $\Up$ is below $\eta$, and has gap $\Delta_\eta$, so no element is closer to $\Up$. In quantile terms, with $q_V$ the quantile function of $V$, $q_{|\Upflat|} = q_{|\Up|} \wedge q_R$, and $\Delta_\eta$ is the Wasserstein distance of order one from $|\Up|$ to the laws that $R$ dominates in the usual stochastic order.

The symmetric full element $S$ is, in law, the equal mixture of $X^\star$ and $-X^\star$, whose right tails $\eta \wedge \rho$ and $(\eta - \rho)_+$ average to $\eta/2$. Its stop-loss transform is the average of theirs, while that of $\Up$ is their maximum by \eqref{eq:join}, and \eqref{eq:regretformula} and Theorem~\ref{thm:price} give
{\air%
\begin{align}
    \reg_\eta(S) = \sup_{t \in \R} \bigl| \SL_{X^\star}(t) - \SL_{-X^\star}(t) \bigr| = \Delta_\eta,
    \notag
\end{align}}%
the largest distance between the two transforms. The proofs, including those of the claims on the regret, are in Appendix~\ref{sec:proofprice}.

\paragraph{Two-sided bound on the upper expectation.} For $K > 0$ and every convex $f$ with $\Lip(f) \le K$, Theorem~\ref{thm:lub} and the first equality in \eqref{eq:price} at $f/K$ give
\begin{align}
    \E[f(\Up)] - K\,\Delta_\eta \le \Ebar_\eta f \le \E[f(\Up)].
    \label{eq:bracket}
\end{align}

For an individual loss, the gap $\E[f(\Up)] - \Ebar_\eta f$ follows from \eqref{eq:value}. By Proposition~\ref{prop:witnesses} and \eqref{eq:reflect}, it vanishes for every hinge and every loss $|x - t|$, $t \in \R$. For the square loss, when $\E\left[R^2\right] < \infty$, it is
{\air%
\begin{align}
    \E\left[\Up^2\right] - \E\left[R^2\right] = 2\int_0^\infty (t - a_{2\rho})\bigl(2(\eta \wedge \rho) - \eta\bigr)\,\diff t,
    \notag
\end{align}}%
with a nonnegative integrand, and it is positive unless $\eta$ is rectangular, as shown in Appendix~\ref{sec:proofprice}; Example~\ref{ex:classical} gives its value for two envelopes. The next corollary gives the envelopes of zero price and the largest price.

\begin{cor}[Zero price, largest price]
\label{cor:zeroprice}
Let $\eta$ be an envelope with integral $\mu$. Then $\Delta_\eta = 0$ if and only if $\eta$ is rectangular, and $\Delta_\eta \in [0, \mu/2)$. The constant $1/2$ cannot be improved since, for $\delta \in (0, 1/2]$, the following envelope has split level $\delta/2$, integral $2 - \delta$ and $\Delta_{\eta_\delta} = 1 - \delta$:
\begin{align}
    \eta_\delta(t) = \one\left(t < 1\right) + \delta^2\,\one\left(1 \le t < 1 + (1 - \delta)/\delta^2\right),
    \qquad t \ge 0.
    \notag
\end{align}
\end{cor}

Corollary~\ref{cor:zeroprice} makes Proposition~\ref{prop:rectangle} quantitative: $\Up \in \cls(\eta)$ if and only if $\Delta_\eta = 0$, and then $\Ebar_\eta f = \E[f(\Up)]$ for every convex $f$. The envelopes of Corollary~\ref{cor:zeroprice}, with a high narrow part followed by a long low part, have $\Delta_\eta/\mu = (1 - \delta)/(2 - \delta)$, which tends to $1/2$ as $\delta \to 0$.

\paragraph{Comparison with weak transport.} For integrable $X$ and $Z$,
{\air%
\begin{align}
    \inf_{Y \lecx Z} \Wone(X, Y) = \sup_{f \in \Fone} \bigl(\E[f(X)] - \E[f(Z)]\bigr),
    \notag
\end{align}}%
\looseness=-1 both sides being equal to a weak transport cost between the two laws. For the right side this is the convex Kantorovich--Rubinstein formula \citep[Proposition 3.2]{gozlan2017kantorovich}, and for the left side it is \citet[Theorem 2.1]{alfonsi2020sampling}; both identities are stated together in equation (3.9) of \citet{beiglbock2025fundamental}, and the convex Kantorovich--Rubinstein formula also in their equation (1.8). In Theorem~\ref{thm:price}, $X = \Up$, the class replaces the laws dominated by $Z$, the upper expectation of $f$ replaces $\E[f(Z)]$, and a maximizing loss and a minimizing law are explicit. The regret has the same reading: by \eqref{eq:regretformula} and Lemma~\ref{lem:lipdiff}, $\reg_\eta(Y) = \sup_{f \in \Fone}\bigl[\E[f(\Up)] - \E[f(Y)]\bigr]$, which is the Wasserstein distance from $\Up$ to the laws dominated by $Y$, and half of it, $\sup_t\bigl[\SL_\Up(t) - \SL_Y(t)\bigr]$, is a one-sided stop-loss distance \citep{denuit2005actuarial}. So going down in the convex order from an element of the class does not bring a law closer to $\Up$ than the class itself. The class is defined by a tail constraint, whereas \citet{alfonsi2020sampling}, \citet{gozlan2020mixture} and \citet{jourdain2023lipschitz} project onto the laws dominated by a given law.

\subsection{Stability}
\label{sec:stability}

In applications the envelope may be known only approximately, as an estimate from data, a truncation, or a step function chosen for computation as in Remark~\ref{rem:computation}. Let $\eta$ and $\zeta$ be two envelopes, and let $R_\eta$ and $R_\zeta$ be radii with tails $\eta$ and $\zeta$. The distance between the envelopes is
{\air%
\begin{align}
    \|\eta - \zeta\|_1 \coloneqq \int_0^\infty |\eta(t) - \zeta(t)|\,\diff t = \Wone(R_\eta, R_\zeta),
    \label{eq:envdist}
\end{align}}%
where the equality is the formula \eqref{eq:wline} for the Wasserstein distance of real random variables in terms of their distribution functions. The next theorem compares the least upper bounds and the upper expectations of two envelopes.

\begin{mainbox}
\begin{thm}[Stability]
\label{thm:stability}
Let $\eta$ and $\zeta$ be envelopes, with integrals $\mu_\eta$, $\mu_\zeta$, split levels $\rho_\eta$, $\rho_\zeta$ and least upper bounds $\Up_\eta$, $\Up_\zeta$. Then
{\air%
\begin{align}
    \Wone(\Up_\eta, \Up_\zeta)
    = 2\int_0^\infty \bigl| \eta \wedge \rho_\eta - \zeta \wedge \rho_\zeta \bigr|
    \le 2\|\eta - \zeta\|_1 + |\mu_\eta - \mu_\zeta|
    \le 3\|\eta - \zeta\|_1,
    \label{eq:stab1}
\end{align}}%
and, for every $K \ge 0$ and every convex $f \colon \R \to \R$ with $\Lip(f) \le K$,
{\air%
\begin{align}
    \bigl| \Ebar_\eta f - \Ebar_\zeta f \bigr| \le 2K\,\|\eta - \zeta\|_1,
    \qquad
    \sup_{f \in \Fone}\bigl| \E[f(\Up_\eta)] - \E[f(\Up_\zeta)] \bigr| \le 2\,\|\eta - \zeta\|_1.
    \label{eq:stab2}
\end{align}}%
Both constants are sharp: for $\varepsilon \in (0, 1/3)$, the envelopes
\begin{align}
    \eta_0(t) = \one\left(t < 1\right),
    \qquad
    \eta_\varepsilon(t) = \one\left(t < 1\right) + \varepsilon\,\one\left(1 \le t < 2\right),
    \qquad t \ge 0,
    \notag
\end{align}
satisfy the identities
\begin{align}
    &\|\eta_0 - \eta_\varepsilon\|_1 = \varepsilon,
    \qquad
    \Wone(\Up_{\eta_0}, \Up_{\eta_\varepsilon}) = 3\varepsilon,
    \notag\\
    &\Ebar_{\eta_\varepsilon}|x - 1| - \Ebar_{\eta_0}|x - 1|
    = \E\left[|\Up_{\eta_\varepsilon} - 1|\right] - \E\left[|\Up_{\eta_0} - 1|\right]
    = 2\varepsilon.
    \notag
\end{align}
\end{thm}
\end{mainbox}

Theorem~\ref{thm:stability} shows that replacing an envelope by an approximation changes the least upper bound, in Wasserstein distance, and the upper expectations of convex Lipschitz losses by at most a multiple of the $L^1$ distance between the two envelopes. The constant $3$ concerns the Wasserstein distance, which involves all $1$-Lipschitz functions. For the convex ones the constant is $2$, by the last bound in \eqref{eq:stab2}. If $\mu_\eta = \mu_\zeta$, then \eqref{eq:stab1} gives $\Wone(\Up_\eta, \Up_\zeta) \le 2\|\eta - \zeta\|_1$. For comparison, \citet{jourdain2023lipschitz} prove that the projection of a law onto the laws dominated by another law is Lipschitz in the Wasserstein distance, with constant $2$ in the projected law and $1$ in the law that dominates, both sharp for the distance of order one. They also show, in their Example 1.5, that the least upper bound of two laws is not a Lipschitz function of the two laws; the map from an envelope to the least upper bound of its class is a different object.

The least upper bound and the upper expectations are also monotone in the envelope: if $\eta \le \zeta$, then $\cls(\eta) \subset \cls(\zeta)$, so that $\Up_\eta \lecx \Up_\zeta$ by Theorem~\ref{thm:lub} and $\Ebar_\eta f \le \Ebar_\zeta f$ for every convex $f$. When $\zeta$ is an upper confidence band for an unknown envelope $\eta$, the law $\Up_\zeta$ dominates the class of $\eta$ on the event that $\eta \le \zeta$.

\subsection{Benchmarks}
\label{sec:bench}

We return to the comparison with a fixed law, the form in which the results recalled in the introduction are stated. A benchmark is an integrable real random variable $B$ whose law is symmetric. For $c > 0$, the class of the benchmark at ratio $c$ is
\begin{align}
    \cls(B, c) \coloneqq \bigl\{ X \colon \E[X] = 0 \ \text{ and } \ \Prob(|X| > t) \le c\,\Prob(|B| > t) \ \text{ for every } t \ge 0 \bigr\}.
    \label{eq:benchclass}
\end{align}
If $\E\left[|B|\right] > 0$, then $\eta = 1 \wedge c\,\Prob(|B| > \cdot)$ is an envelope, since $\Prob(|B| > \cdot)$ is nonincreasing, right-continuous, positive at $0$ and of integral $\E\left[|B|\right]$. In that case $\cls(B, c) = \cls(\eta)$, since a probability is at most $1$. If $B = 0$ almost surely, then $\cls(B, c) = \{\delta_0\}$.

A concentration inequality for a sum, a martingale or a Lipschitz function of independent variables is often a statement of the form \eqref{eq:benchclass}. The benchmark is then a Laplace law, the law of a standard exponential variable times an independent uniform sign, or a Gaussian law when the bound is written with the tail of a standard Gaussian variable rather than with $e^{-t^2/2}$. The ratio $c$ is $2$ or a small constant. For a centered Gaussian benchmark, \eqref{eq:benchclass} is the tail condition in the characterization of sub-Gaussian variables of \citet[Theorem 2.6]{wainwright2019high}, whose proof passes from it to the moment generating function through the even moments. The next corollary gives a multiple of the benchmark that dominates the class.

\begin{cor}[A multiple of the benchmark]
\label{cor:dilation}
Let $B$ be a benchmark and $c > 0$. Then
\begin{align}
    X &\lecx (2c \vee 1)B
    && \text{for every } X \in \cls(B,c),
    \notag\\
    X &\lecx (c \vee 1)B
    && \text{for every } X \in \cls(B,c) \text{ with a symmetric law}.
    \notag
\end{align}
\end{cor}

Corollary~\ref{cor:dilation} holds for every benchmark, whatever the shape of its tail, with a factor that depends only on $c$. For the standard Laplace law $L$, with $\Prob(|L| > t) = e^{-t}$, the class of the exponential envelope \eqref{eq:expenv} is $\cls(L, 2)$, so it gives $X \lecx 4L$ for its elements. Example~\ref{ex:classical} below computes the least factor.

The factor $2$ is due to the elements of the class that are not symmetric: beyond $a_\rho$, the right tail of $X^\star$ is the envelope, twice the largest right tail of a symmetric element, which is that of $S$. The proof of Corollary~\ref{cor:dilation} is in Appendix~\ref{sec:proofbench}.

We say that a factor $\kappa > 0$ \emph{is valid} for a benchmark $B$ at ratio $c$ when $X \lecx \kappa B$ for every $X \in \cls(B, c)$, and that it is valid for the symmetric elements when this holds for every $X \in \cls(B, c)$ with a symmetric law. Since $B \lecx \kappa B$ for $\kappa \ge 1$ \citep[Theorem 3.A.18]{shaked2007stochastic}, the valid factors form a half-line.

For symmetric elements, Corollary~\ref{cor:dilation} is the contraction principle of \citet[Lemma 4.6]{ledoux1991probability} for a single real variable: a symmetric variable whose two-sided tail is at most $K \ge 1$ times that of a symmetric $B$ is dominated by $KB$ in the convex order. For a centered $X$ and an independent uniform sign $\xi$, $X \lecx 2\xi X$ by the argument of the symmetrization lemma of \citet[Lemma 6.3]{ledoux1991probability}, see Appendix~\ref{sec:proofbench}. The contraction principle applied to the symmetric variable $2\xi X$ and the benchmark $2B$ then gives the factor $2(c \vee 1)$ for every element of the class. Corollary~\ref{cor:dilation} lowers it to $2c \vee 1$, which is smaller when $c < 1$, and Proposition~\ref{prop:sharp} below shows that no smaller factor is valid for every benchmark.

\begin{prop}[Sharpness of the factor]
\label{prop:sharp}
Let $c > 0$, and let validity refer to the ratio $c$.
\begin{enumerate}
\item[(i)] If $c \le 1$ and $B$ is uniform on $\{-1,1\}$, no $\kappa \in (0, 1)$ is valid for the symmetric elements.
\item[(ii)] If $\alpha > 1$ and $B$ is the symmetric Pareto benchmark with two-sided tail $\Prob(|B| > t) = 1 \wedge t^{-\alpha}$, $t \ge 0$, then no $\kappa < (2c)^{1/\alpha}$ is valid, and no $\kappa < c^{1/\alpha}$ is valid for the symmetric elements.
\item[(iii)] No $\kappa < 2c \vee 1$ is valid for every benchmark, and no $\kappa < c \vee 1$ is valid for the symmetric elements of every benchmark.
\item[(iv)] For every $\kappa > 0$, some centered $B$ and $X$ with the same two-sided tail satisfy $X \not\lecx \kappa B$.
\end{enumerate}
\end{prop}

Proposition~\ref{prop:sharp}(iv) shows that the symmetry of the benchmark cannot be weakened to centering.

For a fixed benchmark $B$ with $\E\left[|B|\right] > 0$ and the envelope $\eta$ of $\cls(B, c)$, a factor $\kappa$ is valid if and only if $\SL_\Up \le \SL_{\kappa B}$ on $[0,\infty)$, by Proposition~\ref{prop:witnesses}. By Theorem~\ref{thm:lub} and \eqref{eq:split}, the transform of $\Up$ lies above its tangent at the origin,
{\air%
\begin{align}
    \SL_\Up(t) = \frac{\mu}{2} - \int_0^t \bigl(\eta(s) \wedge \rho\bigr)\,\diff s \ge \frac{\mu}{2} - \rho t,
    \qquad t \ge 0,
    \label{eq:tangentline}
\end{align}}%
with equality for $t \le a_\rho$. If $\kappa$ is valid, $\SL_{\kappa B}$ therefore lies above this line, and Lemma~\ref{lem:tangent} in Appendix~\ref{sec:proofbench} turns this into a lower bound on $\kappa$, applied in Example~\ref{ex:classical}.

\begin{example}[Exponential and Gaussian envelopes]
\label{ex:classical}
Let $L$ be standard Laplace and $G$ standard Gaussian, with right tail $\overline\Phi$ and density $\varphi$. We consider the exponential envelope \eqref{eq:expenv}, whose class is $\cls(L, 2)$, and the Gaussian envelope
\begin{align}
    \eta(t) = 1 \wedge 2e^{-t^2/2}, \qquad t \ge 0,
    \notag
\end{align}
whose class is that of the centered $X$ with $\Prob(|X| > t) \le 2e^{-t^2/2}$ for every $t \ge 0$. The Gaussian envelope differs from \mbox{$1 \wedge c\,\Prob(|G| > \cdot)$} for every $c > 0$, so Corollary~\ref{cor:dilation} does not apply to it; as \citet{davispower2026sharp} do, we look for the least $d$ with $X \lecx dG$ for every element of its class. For the exponential envelope, $\mu = 1 + \log 2$ and the split level is the unique solution $\rho \in (0,1/2)$ of
{\air%
\begin{align}
    \rho\bigl(1 + \log(2/\rho)\bigr) = \frac{\mu}{2}.
    \notag
\end{align}}%
For $B = L$ with the exponential envelope and $B = G$ with the Gaussian envelope, let $z$ be the unique $z \ge 0$ with $\Prob(B > z) = \rho$. If $X \lecx dB$ for every $X \in \cls(\eta)$, then $\Up \lecx dB$ by \eqref{eq:lub2}, and Lemma~\ref{lem:tangent} gives the lower bound
{\air%
\begin{align}
    d \ge \frac{\mu}{2\,\E\left[B\,\one\left(B > z\right)\right]},
    \notag
\end{align}}%
whose right side is the least $d$ for which $\SL_{dB}$ lies above the line \eqref{eq:tangentline} on $[0,\infty)$, the line being then tangent to $\SL_{dB}$ at $dz$. For the exponential envelope, the least $d$ with $X \lecx dL$ for every $X \in \cls(\eta)$ is
{\air%
\begin{align}
    d_{\mathrm E} = \frac{1 + \log 2}{2\rho\bigl(1 + \log(1/(2\rho))\bigr)} \approx 1.894,
    \qquad \rho \approx 0.288,
    \label{eq:dE}
\end{align}}%
and for the Gaussian envelope, the least $d$ with $X \lecx dG$ for every $X \in \cls(\eta)$ is
{\air%
\begin{align}
    d_{\mathrm G} = \frac{\mu}{2\varphi(z)} \approx 2.310,
    \qquad \rho \approx 0.393.
    \label{eq:dG}
\end{align}}%
These are the constants of \citet[Theorems 16 and 1]{davispower2026sharp}, and, by Theorem~\ref{thm:lub}, they are also the least $d$ with $\Up \lecx dB$. That these values of $d$ suffice is their result. That no smaller value suffices follows as in their proofs, which use the same tangent line (their Lemma 9), here through Lemma~\ref{lem:tangent}; see the verification of this example in Appendix~\ref{sec:proofbench}. For these values of $d$, $\SL_\Up(dz) = \SL_{dB}(dz)$, so the constant $d$ is sharp for the hinge $(x - dz)_+$.

For the square loss, Corollary~\ref{cor:scores} and \eqref{eq:upsilon} give
{\air%
\begin{align}
    \Ebar_\eta\, x^2 = \E\left[R^2\right] = 2\int_0^\infty t\,\eta(t)\,\diff t,
    \qquad
    \E\left[\Up^2\right] = 4\int_0^\infty t\,\bigl(\eta(t) \wedge \rho\bigr)\,\diff t .
    \notag
\end{align}}%
The upper expectation $\E\left[R^2\right]$ is $2 + 2\log 2$ for the Gaussian envelope and $2 + 2\log 2 + (\log 2)^2$ for the exponential one. The dominating laws have $\E\left[(d_{\mathrm G}G)^2\right] = d_{\mathrm G}^2$ and $\E\left[(d_{\mathrm E}L)^2\right] = 2d_{\mathrm E}^2$. Table~\ref{tab:classical} reports the second moments of $R$, $\Up$ and $dB$, with the price $\Delta_\eta$ of Theorem~\ref{thm:price}, which by \eqref{eq:bracket} bounds the gap of every convex $1$-Lipschitz loss. The constant $d$ is not sharp for the square loss: the largest second moment over the class is smaller than $\E\left[(dB)^2\right]$ by more than $36$ percent for the Gaussian envelope and $46$ percent for the exponential one.
\begin{table}[ht]
\centering
\caption{The Gaussian and exponential envelopes of Example~\ref{ex:classical}, with the benchmarks $B = G$ and $B = L$: the integral $\mu$, the split level $\rho$, the least $d$ with $\Up \lecx dB$, the upper expectation $\E\left[R^2\right]$ of the square loss, the second moments of $\Up$ and $dB$, and the price $\Delta_\eta$. The values are rounded to three decimal places.}
\label{tab:classical}
\begin{tabular}{lccccccc}
\toprule
Envelope & $\mu$ & $\rho$ & $d$ & $\E\left[R^2\right]$ & $\E\left[\Up^2\right]$ & $\E\left[(dB)^2\right]$ & $\Delta_\eta$ \\
\midrule
Gaussian & $1.777$ & $0.393$ & $2.310$ & $3.386$ & $4.133$ & $5.334$ & $0.271$ \\
Exponential & $1.693$ & $0.288$ & $1.894$ & $3.867$ & $5.549$ & $7.174$ & $0.400$ \\
\bottomrule
\end{tabular}
\end{table}
\end{example}

\subsection{Sums of independent elements}
\label{sec:sums}

The tail of a sum of independent centered variables is usually bounded through the Chernoff bound, from a bound on the moment generating function of each summand \citep{hoeffding1963probability}. The next proposition shows that, under a tail envelope, the extremal element gives the sharp bound.

\begin{prop}[Exponential moments]
\label{prop:mgf}
Let $\eta$ be an envelope with radius $R$, extremal element $X^\star$ and symmetric full element $S$, and let $\beta > 0$. Then
\begin{align}
    \Ebar_\eta\, e^{\beta x} = \Ebar_\eta\, e^{-\beta x} = \E\left[e^{\beta X^\star}\right],
    \label{eq:mgfstar}
\end{align}
all three being $+\infty$ when $e^{\beta x}$ is not integrable at the envelope, and
\begin{align}
    \sup\bigl\{\E\left[e^{\beta X}\right] \colon X \in \cls(\eta) \text{ with a symmetric law}\bigr\}
    = \E\left[\cosh(\beta R)\right] = \E\left[e^{\beta S}\right] \le \E\left[e^{\beta X^\star}\right].
    \label{eq:mgfsymm}
\end{align}
\end{prop}

Proposition~\ref{prop:mgf} shows that one law, $X^\star$, maximizes $\E[e^{\beta X}]$ for every $\beta > 0$ over the class. The loss $e^{\beta x}$ is increasing, and a centered element may place its far mass on the positive half-line, as $X^\star$ does, whereas a symmetric element splits it evenly between the two half-lines. The content of \eqref{eq:mgfstar} is this effect of centering without symmetry: the extremal element, which is not symmetric, exceeds the symmetric value, and the inequality in \eqref{eq:mgfsymm} is strict in general. For the rectangular envelope $\eta(t) = \one\left(t < T\right)$, the class is the set of centered variables with $|X| \le T$, $X^\star$ is the uniform law on $\{-T, T\}$, and \eqref{eq:mgfstar} is the extremal step of Hoeffding's lemma, $\E[e^{\beta X}] \le \cosh(\beta T)$ \citep{hoeffding1963probability}. For the symmetric elements, the bound $\E[e^{\beta X}] \le \E[\cosh(\beta R)]$ in \eqref{eq:mgfsymm} is the contraction principle of \citet[Lemma 4.6]{ledoux1991probability} for a single real variable, with $K = 1$.

For the Gaussian envelope of Example~\ref{ex:classical}, the least $\sigma^2$ such that $\E[e^{\beta X}] \le e^{\sigma^2\beta^2/2}$ for every real $\beta$ and every $X \in \cls(\eta)$ is, by \eqref{eq:mgfstar},
{\air%
\begin{align}
    \sigma_\star^2 = \sup_{\beta > 0} \frac{2}{\beta^2}\log \E\left[e^{\beta X^\star}\right] \approx 3.523,
    \notag
\end{align}}%
attained at $\beta \approx 0.267$, and over the symmetric elements alone it is $\E[R^2] \approx 3.386$. The domination by $d_{\mathrm G} G$ gives only $d_{\mathrm G}^2 \approx 5.334$. The bound on the moment generating function obtained from the tail bound through the moments gives $8$ \citep[Lemmas 1.4 and 1.5]{rigollet2023high}, and \citet[Proposition 2.5.2]{vershynin2018high} gives an unspecified absolute constant. The equivalence of the two definitions of sub-Gaussian processes passes from the tails of the increments to the moment generating function with a numerical constant \citep[pp.~322--323]{ledoux1991probability}. For centered variables with this tail bound, $\sigma_\star^2$ is an explicit value of this constant.

Proposition~\ref{prop:mgf} does not follow from Theorem~\ref{thm:lub}, which gives the larger value $\E[e^{\beta \Up}]$; for the Gaussian envelope, the resulting $\sigma^2$ is at least $\E[\Up^2] \approx 4.133$. Nor does it follow from Proposition~\ref{prop:witnesses} and the hinge representation of Lemma~\ref{lem:hinges}: the hinges at negative thresholds are maximized by $-X^\star$, by Corollary~\ref{cor:scores}(ii), and $e^{\beta x}$ has positive curvature on both half-lines. It rests on the nondecreasing chord slope of Corollary~\ref{cor:scores}(iii).

For an envelope $\eta$ with extremal element $X^\star$, let
{\air%
\begin{align}
    \Lambda_\eta(t) \coloneqq \sup_{\beta \ge 0}\Bigl(\beta t - \log \E\left[e^{\beta X^\star}\right]\Bigr),
    \qquad t \in \R,
    \label{eq:cramerstar}
\end{align}}%
with $\log(+\infty) = +\infty$; for $t \ge 0$ this is the Cramér transform of $X^\star$, see Appendix~\ref{sec:proofsums}. The next corollary bounds the tails of sums with the exponent $\Lambda_\eta$.

\begin{cor}[Sums of independent elements]
\label{cor:sums}
Let $\eta_1, \dots, \eta_N$ be envelopes with extremal elements $X_1^\star, \dots, X_N^\star$, and let $X_1, \dots, X_N$ be independent random variables with $X_i \in \cls(\eta_i)$ for every $i$. Then, for every $\beta \ge 0$ and every $x \in \R$,
{\air%
\begin{align}
    \E\Bigl[e^{\beta \sum_{i=1}^N X_i}\Bigr] \le \prod_{i=1}^N \E\left[e^{\beta X_i^\star}\right],
    \qquad
    \Prob\Bigl(\sum_{i=1}^N X_i \ge x\Bigr) \le e^{-\beta x}\prod_{i=1}^N \E\left[e^{\beta X_i^\star}\right],
    \label{eq:sumbound}
\end{align}}%
both sides of the first bound being in $(0, +\infty]$, with equality in the first bound when every $X_i$ has the law of $X_i^\star$. If $\eta_i = \eta$ for every $i$, then for every $t \in \R$
{\air%
\begin{align}
    \Prob\Bigl(\sum_{i=1}^N X_i \ge Nt\Bigr) \le e^{-N\Lambda_\eta(t)},
    \label{eq:sumcramer}
\end{align}}%
and, when $X_1, \dots, X_N$ are independent copies of $X^\star$, this exponent is attained:
{\air%
\begin{align}
    \lim_{N \to \infty} \frac{1}{N}\log \Prob\Bigl(\sum_{i=1}^N X_i \ge Nt\Bigr) = -\Lambda_\eta(t)
    \qquad \text{for every } t > 0 \text{ with } \eta(t) > 0.
    \label{eq:cramerlimit}
\end{align}}%
The bounds \eqref{eq:sumbound} and \eqref{eq:sumcramer} also hold for the lower tails $\Prob(\sum_{i=1}^N X_i \le -x)$ and $\Prob(\sum_{i=1}^N X_i \le -Nt)$.
\end{cor}

Corollary~\ref{cor:sums} follows Hoeffding's route, with the extremal element in place of the two-point law, and \eqref{eq:cramerlimit} is Cramér's theorem for $X^\star$, whose rate function is \eqref{eq:cramerstar}. It needs no exponential moment. When $e^{\beta x}$ is integrable at the envelope for no $\beta > 0$, Proposition~\ref{prop:mgf} gives $\E[e^{\beta X^\star}] = +\infty$ for every $\beta > 0$, so that $\Lambda_\eta = 0$. Then \eqref{eq:cramerlimit} says that $\Prob(X_1 + \dots + X_N \ge Nt)$ decays more slowly than $e^{-\varepsilon N}$ for every $\varepsilon > 0$. Since independent copies of $X^\star$ attain the exponent, no bound valid for every choice of the summands in the class has a larger one: for the Chernoff bound, the class can be replaced by $X^\star$ without loss. The least upper bound $\Up$ gives a smaller exponent, and so does a dominating multiple of a benchmark.

For the Gaussian envelope, the exponent at $t = 1$ is $\approx 0.142$, against $\approx 0.125$ from $\Up$ and $\approx 0.094$ from $d_{\mathrm G}G$, and at $t = 3$ it is $\approx 1.980$, against $\approx 0.844$ from $d_{\mathrm G}G$. For the exponential envelope, it is $\approx 0.111$ at $t = 1$, against $\approx 0.067$ from $d_{\mathrm E}L$. The constant $\sigma_\star^2$ gives the Hoeffding-type exponent $t^2/(2\sigma_\star^2)$, which for the Gaussian envelope is also $\approx 0.142$ at $t = 1$, and $\approx 1.277$ at $t = 3$. These values are computed numerically, those of $X^\star$ from its law \eqref{eq:witness}.

Corollary~\ref{cor:sums} concerns exponential moments. For all convex losses together, let $\eta$ be an envelope and $N \ge 2$. A sum of independent elements $X_1, \dots, X_N$ of $\cls(\eta)$ is dominated by the sum of independent copies $\Up_1, \dots, \Up_N$ of $\Up$ \citep[Theorem 3.A.12(d)]{shaked2007stochastic}. The laws of these sums therefore have a least upper bound $L_N$ in the convex order, whose stop-loss transform is the pointwise supremum of theirs \citep[Proposition 3.9]{brueckerhoff2022shadow}. Two facts describe $L_N$.

\begin{prop}[The least upper bound of sums]
\label{prop:sumlub}
Let $\eta$ be an envelope and $N \ge 2$, let $X_1^\star, \dots, X_N^\star$ and $\Up_1, \dots, \Up_N$ be independent copies of $X^\star$ and of $\Up$, and let $L_N$ be the least upper bound of the laws of the sums of $N$ independent elements of $\cls(\eta)$. If $\eta$ vanishes on $[T, \infty)$ for some $T > 0$, then
\begin{align}
    \SL_{L_N}(t) = \SL_{X_1^\star + \dots + X_N^\star}(t) = \SL_{\Up_1 + \dots + \Up_N}(t)
    \qquad \text{for every } t \ge (N - 1)T .
    \label{eq:sumlubtail}
\end{align}
If $\E[R^2] < \infty$, then, with $G$ a standard Gaussian variable, for every $t \in \R$,
{\air%
\begin{align}
    \lim_{N \to \infty} \SL_{L_N/\sqrt N}(t) = \SL_{\sigma_R G}(t),
    \qquad
    \lim_{N \to \infty} \SL_{(\Up_1 + \dots + \Up_N)/\sqrt N}(t) = \SL_{\sigma_\Up G}(t),
    \label{eq:sumlubclt}
\end{align}}%
where $\sigma_R^2 \coloneqq \E[R^2]$ and $\sigma_\Up^2 \coloneqq \E[\Up^2]$.
\end{prop}

Proposition~\ref{prop:sumlub} shows that $L_N$ behaves as the sum of the $\Up_i$ at large thresholds when $\eta$ has bounded support, and as a sum of copies of $S$ at the scale $\sqrt N$ when $\E[R^2] < \infty$: the first limit is also that of sums of independent copies of the symmetric full element $S$. Unless $\eta$ is rectangular, $\sigma_R < \sigma_\Up$ and the second limit is larger at every $t$, so that $L_N$ differs from the law of $\Up_1 + \dots + \Up_N$ for every large $N$. For a fixed $N$, $L_N$ remains to be identified. The proof is in Appendix~\ref{sec:proofsums}.

Norms of random sums, suprema of processes and norms of random matrices are convex functions of several independent coefficients, and the next corollary extends Theorem~\ref{thm:lub} to such functions.

\begin{cor}[A contraction principle without symmetry]
\label{cor:contraction}
Let $\eta_1, \dots, \eta_N$ be envelopes, let $X_1, \dots, X_N$ be independent random variables with $X_i \in \cls(\eta_i)$ for every $i$, and let $\Up_1, \dots, \Up_N$ be independent random variables, $\Up_i$ with the law of the least upper bound of $\cls(\eta_i)$. Then, for every convex $\Phi \colon \R^N \to \R$,
\begin{align}
    \E\bigl[\Phi(X_1, \dots, X_N)\bigr] \le \E\bigl[\Phi(\Up_1, \dots, \Up_N)\bigr],
    \label{eq:cxvector}
\end{align}
both sides being in $(-\infty, \infty]$. In particular, for vectors $x_1, \dots, x_N$ of a normed space and a convex nondecreasing $F \colon [0, \infty) \to \R$,
{\air%
\begin{align}
    \E\biggl[F\biggl(\biggl\|\sum_{i=1}^N X_i\,x_i\biggr\|\biggr)\biggr] \le \E\biggl[F\biggl(\biggl\|\sum_{i=1}^N \varepsilon_i\,|\Up_i|\,x_i\biggr\|\biggr)\biggr],
    \label{eq:contraction}
\end{align}}%
where $\varepsilon_1, \dots, \varepsilon_N$ are independent uniform signs, independent of $|\Up_1|, \dots, |\Up_N|$.
\end{cor}

Corollary~\ref{cor:contraction} follows from Theorem~\ref{thm:lub} by the closure of the convex order under independent coordinates, and \eqref{eq:cxvector} also holds for every $\Phi$ that is convex in each coordinate separately, whenever both expectations exist \citep[Theorems 7.A.8 and 7.A.24]{shaked2007stochastic}. The independence of the $X_i$ can be replaced by the condition that the conditional law of $X_i$ given $X_1, \dots, X_{i-1}$ belongs to $\cls(\eta_i)$, as for martingale differences \citep[Theorem 7.A.4]{shaked2007stochastic}, see also \citet[Theorem 19]{davispower2026sharp}. For the Gaussian envelope, the comparison with $(d_{\mathrm G} G_1, \dots, d_{\mathrm G} G_N)$ is in \citet[Corollary 21]{davispower2026sharp}. What Corollary~\ref{cor:contraction} adds is the comparison law for every envelope, the least upper bound, which avoids symmetrization. The proof is in Appendix~\ref{sec:proofsums}.

This comparison law is the least one with independent coordinates. Let $Z_1, \dots, Z_N$ be independent and integrable, and such that \eqref{eq:cxvector} holds with $Z_i$ in place of $\Up_i$, for every convex $\Phi$ and all independent $X_i \in \cls(\eta_i)$. The choice of $X_j = 0$ for $j \ne i$, which belongs to every class, and of a function $\Phi$ of the $i$-th coordinate only shows that $Z_i$ dominates $\cls(\eta_i)$, so that $\Up_i \lecx Z_i$ by Theorem~\ref{thm:lub}. If moreover $Z_i \in \cls(\eta_i)$, then $Z_i \lecx \Up_i$ too, so $Z_i$ has the law of $\Up_i$ by \eqref{eq:slcriterion}, and $\eta_i$ is rectangular by Proposition~\ref{prop:rectangle}. Both hypotheses of \eqref{eq:contraction}, a nondecreasing $F$ and independent coefficients, are needed (Appendix~\ref{sec:proofsums}).

The contraction principle compares Rademacher averages whose coefficients are multiplied by numbers of modulus at most one \citep[Theorem 4.4]{ledoux1991probability}. Symmetric coefficients $X_i$ have the law of $\varepsilon_i|X_i|$, so the principle applies, conditionally on $|X_1|, \dots, |X_N|$, to sums with symmetric random coefficients \citep[p.~96]{ledoux1991probability}. In its tail form, a sum whose independent symmetric coefficients have two-sided tails at most $K \ge 1$ times those of another sequence is dominated by $K$ times the other sum \citep[Lemma 4.6]{ledoux1991probability}. For centered coefficients, the symmetrization step costs the factor $2$ of the introduction; Corollary~\ref{cor:contraction} removes it, and how much it gains depends on the envelope (Proposition~\ref{prop:normfactor}). For symmetric coefficients, \citet[Lemma 4.6]{ledoux1991probability} with $K = 1$ gives the weights $R_i$, the radii of the envelopes, which are smaller than $|\Up_i|$ in the convex order; Corollary~\ref{cor:contraction} is meant for centered coefficients without symmetry.

\begin{figure}[t]
\centering
\includegraphics[width=\textwidth]{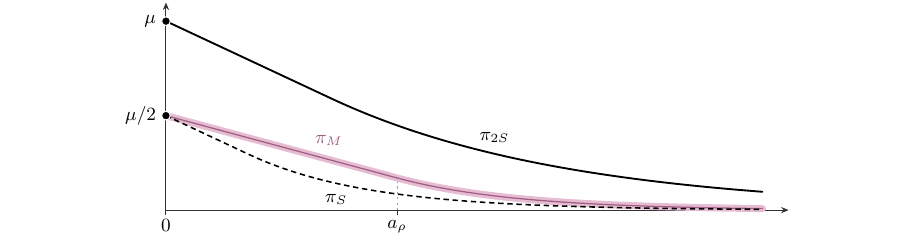}
\caption{Stop-loss transforms of the laws that dominate one coefficient of a random sum, for the exponential envelope: $S$ for symmetric coefficients, $\Up$ for centered ones, as in Corollary~\ref{cor:contraction}, and $2S$ for centered ones after symmetrization. At the origin, the transform of $\Up$ equals that of $S$, and that of $2S$ is twice as large.}
\label{fig:contraction}
\end{figure}

Coefficients whose two-sided tails lie below envelopes can thus be replaced by random signs with the weights $|\Up_i|$, given coordinate by coordinate by the least upper bounds of Theorem~\ref{thm:lub}, and the bounds known for Rademacher averages then apply directly. For one coefficient, Figure~\ref{fig:contraction} compares $\Up$ with the law $2S$ given by symmetrization followed by the contraction principle. For the rectangular envelopes $\one\left(t < T_i\right)$, $\Up_i$ has the law of $T_i\varepsilon_i$, and \eqref{eq:contraction} is the bound of \citet[Theorem 4.4]{ledoux1991probability} with random multipliers \citep[p.~96]{ledoux1991probability}, for the centered coefficients $X_i$, with $|X_i| \le T_i$, in place of the symmetric $\varepsilon_i X_i$.

\looseness=-1 Corollary~\ref{cor:contraction} applies, for instance, to multiplier empirical processes whose independent, centered noise, possibly not symmetric, is independent of the design, and to random matrices built from independent centered entries, such as the adjacency matrix of a sparse random graph minus its mean. For such bounded noise, the multiplier processes are dominated by Rademacher complexities, with no factor $2$.

\looseness=-1 The symmetric comparisons of the classical route never do better than the least upper bound: for an element $X$, a uniform sign $\xi$ and a copy $X'$, all independent, the symmetric variables $2\xi X$ and $X - X'$ dominate $X$ (Appendix~\ref{sec:proofbench}). For $X = X^\star$, each of them dominates $X^\star$, hence $-X^\star$ by symmetry, hence the class by \eqref{eq:criterion}, so that $\Up \lecx 2\xi X^\star$ and $\Up \lecx X^\star - X^{\star\prime}$ by Theorem~\ref{thm:lub}. For the Gaussian envelope, their second moments are $4\,\E[R^2] \approx 13.545$ and $2\,\E[R^2] \approx 6.773$, against $\E[\Up^2] \approx 4.133$.

Corollary~\ref{cor:contraction} changes the laws of the coefficients, whereas the comparison theorem for Lipschitz maps of \citet[Theorem 4.12]{ledoux1991probability}, which \citet[Theorem 11.6]{boucheron2013concentration} also call the contraction principle, changes the vectors, through contractions of their coordinates. The next corollary composes the two.

\begin{cor}[Lipschitz contractions]
\label{cor:lipschitz}
Let $X_1, \dots, X_N$ and $\Up_1, \dots, \Up_N$ be as in Corollary~\ref{cor:contraction}, let $T \subset \R^N$ be nonempty and bounded, and let $\varphi_1, \dots, \varphi_N \colon \R \to \R$ satisfy
\begin{align*}
    |\varphi_i(s) - \varphi_i(u)| \le |s - u|
    \quad (s, u \in \R),
    \qquad
    \varphi_i(0) = 0 .
\end{align*}
Then, for every convex nondecreasing $G \colon \R \to \R$ and every convex nondecreasing $F \colon [0,\infty) \to [0,\infty)$,
{\air%
\begin{align}
    \E\biggl[G\biggl(\sup_{t \in T}\sum_{i=1}^N X_i\,\varphi_i(t_i)\biggr)\biggr] &\le \E\biggl[G\biggl(\sup_{t \in T}\sum_{i=1}^N \Up_i\,t_i\biggr)\biggr],
    \label{eq:lipsup}
    \\
    \E\biggl[F\biggl(\frac12\sup_{t \in T}\biggl|\sum_{i=1}^N X_i\,\varphi_i(t_i)\biggr|\biggr)\biggr] &\le \E\biggl[F\biggl(\sup_{t \in T}\biggl|\sum_{i=1}^N \Up_i\,t_i\biggr|\biggr)\biggr] .
    \label{eq:lipnorm}
\end{align}}%
\end{cor}

\looseness=-1 Corollary~\ref{cor:lipschitz} shows that, for centered coefficients without symmetry, \eqref{eq:lipsup} replaces the coefficients by the least upper bounds at no cost, whereas symmetrization followed by \citet[Theorem 4.12]{ledoux1991probability} adds a factor $2$. For instance, centered coefficients with $|X_i| \le b$ have the rectangular envelope $\one\left(t < b\right)$, whose least upper bound is $b\varepsilon_i$, so that \eqref{eq:lipsup} compares $\sup_t \sum_i X_i\varphi_i(t_i)$ with $b$ times a Rademacher process, where symmetrization gives $2b$; for uniform signs $X_i$ and $G(u) = u$, it is \citet[Theorem 6.5.1]{talagrand2021upper}. The proof is in Appendix~\ref{sec:proofsums}.

When the coefficients are compared with benchmarks, Corollaries~\ref{cor:dilation} and~\ref{cor:contraction} give the tail form of the contraction principle \citep[Lemma 4.6]{ledoux1991probability} without symmetry.

\begin{cor}[Benchmark form of the contraction principle]
\label{cor:benchform}
Let $B_1, \dots, B_N$ be independent integrable random variables with symmetric laws, let $K_1, \dots, K_N > 0$, and let $X_1, \dots, X_N$ be independent centered random variables with
\begin{align*}
    \Prob(|X_i| > t) \le K_i\,\Prob(|B_i| > t)
    \qquad \text{for every } t \ge 0 \text{ and every } i .
\end{align*}
Let $\kappa_i \coloneqq 2K_i \vee 1$, or $\kappa_i \coloneqq K_i \vee 1$ when $X_i$ is symmetric, and let $\kappa \coloneqq \max_i \kappa_i$. Then, for vectors $x_1, \dots, x_N$ of a normed space and a convex nondecreasing $F \colon [0,\infty) \to \R$,
{\air%
\begin{align}
    \E\biggl[F\biggl(\biggl\|\sum_{i=1}^N X_i\,x_i\biggr\|\biggr)\biggr]
    \le \E\biggl[F\biggl(\biggl\|\sum_{i=1}^N \kappa_i B_i\,x_i\biggr\|\biggr)\biggr]
    \le \E\biggl[F\biggl(\kappa\,\biggl\|\sum_{i=1}^N B_i\,x_i\biggr\|\biggr)\biggr] .
    \label{eq:benchform}
\end{align}}%
\end{cor}

\begin{proof}
The proof takes one coordinate at a time. If $\E[|B_i|] = 0$, then $B_i = 0$ and $X_i = 0$ almost surely. Otherwise $X_i \in \cls(B_i, K_i)$, and Corollary~\ref{cor:dilation} gives
\begin{align*}
    X_i \lecx \kappa_i B_i .
\end{align*}
The proof of Corollary~\ref{cor:contraction} uses only such comparisons of independent coordinates, so it gives \eqref{eq:cxvector} with $\kappa_i B_i$ in place of $\Up_i$, and the function $y \mapsto F(\|\sum_i y_i x_i\|)$ is convex; this is the first inequality. For the second, $\kappa/\kappa_i \ge 1$ and $B_i$ is centered, so $\kappa_i B_i \lecx \kappa B_i$ \citep[Theorem 3.A.18]{shaked2007stochastic}, and the same argument applies again.
\end{proof}

\looseness=-1 Corollary~\ref{cor:benchform} gives the factor $2K_i \vee 1$, where the classical route, symmetrization followed by \citet[Lemma 4.6]{ledoux1991probability}, is stated for $K_i \ge 1$ and gives $2(K_i \vee 1)$. The two factors coincide when $K_i \ge 1$. When $K_i < 1$, the factor $2K_i \vee 1$ is smaller, and it equals $1$ when $K_i \le 1/2$: centered coefficients whose two-sided tails are at most half those of symmetric benchmarks can be replaced by these benchmarks at no cost, without symmetry. By Proposition~\ref{prop:sharp}, no factor smaller than $2K_i \vee 1$ is valid for every benchmark in the comparison $X_i \lecx \kappa_i B_i$ of one coefficient. The corollary also yields, in every normed space, \citet[Proposition 7.4.10]{talagrand2021upper} on random trigonometric sums, whose independent symmetric $\xi_i$ and $\theta_i$ have $\E[|\theta_i|] \ge 1/C$ and tails compared only beyond $C$: apply it to $\xi_i/C$ and $\varepsilon_i(|\theta_i| \vee C)$, with independent uniform signs $\varepsilon_i$, then use the contraction principle and Jensen's inequality.

The norms of \eqref{eq:benchform} form a smaller family of convex functions. For $c > 0$ and $N \ge 1$, let $\kappa_N(c)$ be the infimum of the $\kappa > 0$ such that
{\air%
\begin{align}
    \E\biggl[F\biggl(\biggl\|\sum_{i=1}^N X_i\,x_i\biggr\|\biggr)\biggr] \le \E\biggl[F\biggl(\kappa\,\biggl\|\sum_{i=1}^N B_i\,x_i\biggr\|\biggr)\biggr]
    \label{eq:normfactor}
\end{align}}%
for all independent integrable $B_1, \dots, B_N$ with symmetric laws, all independent $X_i \in \cls(B_i, c)$, all vectors $x_1, \dots, x_N$ of a normed space and every convex nondecreasing $F \colon [0,\infty) \to \R$. For $a \ge 1$, let $r_N(a)$ be the mean absolute value of a sum of $N$ independent variables, each equal to $0$ with probability $1 - 1/a$ and to a uniform sign otherwise. The next proposition bounds $\kappa_N(c)$, and shows that for $c > 1/2$ the factor that is needed grows with the number of coefficients.

\begin{prop}[The factor for norms]
\label{prop:normfactor}
For every $c > 0$, the sequence $\kappa_N(c)$ is nondecreasing in $N$, and
{\air%
\begin{align}
    \kappa_1(c) = c \vee 1,
    \qquad
    \max\bigl\{c \vee 1,\ \lambda_N(c)\bigr\} \le \kappa_N(c) \le 2c \vee 1,
    \qquad
    \lambda_N(c) \coloneqq \frac{2cN}{N + (c \vee 1)\,r_N(c \vee 1)} .
    \label{eq:normfactorbounds}
\end{align}}%
Thus $\kappa_N(c)$ tends to $2c \vee 1$ as $N \to \infty$, and $\kappa_1(1) = 1$ whereas $\kappa_2(1) \ge 4/3$.
\end{prop}

Proposition~\ref{prop:normfactor} shows that, for norms, the factor $2c \vee 1$ of Corollary~\ref{cor:benchform} is approached as the number of coefficients grows, whereas one coefficient needs only $c \vee 1$. A norm sees one coefficient only through its absolute value, and the symmetric full element then gives the factor $c \vee 1$. The lack of symmetry matters only when coefficients are added. The lower bound uses a coefficient that is negative on most of its nonzero mass and centered by a rare large value. Outside the rare event, a sum of $N$ copies drifts linearly to the negative side. The rare event must balance this drift, which doubles its mean absolute value, whereas a symmetric sum has no drift. The proof is in Appendix~\ref{sec:proofsums}.

\looseness=-1 For the Gaussian envelope, $\Up \lecx d_{\mathrm G} G$ by Example~\ref{ex:classical}, so the factor in front of $\sum_i G_i x_i$, with independent standard Gaussian $G_i$, is $d_{\mathrm G} \approx 2.310$. Symmetrization followed by \citet[Lemma 4.6]{ledoux1991probability}, at the best Gaussian scale, gives $\approx 6.927$, and symmetrization followed by the least $d$ with $S \lecx dG$ gives $\approx 4.453$. In the norm form, with the $G_i$ in place of the $\Up_i$, the least factor for one coefficient is then the least $d$ with $S \lecx dG$. Numerical computation shows that this $d$ is $\sqrt{\pi/2}\,\mu \approx 2.227$, the value at which $\SL_{dG}(0) = \SL_S(0)$. For $N$ coefficients, the least factor lies between this value and $d_{\mathrm G}$.

\section{Discussion}
\label{sec:discussion}

A two-sided tail envelope, with no other information on a centered variable, answers three kinds of questions explicitly. For all convex losses together, and for the comparison with a benchmark, the law to use is the least upper bound $\Up$, including for sums with vector coefficients and for suprema (Corollaries~\ref{cor:contraction} and~\ref{cor:lipschitz}). For one convex loss, Theorem~\ref{thm:value} gives its upper expectation, within $K\Delta_\eta$ of its value at $\Up$ when the loss is $K$-Lipschitz, by \eqref{eq:bracket}. For exponential moments and sums of independent elements, the law to use is the extremal element $X^\star$ (Proposition~\ref{prop:mgf} and Corollary~\ref{cor:sums}). Over the symmetric elements alone, the three kinds of questions have one answer, the symmetric full element $S$, which dominates them in the convex order by Corollary~\ref{cor:dilation} at $B = S$ and $c = 1$.

Moreover, the tail of $\Up$ is controlled by the envelope, which is not the case for the aggregates of other robust models. In the models of \citet[Theorem 4 and Proposition 4]{mao2026model}, the aggregate of a Wasserstein ball of order greater than one has a Pareto tail whose index is this order, and the aggregate of the laws with a given mean and variance has an infinite variance. Here, the two-sided tail of $\Up$ is at most twice the envelope. The tail mean of a law at level $p \in (0,1)$ is its mean over its upper tail of probability $p$, the expected shortfall of \citet{mao2026model}. Among laws with a common mean, the tail means at all levels characterize the convex order \citep[Theorem 3.A.5]{shaked2007stochastic}, so the tail means of the elements are at most those of $\Up$; since the class is convex, the largest tail mean over it is, at every level, its value at $\Up$ \citep[Theorem 1(b)]{mao2026model}. By contrast, the loss $g_\eta$, a sum of two hinges maximized by $X^\star$ and by $-X^\star$ respectively, has the gap $\Delta_\eta$.

For a fixed benchmark $B$, Theorem~\ref{thm:lub} also reduces the question of the least $d$ with $X \lecx dB$ for every element of the class, asked by \citet{davispower2026sharp}, to the comparison $\Up \lecx dB$, for every envelope. The tangent \eqref{eq:tangentline} gives a lower bound on $d$, and the matching upper bound, $\SL_\Up \le \SL_{dB}$ on $[0,\infty)$, depends on the shape of the benchmark and is checked for each one.

The classes of \citet{zhang2026sharpmgf} and \citet{khribch2026subgamma} are, however, defined differently, by a bound on the moment generating function, which constrains the exponential losses $e^{\beta x}$ alone. By the Markov inequality, such a bound implies a two-sided tail bound \citep[Remark 3]{davispower2026sharp}: for example, $\E\left[e^{\beta X}\right] \le e^{\beta^2/2}$ for every real $\beta$ gives $\Prob(|X| > t) \le 2e^{-t^2/2}$, at $\beta = \pm t$. The class it defines is contained in the class of the resulting envelope, with its own sharp constants.

Four further literatures read the results. In decision theory, the convex order is the notion of increasing risk \citep{rothschild1970increasing}, and $\Up$ is the least law that carries at least as much risk as every element of the class. Martingale optimal transport \citep{beiglbock2016problem} imposes the coupling \eqref{eq:strassen} between given marginal laws, and price bounds given marginal laws come from a problem of this kind \citep{galichon2014stochastic}. In dimension one, the Wasserstein distance of order one controls the cost of a martingale coupling between laws in the convex order \citep{jourdain2022martingale}; Theorems~\ref{thm:price} and~\ref{thm:stability} also relate this distance and the convex order, for the class of an envelope. The largest expectation of a convex loss under constraints on the law is a generalized moment problem \citep{kemperman1968general, bertsimas2005optimal}, which Theorem~\ref{thm:value} reduces to a minimum over the multiplier of the centering. Finally, the ambiguity sets of distributionally robust optimization and of model risk are often Wasserstein balls around a baseline model \citep{esfahani2018data, blanchet2019quantifying}; the class of an envelope has no baseline model.

Spreading (Proposition~\ref{prop:spread}) belongs to a family of reductions by martingale coupling. Inequality \eqref{eq:twopoint} is the chord inequality that starts Hoeffding's proof, which gives $X \lecx b\varepsilon$ for a centered $X$ with $|X| \le b$ and a Rademacher variable $\varepsilon$ \citep{hoeffding1963probability, bentkus2004hoeffding}; spreading applies it at a random radius that carries the whole tail, and the bounded case is the rectangular envelope, for which $\Up$ has the law of $b\varepsilon$. It is the converse of the reduction that \citet{khribch2026subgamma} use for the Bernstein classes: there, averaging an element on each side of a threshold keeps its stop-loss transform at the threshold and lowers the expectation of every convex loss, which leaves two-point laws to compare, whereas here the element is moved up to a two-point law at the radius, which raises these expectations and keeps the class. Both continue the reductions of \citet{hoeffding1955extrema} from moment constraints to laws with few atoms.

\paragraph{Extensions.} Apart from Corollaries~\ref{cor:contraction}--\ref{cor:benchform} and Proposition~\ref{prop:normfactor}, which concern sums with vector coefficients and their suprema, the results are one-dimensional. For a random vector $X$ in $\R^n$ with $\Prob(|X| > t) \le \eta(t)$, where $|X|$ is the Euclidean norm, the spreading of Proposition~\ref{prop:spread} would move a point to a law on a sphere, and the sign rule would become a rule for the direction. However, for $n \ge 2$, the comparison of all one-dimensional projections is strictly weaker than the convex order on $\R^n$ \citep[Remark 23]{davispower2026sharp}, as an explicit pair of laws in the plane shows \citep{pinelis2026convex}, and the convex order on $\R^n$ is not a lattice order \citep[Proposition 4.5]{muller2006stochastic}; we do not know whether the class has a least upper bound. The least multiple of a Gaussian vector in the theorem of \citet{vanhandel2025subgaussian} is open for $n \ge 2$ \citep[end of Section 1]{davispower2026sharp}.

In dimension one, the centering can be replaced by a prescribed mean, and the two-sided bound by separate bounds on the two tails: the least upper bound is then given by Proposition~\ref{prop:mean}, and by Proposition~\ref{prop:septails} for separate bounds. A bound on the variance is of a different nature. Under the further constraint $\E[X^2] \le \sigma^2$ with $\sigma^2 < \E[R^2]$, no element is full, since a full element has second moment $\E[R^2]$. The reduction to sign rules of Section~\ref{sec:value} is then lost, and we leave the least upper bound and the upper expectations of this smaller class for future work.

For sums of independent elements of the class of a common envelope, Proposition~\ref{prop:sumlub} gives the least upper bound at large thresholds when $\eta$ has bounded support, and its Gaussian limit when $\E[R^2] < \infty$; for a fixed number of summands it remains to be identified. By \eqref{eq:regretformula}, the elements of the class whose regret is $\Delta_\eta$ are the elements $Y$ with $\SL_Y \ge \SL_\Up - \Delta_\eta/2$ on $\R$, and we have no explicit description of them.

\paragraph{Dependent coefficients.} Corollary~\ref{cor:contraction} assumes independent coefficients. A natural class without independence consists of the random vectors of $\R^N$ whose projections all lie in the class of $\eta$,
\begin{align*}
    \cls^{(N)}(\eta) \coloneqq \bigl\{ X \colon \langle v, X\rangle \in \cls(\eta) \text{ for every unit vector } v \in \R^N \bigr\}.
\end{align*}
For every envelope, comparing its elements with independent copies $\Up_1, \dots, \Up_N$ of $\Up$ costs at most a factor $N$. With $e_1, \dots, e_N$ the canonical basis, $X$ is the average of the vectors $N X_i e_i$, so that, for every convex $f \colon \R^N \to \R$,
{\air%
\begin{align*}
    \E[f(X)] \le \frac1N \sum_{i=1}^N \E\bigl[f(N X_i e_i)\bigr] \le \frac1N \sum_{i=1}^N \E\bigl[f(N \Up_i e_i)\bigr] \le \E\bigl[f\bigl(N(\Up_1, \dots, \Up_N)\bigr)\bigr],
\end{align*}}%
by the convexity of $f$, by Theorem~\ref{thm:lub} applied to the convex function $x \mapsto f(N x e_i)$, and by Jensen's inequality given $\Up_i$, the other coordinates being independent and centered. This argument uses only the coordinates of $X$. For the Gaussian envelope $1 \wedge 2e^{-t^2/2}$, $\cls^{(N)}(\eta)$ is the class of the theorem of \citet{vanhandel2025subgaussian} recalled in the introduction, and a standard Gaussian variable $G$ belongs to $\cls(\eta)$, so that $G \lecx \Up$ by Theorem~\ref{thm:lub}; with \citet[Theorem 7.A.8]{shaked2007stochastic}, the factor $N$ is then replaced by a universal constant. For the exponential envelope $1 \wedge 2e^{-t}$, a factor that grows with $N$ is needed. Let $L$ be a standard Laplace variable, so that $\Prob(|L| > t) = e^{-t}$. The vector $X = L\,(1, \dots, 1)/\sqrt N$ belongs to $\cls^{(N)}(\eta)$, since each projection is a multiple $aL$ with $|a| \le 1$. For $f(y) = \exp\bigl(\lambda(y_1 + \dots + y_N)/\sqrt N\bigr)$ and $0 \le \lambda < 1$,
{\air%
\begin{align*}
    \E[f(X)] = \frac{1}{1 - \lambda^2},
    \qquad
    \E\bigl[f\bigl(c(\Up_1, \dots, \Up_N)\bigr)\bigr] = \Bigl(\E\bigl[e^{\lambda c\Up/\sqrt N}\bigr]\Bigr)^N .
\end{align*}}%
The first tends to infinity as $\lambda \uparrow 1$, whereas the second stays bounded when $c < \sqrt N$, since $\E[e^{\theta|\Up|}] < \infty$ for $\theta < 1$. The least factor lies between $\sqrt N$ and $N$, and we leave its order for future work.

\paragraph{A possible application.} Envelopes arise in unbiased Markov chain Monte Carlo \citep{jacob2020unbiased, atchade2024unbiased}. For a test function with values in $[0,1]$, the error of the unbiased estimator of \citet{jacob2020unbiased} is centered. Its absolute value is at most one plus the meeting time of the two coupled chains. A summable bound on the tail of the meeting time, geometric \citep{jacob2020unbiased} or polynomial \citep{middleton2020unbiased, deligiannidis2026importance}, gives an envelope for the error. If the error is only known to have finite moments, no confidence interval of bounded length for the expectation of the estimator has a guaranteed level \citep{bahadur1956nonexistence}. With an envelope, the least upper bound could calibrate confidence intervals for averages of independent estimators, since the convex order is preserved by sums of independent variables \citep[Theorem 3.A.12(d)]{shaked2007stochastic}. For a geometric tail, Corollary~\ref{cor:sums} would also give concentration inequalities for them. We leave this application for future work.

\section*{Acknowledgments}
The authors were supported by the French National Research Agency (ANR) through the project BACKUP (ANR-23-CE40-0018-01).

\section*{Statement on the use of AI tools}
AI tools were used in preparing this manuscript. A first version of the paper was submitted to AI tools, which helped with the link with weak optimal transport \citep{gozlan2017kantorovich, alfonsi2020sampling}, in particular the connections between the Wasserstein distance of order one and the convex order \citep{jourdain2023lipschitz}, and helped to detail some proofs and to improve the exposition. AI tools also extended the contraction principle of Corollary~\ref{cor:contraction} to suprema with Lipschitz contractions (Corollary~\ref{cor:lipschitz}), and were used for the numerical computations, to draw the figures, and to edit and proofread the text. The authors checked every result and take full responsibility for the content of the paper. The paper was written by the authors. These are strange times, and our views of these tools are mixed. The lines that open this paper say it best.

{\small
\bibliographystyle{agsm}
\bibliography{refs}
\par}

\appendix
\renewcommand{\theHsection}{app.\Alph{section}}
\makeatletter
\renewcommand{\@seccntformat}[1]{\ifnum\pdfstrcmp{#1}{section}=0 Appendix~\csname the#1\endcsname:\ \else\csname the#1\endcsname\quad\fi}
\makeatother

\section{General lemmas}
\label{sec:prooftransforms}

This appendix proves Lemma~\ref{lem:calculus} and four lemmas on hinges, convex losses and the Wasserstein distance. Appendices~\ref{sec:prooflub} to~\ref{sec:proofsums} prove the results of Sections~\ref{sec:lub} to~\ref{sec:sums}, in the same order, and the claims made in the comments that follow them.

\begin{proof}[Proof of Lemma~\ref{lem:calculus}]
The first identity in \eqref{eq:layercake} is the tail-integral form of the stop-loss transform, the integration by parts that turns (3.A.5) into (3.A.7) in \citet[p.~110]{shaked2007stochastic}, and it also appears as \citet[Lemma 5]{davispower2026sharp}. It is true for every real random variable $X$, both sides being in $[0,\infty]$: for real $x$ and $t$,
\begin{align}
    (x - t)_+ = \int_t^\infty \one\left(x > s\right)\,\diff s,
    \notag
\end{align}
and Tonelli's theorem, applied to the nonnegative integrand $(\omega, s) \mapsto \one\left(X(\omega) > s\right)$, gives
\begin{align}
    \SL_X(t) = \E\left[\int_t^\infty \one\left(X > s\right)\,\diff s\right] = \int_t^\infty \Prob(X > s)\,\diff s.
    \notag
\end{align}
For integrable $X$, the transform $\SL_X$ is nonnegative, nonincreasing and convex, since $t \mapsto (x - t)_+$ has these properties for every real $x$. By the last display, its right derivative at $t$ is $-\Prob(X > t)$, the function $s \mapsto \Prob(X > s)$ being right-continuous. The scaling identity is the expectation of
\begin{align}
    (\kappa X - t)_+ = \kappa\Bigl(X - \frac{t}{\kappa}\Bigr)_+ ,
    \qquad \kappa > 0 .
    \notag
\end{align}
The identities \eqref{eq:reflect}, the second of which is (3.A.11) of \citet{shaked2007stochastic}, are the expectations, with $\E[X] = 0$, of
\begin{align}
    y_+ = y + y_- \ \text{ at } \ y = X + u,
    \qquad
    |y| = 2y_+ - y \ \text{ at } \ y = X - t.
    \label{eq:posparts}
\end{align}
If the law of $Z$ is symmetric and integrable, then $\E[Z] = \E[-Z]$, so that $\E[Z] = 0$, and $\SL_{-Z} = \SL_Z$; for $t \ge 0$ and real $z$,
\begin{align}
    (|z| - t)_+ = (z - t)_+ + (-z - t)_+ ,
    \notag
\end{align}
since $t \ge 0$ makes at most one of the two terms on the right positive, and \eqref{eq:symm} is the expectation of this identity at $z = Z$.
\end{proof}

A convex function is a limit of positive combinations of hinges and of the function $-x$, see \citet[p.~110]{shaked2007stochastic}. We use the following form, in which every hinge vanishes at the origin, $(x - t)_+$ for $t > 0$ and $(t - x)_+$ for $t \le 0$, so that at a point $x$ only the thresholds between $0$ and $x$ contribute. Equation (9) of \citet{davispower2026sharp} has the hinges $(x - u)_+$ only.

\begin{lem}[Hinge representation]
\label{lem:hinges}
Let $f$ be a convex function from $\R$ to $\R$, let $f'_+$ be its right derivative, a nondecreasing right-continuous function, and let $\alpha_f$ be the nonnegative Radon measure, a Borel measure finite on bounded sets, with $\alpha_f\left( (s, t] \right) = f'_+(t) - f'_+(s)$ for all real $s < t$. Then, for every $x \in \R$,
\begin{align}
    f(x) = f(0) + f'_+(0)\,x
    + \int_{(0,\infty)} (x - t)_+\,\alpha_f(\diff t)
    + \int_{(-\infty,0]} (t - x)_+\,\alpha_f(\diff t),
    \label{eq:hingerep}
\end{align}
and the total mass of $\alpha_f$ satisfies
\begin{align}
    \alpha_f(\R) = \sup f'_+ - \inf f'_+ \le 2\Lip(f).
    \notag
\end{align}
If $A$ and $B$ are integrable with $\E[A] = \E[B]$, $\E\left[|f(A)|\right] < \infty$ and $\E\left[|f(B)|\right] < \infty$, then
\begin{align}
    \E[f(A)] - \E[f(B)] = \int_{\R} \bigl(\SL_A(t) - \SL_B(t)\bigr)\,\alpha_f(\diff t).
    \label{eq:hingediff}
\end{align}
\end{lem}

\begin{proof}
The identity \eqref{eq:hingerep} is the representation used in the proof of Theorem 1(iii) of \citet{khribch2026subgamma}. It is the integrated form of the classical representation of a convex function by its right derivative \citep[Section 24]{rockafellar1970convex}, and it follows from Tonelli's theorem and from the following two identities
\begin{align}
    f(x) - f(0) = \int_0^x f'_+(u)\,\diff u,
    \qquad
    f'_+(u) - f'_+(0) =
    \begin{cases}
        \alpha_f\left( (0, u] \right) & \text{if } u > 0, \\
        -\alpha_f\left( (u, 0] \right) & \text{if } u \le 0.
    \end{cases}
    \notag
\end{align}
For $|x| \le r$ only the thresholds in $[-r, r]$ contribute to it, so its two integrals are finite. The mass of $\alpha_f$ is the total variation $\sup f'_+ - \inf f'_+$ of the nondecreasing function $f'_+$, which is at most $2\Lip(f)$ since $|f'_+| \le \Lip(f)$ everywhere on $\R$.

It remains to prove \eqref{eq:hingediff}. The two integrals in \eqref{eq:hingerep},
\begin{align}
    I_1(x) \coloneqq \int_{(0,\infty)} (x - t)_+\,\alpha_f(\diff t),
    \qquad
    I_2(x) \coloneqq \int_{(-\infty,0]} (t - x)_+\,\alpha_f(\diff t),
    \notag
\end{align}
are nonnegative functions of $x$. By \eqref{eq:hingerep} at $x = A$, their sum is $f(A)$ minus the affine term $f(0) + f'_+(0)\,A$, an integrable variable, so each of them is integrable. Tonelli's theorem, applied to the nonnegative integrands $(\omega, t) \mapsto (A(\omega) - t)_+$ and $(\omega, t) \mapsto (t - A(\omega))_+$, gives
\begin{align}
    \E[I_1(A)] = \int_{(0,\infty)} \SL_A(t)\,\alpha_f(\diff t) < \infty,
    \qquad
    \E[I_2(A)] = \int_{(-\infty,0]} \E\left[(t - A)_+\right]\,\alpha_f(\diff t) < \infty,
    \notag
\end{align}
and the same holds for $B$. Taking expectations in \eqref{eq:hingerep} at $x = A$ and at $x = B$ and taking the difference of the two identities,
\begin{align}
    \E[f(A)] - \E[f(B)]
    &= f'_+(0)\bigl(\E[A] - \E[B]\bigr) + \E[I_1(A)] - \E[I_1(B)] + \E[I_2(A)] - \E[I_2(B)]
    \notag\\
    &= \int_{(0,\infty)} \bigl(\SL_A(t) - \SL_B(t)\bigr)\,\alpha_f(\diff t)
    + \int_{(-\infty,0]} \Bigl(\E\left[(t - A)_+\right] - \E\left[(t - B)_+\right]\Bigr)\,\alpha_f(\diff t),
    \notag
\end{align}
the second equality because $\E[A] = \E[B]$ and the four expectations are finite. By the first identity in \eqref{eq:posparts} at $y = A - t$ and at $y = B - t$, taking expectations and the difference,
\begin{align}
    \E\left[(t - A)_+\right] - \E\left[(t - B)_+\right]
    = \SL_A(t) - \SL_B(t) - \bigl(\E[A] - \E[B]\bigr) = \SL_A(t) - \SL_B(t).
    \label{eq:hingeneg}
\end{align}
Inserting this in the second integral gives \eqref{eq:hingediff}.
\end{proof}

The next lemma expresses the supremum over $\Fone$ through stop-loss transforms.

\begin{lem}[Convex Lipschitz losses and transforms]
\label{lem:lipdiff}
Let $A$ and $B$ be integrable with $\E[A] = \E[B]$. Then $\SL_A - \SL_B$ is continuous and tends to $0$ at $-\infty$ and at $+\infty$, and
\begin{align}
    \sup_{f \in \Fone}\bigl[\E[f(A)] - \E[f(B)]\bigr] = 2\sup_{t \in \R}\bigl[\SL_A(t) - \SL_B(t)\bigr],
    \label{eq:lipdiff}
\end{align}
a finite nonnegative number.
\end{lem}

\begin{proof}
Put $D \coloneqq \SL_A - \SL_B$. The function $D$ is continuous, as a difference of finite convex functions. It tends to $0$ at $+\infty$, since $\SL_A(t)$ is the integral of $\Prob(A > s)$ over $[t, \infty)$, by \eqref{eq:layercake}, and similarly for $B$. At $-\infty$, by \eqref{eq:hingeneg},
\begin{align}
    D(t) = \E\left[(t - A)_+\right] - \E\left[(t - B)_+\right],
    \notag
\end{align}
and this difference tends to $0$ as $t \to -\infty$ by dominated convergence, since $(t - A)_+ \le |A|$ for $t \le 0$, and similarly for $B$. A continuous function with limit $0$ at both ends is bounded, so the supremum of $D$ is finite, and it is nonnegative. Let $f \in \Fone$. Then $f$ is Lipschitz, so $\E\left[|f(A)|\right]$ and $\E\left[|f(B)|\right]$ are finite, and we obtain
\begin{align}
    \E[f(A)] - \E[f(B)] = \int_\R D(t)\,\alpha_f(\diff t) \le \alpha_f(\R)\sup_{t \in \R} D(t) \le 2\sup_{t \in \R} D(t),
    \notag
\end{align}
the equality by \eqref{eq:hingediff}, the first inequality because $\alpha_f$ is nonnegative, and the last because $\alpha_f(\R) \le 2\Lip(f)$ by Lemma~\ref{lem:hinges}, $\Lip(f) \le 1$, and the supremum is nonnegative. Conversely, for $t \in \R$ the function $x \mapsto |x - t|$ belongs to $\Fone$, and the second identity in \eqref{eq:posparts}, with $A - t$ and then $B - t$ in place of $y$, gives, for every $t \in \R$,
\begin{align}
    \E\left[|A - t|\right] - \E\left[|B - t|\right] = \bigl(2\SL_A(t) - \E[A] + t\bigr) - \bigl(2\SL_B(t) - \E[B] + t\bigr) = 2D(t).
    \notag
\end{align}
Taking the supremum over $t$ proves \eqref{eq:lipdiff}.
\end{proof}

\begin{lem}[Equality for one strictly convex loss]
\label{lem:strict}
Let $\psi(x) = \sqrt{1 + x^2}$. If $X$ and $Z$ are integrable, $X \lecx Z$ and $\E[\psi(X)] = \E[\psi(Z)]$, then $X \sim Z$.
\end{lem}

Lemma~\ref{lem:strict}, used for Corollary~\ref{cor:maximal}, is a special case of \citet[Theorem 3.A.43]{shaked2007stochastic}, which is stated there without proof; we include a short proof for completeness.

\begin{proof}
Since $\psi(x)$ is at most $1 + |x|$ and $X$, $Z$ are integrable, $\E\left[|\psi(X)|\right]$ and $\E\left[|\psi(Z)|\right]$ are finite. The function $\psi$ is twice differentiable with $\psi''(t) = (1 + t^2)^{-3/2}$, which is positive, so $\alpha_\psi$ has density $\psi''$.
By \eqref{eq:slcriterion}, $X \lecx Z$ gives $\E[X] = \E[Z]$ and a nonnegative difference $\SL_Z - \SL_X$ on $\R$, and \eqref{eq:hingediff} at $A = Z$, $B = X$ and $f = \psi$ gives
\begin{align}
    0 = \E[\psi(Z)] - \E[\psi(X)] = \int_\R \bigl(\SL_Z(t) - \SL_X(t)\bigr)\,(1 + t^2)^{-3/2}\,\diff t,
    \notag
\end{align}
the first equality by assumption. The integrand is nonnegative and continuous, since $\SL_X$ and $\SL_Z$ are finite convex functions, hence continuous, and since the density is positive; so the integrand vanishes everywhere and $\SL_Z = \SL_X$ on $\R$. The right derivatives then coincide, so $X \sim Z$ by Lemma~\ref{lem:calculus}.
\end{proof}

The next lemma gives $\Wone$ of symmetric laws through their two-sided tails.

\begin{lem}[Wasserstein distance of symmetric laws]
\label{lem:wsymm}
Let $A$ and $B$ be integrable with symmetric laws and two-sided tails $T_A(t) = \Prob(|A| > t)$ and $T_B(t) = \Prob(|B| > t)$. Then
\begin{align}
    \Wone(A, B) = \int_0^\infty \bigl| T_A(t) - T_B(t) \bigr|\,\diff t,
    \label{eq:wsymm}
\end{align}
and, if $T_A \ge T_B$ on $[0,\infty)$, then $\Wone(A,B) = \E\left[|A|\right] - \E\left[|B|\right]$.
\end{lem}

\begin{proof}
Let $F_A(t) = \Prob(A \le t)$ and $F_B(t) = \Prob(B \le t)$, $t \in \R$, be the distribution functions. On the line, the Wasserstein distance is the area between the two distribution functions,
\begin{align}
    \Wone(A, B) = \int_\R \bigl|F_A(t) - F_B(t)\bigr|\,\diff t,
    \label{eq:wline}
\end{align}
see \citet{vallender1974calculation}. By symmetry, $\Prob(A > t) = \Prob(A < -t)$ for every real $t$, so that for $t \ge 0$,
\begin{align}
    F_A(t) = 1 - \Prob(A > t) = 1 - \frac{\Prob(|A| > t)}{2} = 1 - \frac{T_A(t)}{2},
    \notag
\end{align}
the second equality because $\Prob(|A| > t)$ is the sum of $\Prob(A > t)$ and $\Prob(A < -t)$. For $t < 0$, with $u \coloneqq -t > 0$,
\begin{align}
    F_A(t) = \Prob(A \le -u) = \Prob(A \ge u) = \frac{\Prob(|A| \ge u)}{2} = \frac{T_A(u-)}{2},
    \notag
\end{align}
the second equality by symmetry, the third by the decomposition of $\Prob(|A| \ge u)$ into $\Prob(A \ge u)$ and $\Prob(A \le -u)$ and symmetry, and the last because $T_A(u-) = \Prob(|A| \ge u)$.
The same holds for $B$. Hence
\begin{align}
    \Wone(A, B)
    = \frac12\int_0^\infty \bigl|T_A(t) - T_B(t)\bigr|\,\diff t
    + \frac12\int_0^\infty \bigl|T_A(u-) - T_B(u-)\bigr|\,\diff u
    = \int_0^\infty \bigl|T_A(t) - T_B(t)\bigr|\,\diff t,
    \notag
\end{align}
the first equality by the change of variable $u = -t$ on $(-\infty, 0)$, and the second because $T_A(u-) = T_A(u)$ except at the atoms of $|A|$, which form a countable set, and similarly for $B$, so that the two integrands coincide almost everywhere. This is \eqref{eq:wsymm}. If $T_A \ge T_B$ on $[0,\infty)$, the integrand in \eqref{eq:wsymm} is $T_A - T_B$ and
\begin{align}
    \Wone(A, B) = \int_0^\infty T_A(t)\,\diff t - \int_0^\infty T_B(t)\,\diff t = \E\left[|A|\right] - \E\left[|B|\right],
    \notag
\end{align}
by the first identity in \eqref{eq:layercake} at $|A|$ and at $|B|$ with $t = 0$.
\end{proof}

\section{The least upper bound of the class}
\label{sec:prooflub}

\begin{proof}[Proof of Theorem~\ref{thm:lub}]
We first show that the split level $\rho$ exists, is unique and lies in $(0, 1/2]$, and compute the transform of $\Up$. We then prove \eqref{eq:lub1} by comparing $\SL_X$ with $\SL_\Up$ at every threshold, in the two cases described after Theorem~\ref{thm:lub}, see Figure~\ref{fig:envelope}(a). Finally, \eqref{eq:lub2} follows from the two elements of Proposition~\ref{prop:witnesses}.

For the split level, put
\begin{align}
    \Psi(u) \coloneqq \int_0^\infty \bigl(\eta(t) \wedge u\bigr)\,\diff t, \qquad u \in [0,1],
    \notag
\end{align}
so that \eqref{eq:split} reads $\Psi(\rho) = \mu/2$. For $u \in [0,1]$, the integrand $\eta \wedge u$ of $\Psi(u)$ is dominated by the integrable function $\eta$ and depends continuously on $u$, so $\Psi$ is continuous on $[0,1]$ by dominated convergence. Also $\Psi(0) = 0$, and $\Psi(1) = \mu$ because $\eta \le 1$. By the intermediate value theorem, there is $\rho \in (0, 1)$ with $\Psi(\rho) = \mu/2$. For $u < v$ in $[0,1]$ and $y \in [0,1]$,
\begin{align}
    (y \wedge v) - (y \wedge u) = (v - u) \wedge (y - u)_+ ,
    \notag
\end{align}
as one checks on the three cases $y \le u$, $y \in (u, v]$ and $y > v$, where both sides equal $0$, $y - u$ and $v - u$ respectively. At $y = \eta(t)$ and integrating in $t$,
\begin{align}
    \Psi(v) - \Psi(u) = \int_0^\infty \bigl((v - u) \wedge (\eta(t) - u)_+\bigr)\,\diff t \ge 0.
    \label{eq:phiincrement}
\end{align}
The integrand in \eqref{eq:phiincrement} is positive on $\{\eta > u\}$ and vanishes elsewhere. So $\Psi$ is nondecreasing, and $\Psi(v) > \Psi(u)$ as soon as $\{\eta > u\}$ has positive Lebesgue measure, which holds exactly when $\eta \wedge u$ differs from $\eta$ on a set of positive measure, namely when $\Psi(u) < \mu$. If $u < v$ were two solutions of $\Psi = \mu/2$, then $\Psi(u) = \mu/2$, which is below $\mu$, would give $\Psi(v) > \Psi(u)$, a contradiction; so $\rho$ is unique. Pointwise, the clipping at $1/2$ keeps at least half of $\eta$:
\begin{align}
    \eta \wedge (1/2) \ge \eta/2,
    \qquad \text{so} \qquad
    \Psi(1/2) \ge \frac{\mu}{2} = \Psi(\rho).
    \notag
\end{align}
If $\rho > 1/2$, then $\Psi(1/2) \le \Psi(\rho)$ by monotonicity, so $\Psi(1/2) = \mu/2$ and $1/2$ would be a second solution. Hence $\rho \le 1/2$.

The function $2(\eta \wedge \rho)$ is nonincreasing and right-continuous, like $\eta$, takes values in $[0, 2\rho] \subset [0,1]$, and tends to $0$ at infinity, as every integrable nonincreasing function on $[0,\infty)$ does. It is therefore the two-sided tail of a symmetric law, the law $\Up$ of Definition~\ref{dfn:split}. By \eqref{eq:layercake} at $|\Up|$ with $t = 0$, then \eqref{eq:split},
\begin{align}
    \E\left[|\Up|\right] = \int_0^\infty \Prob(|\Up| > s)\,\diff s = \int_0^\infty 2\bigl(\eta(s) \wedge \rho\bigr)\,\diff s = \mu,
    \notag
\end{align}
so $\Up$ is integrable, and $\E[\Up] = 0$ by Lemma~\ref{lem:calculus}. For $t \ge 0$, by \eqref{eq:symm} at $\Up$, then \eqref{eq:layercake} at $|\Up|$,
\begin{align}
    \SL_\Up(t)
    = \frac12\,\E\left[(|\Up| - t)_+\right]
    = \frac12\int_t^\infty 2\bigl(\eta(s) \wedge \rho\bigr)\,\diff s
    = \int_t^\infty \bigl(\eta(s) \wedge \rho\bigr)\,\diff s,
    \label{eq:slupsilon}
\end{align}
which is the last claim of the theorem.

Next, let $X \in \cls(\eta)$ and let $p$ be its right tail on $[0,\infty)$. Then $p$ is nonincreasing, $p \le \eta$ because $\{X > t\} \subset \{|X| > t\}$, and the integral of $p$ is at most $\mu/2$ by \eqref{eq:halfmass}. Fix $t \ge 0$; two cases occur. Suppose first $p(t) \le \rho$. For $s \ge t$, monotonicity and the tail bound give
\begin{align}
    p(s) \le p(t) \le \rho,
    \qquad
    p(s) \le \eta(s),
    \qquad \text{so that} \qquad
    p(s) \le \eta(s) \wedge \rho,
    \notag
\end{align}
and, integrating over $[t, \infty)$,
\begin{align}
    \SL_X(t) = \int_t^\infty p(s)\,\diff s \le \int_t^\infty \bigl(\eta(s) \wedge \rho\bigr)\,\diff s = \SL_\Up(t),
    \label{eq:caselow}
\end{align}
the first equality by \eqref{eq:layercake} at $X$ and the last by \eqref{eq:slupsilon}. Suppose now $p(t) > \rho$. For $s \in [0,t]$, by the monotonicity of $p$,
\begin{align}
    \eta(s) \wedge \rho \le \rho < p(t) \le p(s),
    \notag
\end{align}
and therefore, splitting the integral of $p$ at $t$,
\begin{align}
    \SL_X(t)
    &= \int_0^\infty p(s)\,\diff s - \int_0^t p(s)\,\diff s
    \notag\\
    &\le \frac{\mu}{2} - \int_0^t \bigl(\eta(s) \wedge \rho\bigr)\,\diff s
    = \int_t^\infty \bigl(\eta(s) \wedge \rho\bigr)\,\diff s = \SL_\Up(t),
    \label{eq:casehigh}
\end{align}
the first equality by \eqref{eq:layercake} at $X$, the inequality by \eqref{eq:halfmass} and the pointwise comparison on $[0,t]$, the second equality by \eqref{eq:split}, and the last by \eqref{eq:slupsilon}. In both cases $\SL_X(t) \le \SL_\Up(t)$; this proves $\SL_X \le \SL_\Up$ on $[0,\infty)$. The two cases say that the right tails of $X$ and $\Up$ cross at most once on $[0, \infty)$, and the comparison of areas is the one-crossing criterion for the increasing convex order \citep[Theorem 4.A.22(a)]{shaked2007stochastic}, applied to $X_+$ and $\Up_+$. The variable $-X$ is centered and has the same two-sided tail as $X$, so $-X \in \cls(\eta)$ and $\SL_{-X} \le \SL_\Up$ on $[0,\infty)$ as well. For $u > 0$,
\begin{align}
    \SL_X(-u) = u + \SL_{-X}(u) \le u + \SL_\Up(u) = u + \SL_{-\Up}(u) = \SL_\Up(-u),
    \label{eq:caseneg}
\end{align}
the first equality by the first identity in \eqref{eq:reflect} at $X$, the inequality by the bound just proved at $-X$, the second equality by $\SL_{-\Up} = \SL_\Up$, which holds by Lemma~\ref{lem:calculus} since $\Up$ is symmetric, and the last by \eqref{eq:reflect} at $\Up$. Thus, by \eqref{eq:caselow}, \eqref{eq:casehigh} and \eqref{eq:caseneg}, $\SL_X \le \SL_\Up$ on $\R$, and $\E[X] = 0$, which is $\E[\Up]$; by \eqref{eq:slcriterion}, $X \lecx \Up$, which is the first claim \eqref{eq:lub1} of Theorem~\ref{thm:lub}.

It remains to prove \eqref{eq:lub2}. Let $Z$ be integrable with $X \lecx Z$ for every $X \in \cls(\eta)$; then $X^\star \lecx Z$ and $-X^\star \lecx Z$ for the two elements of Proposition~\ref{prop:witnesses}. By \eqref{eq:slcriterion}, $\E[Z] = 0$ and $\SL_Z$ lies above $\SL_{X^\star}$ and $\SL_{-X^\star}$, which equal $\SL_\Up$ on $[0,\infty)$ and on $(-\infty, 0]$ respectively, by \eqref{eq:witnesspos} and \eqref{eq:witnessneg}, proved below from \eqref{eq:slupsilon} and \eqref{eq:reflect} only. So $\SL_\Up \le \SL_Z$ on $\R$, and $\Up \lecx Z$ by \eqref{eq:slcriterion}, which concludes the proof.
\end{proof}

\begin{proof}[Proof of Proposition~\ref{prop:witnesses}]
We first check that \eqref{eq:witness} defines a law, then that this law is a centered element of the class, then compute its transform on each half-line, and finally derive \eqref{eq:join} and \eqref{eq:criterion}.

The two functions $\eta \wedge \rho$ and $(\eta - \rho)_+$ in \eqref{eq:witness} are nonincreasing and right-continuous, like $\eta$, and tend to $0$ at infinity. They are therefore the right tail $t \mapsto \Prob(X^\star > t)$ and the left tail $t \mapsto \Prob(X^\star < -t)$ of a law on $\R$ provided their values at $0$ sum to at most $1$, the remaining mass being placed at the origin. Every real $a$ is the sum of $a \wedge \rho$ and $(a - \rho)_+$, so that
\begin{align}
    \bigl(\eta(t) \wedge \rho\bigr) + \bigl(\eta(t) - \rho\bigr)_+ = \eta(t),
    \qquad t \ge 0.
    \notag
\end{align}
At $t = 0$ the two values sum to $\eta(0) \le 1$, so the law $X^\star$ exists, with mass $1 - \eta(0)$ at the origin; and for every $t \ge 0$ it gives
\begin{align}
    \Prob(|X^\star| > t) = \Prob(X^\star > t) + \Prob(X^\star < -t) = \eta(t).
    \notag
\end{align}
By \eqref{eq:layercake} at $X^\star$ and at $-X^\star$ with $t = 0$,
\begin{align}
    \E[X^\star_+] = \int_0^\infty \bigl(\eta(t) \wedge \rho\bigr)\,\diff t = \frac{\mu}{2},
    \qquad
    \E[X^\star_-] = \int_0^\infty \bigl(\eta(t) - \rho\bigr)_+\,\diff t = \int_0^\infty \eta(t)\,\diff t - \frac{\mu}{2} = \frac{\mu}{2},
    \label{eq:witnessmeans}
\end{align}
the second equality in the first chain by \eqref{eq:split}; in the second chain, the second equality by the decomposition of $\eta(t)$ just used and \eqref{eq:split}. So $X^\star$ and $-X^\star$ are centered and belong to $\cls(\eta)$.

Turning to the transforms, for $t \ge 0$,
\begin{align}
    \SL_{X^\star}(t) = \int_t^\infty \Prob(X^\star > s)\,\diff s = \int_t^\infty \bigl(\eta(s) \wedge \rho\bigr)\,\diff s = \SL_\Up(t),
    \label{eq:witnesspos}
\end{align}
the first equality by \eqref{eq:layercake} at $X^\star$ and the last by \eqref{eq:slupsilon}. For $u \ge 0$,
\begin{align}
    \SL_{-X^\star}(-u) = u + \SL_{X^\star}(u) = u + \SL_\Up(u) = \SL_\Up(-u),
    \label{eq:witnessneg}
\end{align}
the first equality by the first identity in \eqref{eq:reflect} at $-X^\star$, the second by \eqref{eq:witnesspos}, and the last by \eqref{eq:reflect} at $\Up$ together with $\SL_{-\Up} = \SL_\Up$. Thus $\SL_{X^\star} = \SL_\Up$ on $[0,\infty)$ and $\SL_{-X^\star} = \SL_\Up$ on $(-\infty, 0]$.

Next, by \eqref{eq:lub1} and \eqref{eq:slcriterion}, $\SL_{X^\star} \le \SL_\Up$ and $\SL_{-X^\star} \le \SL_\Up$ on $\R$. Together with \eqref{eq:witnesspos} and \eqref{eq:witnessneg}, this gives
\begin{align}
    \SL_{X^\star}(t) \vee \SL_{-X^\star}(t) =
    \begin{cases}
        \SL_{X^\star}(t) = \SL_\Up(t) & \text{if } t \ge 0, \\
        \SL_{-X^\star}(t) = \SL_\Up(t) & \text{if } t \le 0,
    \end{cases}
    \notag
\end{align}
which is \eqref{eq:join}, see Figure~\ref{fig:envelope}(d).

Finally, let $Z$ be integrable. If $X \lecx Z$ for every element of the class, then $X^\star \lecx Z$ and $-X^\star \lecx Z$, since both are elements. Conversely, suppose $X^\star \lecx Z$ and $-X^\star \lecx Z$. By \eqref{eq:slcriterion}, $\E[Z] = 0$ and $\SL_Z$ lies above $\SL_{X^\star}$ and $\SL_{-X^\star}$ on $\R$, hence above their maximum, which is $\SL_\Up$ by \eqref{eq:join}. So $\Up \lecx Z$ by \eqref{eq:slcriterion}, and every $X \in \cls(\eta)$, dominated by $\Up$ by \eqref{eq:lub1}, is then dominated by $Z$. This proves \eqref{eq:criterion}. If moreover the law of $Z$ is symmetric, then $\E[Z] = 0$ and $\SL_{-Z} = \SL_Z$ by Lemma~\ref{lem:calculus}, and for $u \ge 0$, by \eqref{eq:reflect} at $\Up$ and at $Z$,
\begin{align}
    \SL_\Up(-u) = u + \SL_\Up(u),
    \qquad
    \SL_Z(-u) = u + \SL_Z(u).
    \notag
\end{align}
So $\SL_\Up \le \SL_Z$ on $[0,\infty)$ implies $\SL_\Up \le \SL_Z$ on $\R$, hence $\Up \lecx Z$ by \eqref{eq:slcriterion} and the left side of \eqref{eq:criterion}; conversely, $\Up \lecx Z$ gives $\SL_\Up \le \SL_Z$ on $\R$ by \eqref{eq:slcriterion}.
\end{proof}

\begin{proof}[Proof of Proposition~\ref{prop:rectangle}]
We first show that conditions (i) and (ii) are equivalent. The law $\Up$ is centered, so it belongs to $\cls(\eta)$ if and only if its two-sided tail lies below $\eta$:
\begin{align}
    2\bigl(\eta(t) \wedge \rho\bigr) \le \eta(t) \qquad \text{for every } t \ge 0.
    \notag
\end{align}
At a point where $\eta(t) \le \rho$ this reads $2\eta(t) \le \eta(t)$, so that $\eta(t) = 0$; at a point where $\eta(t) > \rho$ it reads $2\rho \le \eta(t)$. So $\Up \in \cls(\eta)$ if and only if $\eta$ takes no value in $(0, 2\rho)$: (i) and (ii) are equivalent.

Next, assume that $\eta$ takes no value in $(0,2\rho)$, and put
\begin{align}
    T \coloneqq \inf\{t \ge 0 \colon \eta(t) = 0\}.
    \notag
\end{align}
Since $\eta$ tends to $0$ at infinity and takes no value in $(0, 2\rho)$, it vanishes from some point on, so $T < \infty$. Also $T > 0$, since $T = 0$ would give $\eta(0) = 0$ by right-continuity, hence $\eta = 0$ and $\mu = 0$. By monotonicity, $\eta = 0$ on $(T, \infty)$, and $\eta(T) = 0$ by right-continuity; on $[0, T)$, $\eta > 0$, hence $\eta \ge 2\rho$. Consequently $\eta \wedge \rho$ equals $\rho$ on $[0, T)$ and $0$ beyond, and \eqref{eq:split} reads $\rho T = \mu/2$. Then
\begin{align}
    \mu = \int_0^T \eta(t)\,\diff t \ge 2\rho T = \mu,
    \notag
\end{align}
so that equality holds and $\eta = 2\rho$ almost everywhere on $[0,T)$, hence everywhere on $[0,T)$ by right-continuity. This is \eqref{eq:rectangle} with $\gamma = 2\rho$, which lies in $(0,1]$.

Conversely, let $\eta$ be the rectangular envelope \eqref{eq:rectangle}. Then
\begin{align}
    \mu = \gamma T,
    \qquad
    \Psi(u) = T\,(u \wedge \gamma),
    \qquad u \in [0,1],
    \notag
\end{align}
so $\Psi(u) = \mu/2$ reads $u \wedge \gamma = \gamma/2$, whose unique solution is $\rho = \gamma/2$. The envelope takes the values $0$ and $\gamma = 2\rho$ only, so $\Up \in \cls(\eta)$ by the equivalence of the first two conditions. The two-sided tail $2(\eta \wedge \rho)$ of $\Up$ equals $\gamma$ on $[0, T)$ and $0$ beyond, which is the two-sided tail of the symmetric law with mass $\gamma/2$ at each of $\pm T$ and $1 - \gamma$ at $0$.

Finally, suppose that an element $Z \in \cls(\eta)$ satisfies $X \lecx Z$ for every $X \in \cls(\eta)$. Then $Z \lecx \Up$ by \eqref{eq:lub1} and $\Up \lecx Z$ by \eqref{eq:lub2}, so $Z \sim \Up$, since $\lecx$ is a partial order on integrable laws, see Section~\ref{sec:prelim}. Thus $\Up \in \cls(\eta)$, and $\eta$ is rectangular by the two equivalences proved above.
\end{proof}

\begin{proof}[Proof of Proposition~\ref{prop:mean}]
We follow the proof of Theorem~\ref{thm:lub}. We first construct the two levels and the law $\Up_m$, then bound the stop-loss transform of an element on each half-line, and finally show that $X_m^+$ and $X_m^-$ attain the two bounds. Throughout, the two bounds of \eqref{eq:halfmassm} are denoted by
\begin{align}
    A_+ \coloneqq \frac{\mu + m}{2},
    \qquad
    A_- \coloneqq \frac{\mu - m}{2},
    \qquad \text{so that} \qquad
    A_+ + A_- = \mu,
    \qquad
    A_+ - A_- = m,
    \label{eq:budgets}
\end{align}
and both lie in $[0, \mu]$ since $|m| \le \mu$.

\medskip
For the levels, let $\Psi$ be the function defined in the proof of Theorem~\ref{thm:lub}, so that \eqref{eq:splitm} reads
\begin{align}
    \Psi(\rho_+) = A_+,
    \qquad
    \Psi(\rho_-) = A_- .
    \notag
\end{align}
As shown there, $\Psi$ is continuous and nondecreasing on $[0,1]$, with $\Psi(0) = 0$. Moreover $\Psi\bigl(\eta(0)\bigr) = \mu$, since $\eta \le \eta(0)$. By the intermediate value theorem, each of the two equations has a solution in $[0, \eta(0)]$. Its solutions form a closed set, by continuity, which has a smallest element. So $\rho_+$ and $\rho_-$ exist, and both are at most $\eta(0)$. When $|m| < \mu$, both $A_+$ and $A_-$ are smaller than $\mu$. As shown after \eqref{eq:phiincrement}, $\Psi(v) > \Psi(u)$ for $u < v$ in $[0,1]$ as soon as $\Psi(u) < \mu$, so each equation then has exactly one solution.

\medskip
The two levels satisfy $\rho_+ + \rho_- \le \eta(0)$. Let $h \coloneqq \eta(0)$, positive since $\mu > 0$. For $y, r \in [0, h]$,
\begin{align}
    \bigl(y \wedge (h - r)\bigr) + (y \wedge r) \ge y .
    \notag
\end{align}
Indeed, if $y \le r$, the second term is $y$; if $y \le h - r$, the first term is $y$; otherwise the two terms are $h - r$ and $r$, of sum $h \ge y$. At $y = \eta(t)$ and $r = \rho_-$, and integrating in $t$,
\begin{align}
    \Psi(h - \rho_-) + \Psi(\rho_-) \ge \mu,
    \qquad \text{so that} \qquad
    \Psi(h - \rho_-) \ge \mu - A_- = A_+ = \Psi(\rho_+),
    \notag
\end{align}
by \eqref{eq:budgets}. If $h - \rho_-$ were smaller than $\rho_+$, the monotonicity of $\Psi$ would give $\Psi(h - \rho_-) \le \Psi(\rho_+)$, hence $\Psi(h - \rho_-) = A_+$, and $\rho_+$ would not be the smallest solution. So
\begin{align}
    \rho_+ \le \eta(0) - \rho_-,
    \qquad \text{that is,} \qquad
    \rho_+ + \rho_- \le \eta(0) \le 1 .
    \label{eq:levelsum}
\end{align}

\medskip
The functions $\eta \wedge \rho_+$ and $\eta \wedge \rho_-$ are nonincreasing and right-continuous, and tend to $0$ at infinity. Their values at $0$ are $\rho_+$ and $\rho_-$, since both levels are at most $\eta(0)$, and their sum is at most $1$ by \eqref{eq:levelsum}. They are therefore the right tail and the left tail of a law $\Up_m$ on $\R$, with mass $1 - \rho_+ - \rho_-$ at the origin. By the first identity in \eqref{eq:layercake} at $\Up_m$ and at $-\Up_m$, which holds for every real random variable by Lemma~\ref{lem:calculus}, for $t \ge 0$,
\begin{align}
    \SL_{\Up_m}(t) = \int_t^\infty \bigl(\eta(s) \wedge \rho_+\bigr)\,\diff s,
    \qquad
    \SL_{-\Up_m}(t) = \int_t^\infty \bigl(\eta(s) \wedge \rho_-\bigr)\,\diff s .
    \label{eq:slupmproof}
\end{align}
\looseness=-1 At $t = 0$, these are the means of the positive and negative parts of $\Up_m$. So $\Up_m$ is integrable and, by \eqref{eq:splitm},
\begin{align}
    \E\left[(\Up_m)_+\right] = A_+,
    \qquad
    \E\left[(\Up_m)_-\right] = A_-,
    \qquad
    \E[\Up_m] = A_+ - A_- = m .
    \notag
\end{align}
For negative thresholds we use the first identity in \eqref{eq:reflect} in the form valid for every mean. For real $y$ and $u$, $(y + u)_+ = (y + u) + (-y - u)_+$, so that, for every integrable $Y$ with $\E[Y] = m$,
\begin{align}
    \SL_Y(-u) = m + u + \SL_{-Y}(u),
    \qquad u \in \R .
    \label{eq:reflectm}
\end{align}
At $Y = \Up_m$, with \eqref{eq:slupmproof}, this gives the second formula of \eqref{eq:slupm}; the first is in \eqref{eq:slupmproof}.

\medskip
Next, let $X \in \cls_m(\eta)$, with one-sided tails
\begin{align}
    p(s) \coloneqq \Prob(X > s),
    \qquad
    q(s) \coloneqq \Prob(X < -s),
    \qquad s \ge 0 .
    \notag
\end{align}
Both are nonincreasing, and $p + q \le \eta$ since their sum is the two-sided tail of $X$. By \eqref{eq:layercake} at $X$ and at $-X$ with $t = 0$, then \eqref{eq:halfmassm},
\begin{align}
    \int_0^\infty p(s)\,\diff s = \E[X_+] \le A_+,
    \qquad
    \int_0^\infty q(s)\,\diff s = \E[X_-] \le A_- .
    \label{eq:pqbudgets}
\end{align}
Fix $t \ge 0$. If $p(t) \le \rho_+$, then $p \le \eta \wedge \rho_+$ on $[t, \infty)$, by monotonicity and since $p \le \eta$, so that
\begin{align}
    \SL_X(t) = \int_t^\infty p(s)\,\diff s \le \int_t^\infty \bigl(\eta(s) \wedge \rho_+\bigr)\,\diff s .
    \label{eq:caselowm}
\end{align}
If $p(t) > \rho_+$, then $p(s) \ge p(t) > \rho_+ \ge \eta(s) \wedge \rho_+$ for $s \in [0, t]$, and therefore
\begin{align}
    \SL_X(t)
    &= \int_0^\infty p(s)\,\diff s - \int_0^t p(s)\,\diff s
    \notag\\
    &\le A_+ - \int_0^t \bigl(\eta(s) \wedge \rho_+\bigr)\,\diff s
    = \int_t^\infty \bigl(\eta(s) \wedge \rho_+\bigr)\,\diff s,
    \label{eq:casehighm}
\end{align}
the inequality by \eqref{eq:pqbudgets} and the equality by \eqref{eq:splitm}. In both cases, by \eqref{eq:slupmproof},
\begin{align}
    \SL_X(t) \le \SL_{\Up_m}(t),
    \qquad t \ge 0 .
    \label{eq:posm}
\end{align}
The same two cases, with $q$, $\rho_-$ and $A_-$ in place of $p$, $\rho_+$ and $A_+$, give
\begin{align}
    \SL_{-X}(u) = \int_u^\infty q(s)\,\diff s \le \int_u^\infty \bigl(\eta(s) \wedge \rho_-\bigr)\,\diff s = \SL_{-\Up_m}(u),
    \qquad u \ge 0,
    \notag
\end{align}
and \eqref{eq:reflectm}, at $X$ and at $\Up_m$, turns this into a bound at negative thresholds:
\begin{align}
    \SL_X(-u) = m + u + \SL_{-X}(u) \le m + u + \SL_{-\Up_m}(u) = \SL_{\Up_m}(-u),
    \qquad u \ge 0 .
    \label{eq:negm}
\end{align}
By \eqref{eq:posm} and \eqref{eq:negm}, $\SL_X \le \SL_{\Up_m}$ on $\R$. Since $\E[X] = m = \E[\Up_m]$, the criterion \eqref{eq:slcriterion} gives $X \lecx \Up_m$.

\medskip
It remains to treat the two elements of the statement. The functions $\eta \wedge \rho_+$ and $(\eta - \rho_+)_+$ are nonincreasing and right-continuous, tend to $0$ at infinity, and their sum is $\eta$. As in the proof of Proposition~\ref{prop:witnesses}, they are the right tail and the left tail of a law $X_m^+$ with two-sided tail $\eta$ and mass $1 - \eta(0)$ at the origin, and
\begin{align}
    \E\left[(X_m^+)_+\right] = \int_0^\infty \bigl(\eta(t) \wedge \rho_+\bigr)\,\diff t = A_+,
    \qquad
    \E\left[(X_m^+)_-\right] = \mu - A_+ = A_-,
    \notag
\end{align}
so that $\E[X_m^+] = m$ by \eqref{eq:budgets}, and $X_m^+ \in \cls_m(\eta)$. In the same way, the law $X_m^-$ with left tail $\eta \wedge \rho_-$ and right tail $(\eta - \rho_-)_+$ has two-sided tail $\eta$ and
\begin{align}
    \E\left[(X_m^-)_-\right] = A_-,
    \qquad
    \E\left[(X_m^-)_+\right] = \mu - A_- = A_+,
    \notag
\end{align}
so that $X_m^- \in \cls_m(\eta)$ as well. In particular the class is not empty. By \eqref{eq:layercake} at $X_m^+$ and at $-X_m^-$, then \eqref{eq:slupmproof} and \eqref{eq:reflectm}, for $t \ge 0$,
\begin{align}
    \SL_{X_m^+}(t) &= \int_t^\infty \bigl(\eta(s) \wedge \rho_+\bigr)\,\diff s = \SL_{\Up_m}(t),
    \notag\\
    \SL_{X_m^-}(-t) &= m + t + \int_t^\infty \bigl(\eta(s) \wedge \rho_-\bigr)\,\diff s = \SL_{\Up_m}(-t) .
    \notag
\end{align}
Finally, let $Z$ be integrable with $X \lecx Z$ for every $X \in \cls_m(\eta)$. By \eqref{eq:slcriterion} at $X_m^+$ and at $X_m^-$, $\E[Z] = m$, and $\SL_Z$ lies above $\SL_{X_m^+}$ and $\SL_{X_m^-}$, which equal $\SL_{\Up_m}$ on $[0, \infty)$ and on $(-\infty, 0]$ respectively. So $\SL_{\Up_m} \le \SL_Z$ on $\R$, and $\Up_m \lecx Z$ by \eqref{eq:slcriterion}.
\end{proof}

\begin{proof}[Proof of Proposition~\ref{prop:septails}]
Let $\mathcal{A}$ be the set of laws with mean $m$, right tail at most $\eta_+$ and left tail at most $\eta_-$ on $[0, \infty)$, and put
\begin{align}
    A_+ \coloneqq \mu_+ \wedge (\mu_- + m),
    \qquad
    A_- \coloneqq \mu_- \wedge (\mu_+ - m),
    \qquad
    A_+ - A_- = m .
    \notag
\end{align}
Both are nonnegative, since $-\mu_- \le m \le \mu_+$, and the last identity holds in each of the two cases $\mu_+ \le \mu_- + m$, where $A_+$ and $A_-$ are $\mu_+$ and $\mu_+ - m$, and $\mu_+ > \mu_- + m$, where they are $\mu_- + m$ and $\mu_-$. Let $\rho_+$ and $\rho_-$ be the smallest levels in $[0,1]$ such that $\eta_+ \wedge \rho_+$ and $\eta_- \wedge \rho_-$ have integrals $A_+$ and $A_-$. They exist as in the proof of Proposition~\ref{prop:mean}, with $\rho_+ \le \eta_+(0)$ and $\rho_- \le \eta_-(0)$, and in each of the two cases one of them is not clipped: $\eta_+ \wedge \rho_+ = \eta_+$ in the first, and $\eta_- \wedge \rho_- = \eta_-$ in the second.

\medskip
Since $\eta_+(0) + \eta_-(0) \le 1$, the functions $\eta_+ \wedge \rho_+$ and $\eta_- \wedge \rho_-$ are the right tail and the left tail of a law $Z$, whose positive and negative parts have means $A_+$ and $A_-$. So $\E[Z] = m$ and $Z \in \mathcal{A}$. Let $X \in \mathcal{A}$, with one-sided tails $p \le \eta_+$ and $q \le \eta_-$ as above. Then
\begin{align}
    \E[X_+] \le \mu_+,
    \qquad
    \E[X_+] = m + \E[X_-] \le m + \mu_-,
    \qquad \text{so that} \qquad
    \int_0^\infty p(s)\,\diff s \le A_+,
    \notag
\end{align}
and, in the same way, the integral of $q$ is at most $A_-$. The two cases \eqref{eq:caselowm} and \eqref{eq:casehighm}, with $\eta_+$ in place of $\eta$, give $\SL_X \le \SL_Z$ on $[0,\infty)$. Applied to $q$ with $\eta_-$, $\rho_-$ and $A_-$, they give $\SL_{-X} \le \SL_{-Z}$ on $[0, \infty)$, hence $\SL_X \le \SL_Z$ on $(-\infty, 0]$ by \eqref{eq:reflectm}. So $X \lecx Z$ by \eqref{eq:slcriterion}: the law $Z$ of \eqref{eq:septails} is the largest element of $\mathcal{A}$.
\end{proof}

\section{Spreading an element to the envelope}
\label{sec:proofspread}

\begin{figure}[t]
\centering
\includegraphics[width=\textwidth]{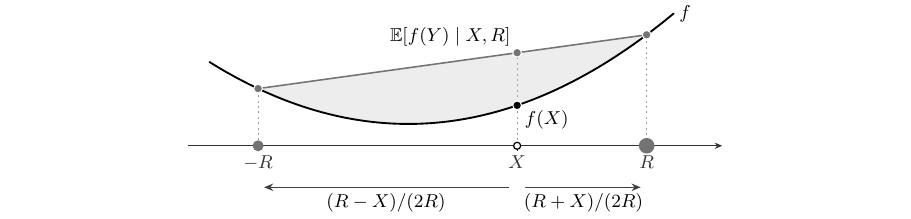}
\caption{Spreading a point to the ends of its segment, as in Proposition~\ref{prop:spread}. Given $X$ and a radius $R \ge |X|$, the spread variable $Y$ equals $R$ with probability $(R + X)/(2R)$ and $-R$ otherwise, so that its conditional mean is $X$; the two atoms are drawn with areas proportional to these probabilities. For a convex $f$, the conditional expectation of $f(Y)$ is the value at $X$ of the chord of $f$ over $[-R, R]$, which lies above $f(X)$ (shaded), see \eqref{eq:chord}.}
\label{fig:spread}
\end{figure}

\begin{proof}[Proof of Proposition~\ref{prop:spread}]
We first couple $|X|$ with a radius $R$ so that $|X| \le R$ almost surely, by a quantile coupling, and then spread $X$ to the ends of $[-R, R]$, as described after Proposition~\ref{prop:spread}. Finally, we compare the expectations of a convex function under $X$ and under the spread variable.

\medskip
Let $F(t) \coloneqq \Prob(|X| \le t)$ and $F_R(t) \coloneqq 1 - \eta(t)$, $t \ge 0$, be the distribution functions of $|X|$ and of a radius with tail $\eta$, and let $F^{-1}$ and $F_R^{-1}$ be their quantile functions, the usual left-continuous inverses,
\begin{align}
    F^{-1}(u) \coloneqq \inf\{t \ge 0 \colon F(t) \ge u\},
    \qquad
    F_R^{-1}(u) \coloneqq \inf\{t \ge 0 \colon F_R(t) \ge u\},
    \qquad u \in (0,1).
    \notag
\end{align}
The tail bound is the usual stochastic order between $|X|$ and the radius \citep[Section 1.A]{shaked2007stochastic}, in which $X$ is below $Y$ when $\Prob(X > t) \le \Prob(Y > t)$ for every $t \in \R$, and it orders the quantile functions in the opposite way:
\begin{align}
    \Prob(|X| > t) \le \eta(t)
    \ \Longleftrightarrow \
    F(t) \ge F_R(t),
    \quad t \ge 0,
    \qquad \text{so that} \qquad
    F^{-1}(u) \le F_R^{-1}(u),
    \quad u \in (0,1),
    \notag
\end{align}
since $F^{-1}(u) \le t$ if and only if $u \le F(t)$; see \citet[(1.A.12)]{shaked2007stochastic}, stated there for right-continuous inverses. Theorem 1.A.1 of \citet{shaked2007stochastic} couples copies of $|X|$ and $R$ through a common uniform variable; since $X$ is given, we use instead the distributional transform of $|X|$. Let $V$ be uniform on $(0,1)$ and independent of $X$, on an enlargement of the space, and put
\begin{align}
    U \coloneqq F(|X|-) + V\bigl(F(|X|) - F(|X|-)\bigr),
    \qquad
    R \coloneqq F_R^{-1}(U),
    \label{eq:disttransform}
\end{align}
where $F(t-)$ is the left limit of $F$ at $t$, with $F(0-) = 0$. The variable $U$ in \eqref{eq:disttransform} is uniform on $(0,1)$ and $F^{-1}(U) = |X|$ almost surely \citep[Proposition 2.1]{ruschendorf2009distributional}. By the quantile transform, $R$ has the tail $\eta$, and the order of the quantile functions puts it above $|X|$:
\begin{align}
    \Prob(R > t) = \eta(t),
    \quad t \ge 0,
    \qquad
    R = F_R^{-1}(U) \ge F^{-1}(U) = |X|
    \quad \text{almost surely.}
    \notag
\end{align}

\medskip
It remains to spread $X$ to the ends of the segment. Let $W$ be uniform on $(0,1)$ and independent of $(X, V)$. On $\{R > 0\}$ put
\begin{align}
    Y \coloneqq
    \begin{cases}
        R & \text{if } W \le (R + X)/(2R), \\
        -R & \text{otherwise},
    \end{cases}
    \notag
\end{align}
and on $\{R = 0\}$, where $X = 0$ because $|X| \le R$, put $Y \coloneqq 0$. The threshold in the definition of $Y$ lies in $[0,1]$ because $|X| \le R$. Since $W$ is independent of $(X, R)$, on $\{R > 0\}$,
\begin{align}
    \Prob(Y = R \mid X, R) = \frac{R + X}{2R},
    \qquad
    \Prob(Y = -R \mid X, R) = \frac{R - X}{2R},
    \notag
\end{align}
and therefore, on the event $\{R > 0\}$,
\begin{align}
    \E[Y \mid X, R] = R\,\frac{R + X}{2R} - R\,\frac{R - X}{2R} = \frac{(R + X) - (R - X)}{2} = X,
    \label{eq:condmean}
\end{align}
while on $\{R = 0\}$ both sides of \eqref{eq:condmean} vanish. This is \eqref{eq:spreadmean}. Taking expectations in \eqref{eq:condmean}, which is allowed since $|Y| = R$ is integrable, and using $|Y| = R$ once more, we get
\begin{align}
    \E[Y] = \E[X] = 0,
    \qquad
    \Prob(|Y| > t) = \Prob(R > t) = \eta(t),
    \quad t \ge 0 .
    \notag
\end{align}
So $Y \in \cls(\eta)$, and $Y$ is full.

\medskip
Now let $f$ be convex and let $\ell$ be an affine function with $\ell \le f$. Since $f(Y) \ge \ell(Y)$ and $\ell(Y)$ is integrable, $\E[f(Y) \mid X, R]$ is well defined with values in $(-\infty, \infty]$, and on $\{R > 0\}$,
\begin{align}
    \E\left[f(Y) \mid X, R\right]
    = \frac{R + X}{2R}\,f(R) + \frac{R - X}{2R}\,f(-R)
    \ge f\Bigl(\frac{R + X}{2R}\,R + \frac{R - X}{2R}\,(-R)\Bigr) = f(X) .
    \label{eq:chord}
\end{align}
The first equality holds by the two conditional probabilities above. The inequality is the convexity of $f$, the two weights being nonnegative with sum $1$, as in Figure~\ref{fig:spread}, and the last equality is \eqref{eq:condmean}. On $\{R = 0\}$, both sides of \eqref{eq:chord} equal $f(0)$. Taking expectations in \eqref{eq:chord} gives
\begin{align}
    \E[f(Y)] \ge \E[f(X)],
    \notag
\end{align}
both sides being well defined in $(-\infty, \infty]$. Since $f$ is an arbitrary convex function, this is $X \lecx Y$.
\end{proof}

\begin{proof}[Proof of Corollary~\ref{cor:maximal}]
We show that an element that is not full is not maximal, and then that a full element is maximal.

\medskip
Let $X \in \cls(\eta)$ be an element that is not full. Proposition~\ref{prop:spread} gives an element $Y$ of the class whose two-sided tail is $\eta$, with $X \lecx Y$. Since the two-sided tail of $X$ is not $\eta$, the laws of $X$ and $Y$ differ, so the implication of Corollary~\ref{cor:maximal} fails at $Z = Y$, and $X$ is not maximal.

\medskip
Conversely, let $X$ be full and let $Z \in \cls(\eta)$ satisfy $X \lecx Z$. Let $\psi$ be the function of Lemma~\ref{lem:strict}, a convex even function, nondecreasing on $[0,\infty)$, with $\psi(x) \le 1 + |x|$. By Proposition~\ref{prop:spread} applied to $Z$, $|Z|$ and $R$ can be coupled so that $|Z| \le R$ almost surely. We compare the expectations of $\psi$:
\begin{align}
    \E[\psi(Z)] = \E[\psi(|Z|)] \le \E[\psi(R)] = \E[\psi(|X|)] = \E[\psi(X)] \le \E[\psi(Z)] .
    \notag
\end{align}
The first and the third equalities hold because $\psi$ is even. The first inequality holds by the coupling and the monotonicity of $\psi$ on $[0,\infty)$, and the second equality because $|X| \sim R$, $X$ being full. The last inequality holds by $X \lecx Z$, since $\psi$ is convex. All terms are finite, since $R$, $X$ and $Z$ are integrable. Hence $\E[\psi(X)] = \E[\psi(Z)]$, and $Z \sim X$ by Lemma~\ref{lem:strict}. This is the implication of Corollary~\ref{cor:maximal}, so $X$ is maximal in the class $\cls(\eta)$.
\end{proof}

\section{The upper expectation of a convex loss}
\label{sec:proofvalue}

\begin{proof}[Proof of Theorem~\ref{thm:value}]
We first prove that $\E[f(X)]$ is finite for every element and that, by Proposition~\ref{prop:spread}, the supremum \eqref{eq:ebar} may be taken over the full elements. We then write $\E[f(Y)]$, for a full $Y$, as an affine functional of its sign rule whose coefficient is the chord slope. We maximize it under the centering constraint by the bathtub principle \citep[Theorem 1.14]{lieb2001analysis}, which gives the median rule. Finally, we treat the maximizers that are not full, and we prove the duality, in which $\lambda$ is a Lagrange multiplier for the centering constraint.

Let $\ell$ be an affine function with $\ell \le f$, and let
\begin{align}
    \|f\|_r \coloneqq \max_{|x| \le r} |f(x)|,
    \qquad r \ge 0,
    \notag
\end{align}
a nondecreasing function of $r$. For $|x| \le r$, since the affine function $\ell$ is monotone on $[-r, r]$ and the convex function $f$ is at most its value at one of the two ends of $[-r,r]$,
\begin{align}
    \ell(r) \wedge \ell(-r) \le \ell(x) \le f(x) \le f(r) \vee f(-r),
    \notag
\end{align}
so that, taking the supremum over $|x| \le r$,
\begin{align}
    \|f\|_r \le |f(r)| + |f(-r)| + |\ell(r)| + |\ell(-r)|.
    \notag
\end{align}
Let $X \in \cls(\eta)$. By Proposition~\ref{prop:spread}, $|X|$ and $R$ can be coupled so that $|X| \le R$; hence
\begin{align}
    \E\left[|f(X)|\right] \le \E\left[\|f\|_{|X|}\right] \le \E\left[\|f\|_R\right]
    \le \E\left[|f(R)| + |f(-R)|\right] + \E\left[|\ell(R)| + |\ell(-R)|\right] < \infty,
    \label{eq:fxint}
\end{align}
the last inequality by \eqref{eq:fint} and the integrability of $R$. Hence $\Ebar_\eta f \le \E\left[\|f\|_R\right]$, which is finite.
By Proposition~\ref{prop:spread}, for every $X \in \cls(\eta)$ there is a full element $Y$ with $\E[f(X)] \le \E[f(Y)]$; hence
\begin{align}
    \Ebar_\eta f = \sup\bigl\{\E[f(Y)] \colon Y \in \cls(\eta) \text{ full}\bigr\}.
    \label{eq:fullsup}
\end{align}

Let $Y$ be a full law; then $|Y| \sim R$, and we take $R = |Y|$. Its sign rule is a version
\begin{align}
    \theta(r) \coloneqq \Prob\bigl(Y > 0 \bigm| |Y| = r\bigr),
    \qquad r > 0,
    \notag
\end{align}
of the conditional probability, a measurable function on $(0,\infty)$ with values in $[0,1]$, extended by $\theta(0) \coloneqq 1/2$. Conversely, every measurable $\theta$ on $(0,\infty)$ with values in $[0,1]$ is the sign rule of a full law, that of $\xi R$ with
\begin{align}
    \xi \coloneqq 2\,\one\left(W \le \theta(R)\right) - 1,
    \qquad \text{so that} \qquad
    \Prob(\xi = 1 \mid R) = \theta(R),
    \notag
\end{align}
where $W$ is uniform on $(0,1)$ and independent of $R$. For every measurable $g$ such that $g(Y)$ is nonnegative or integrable, conditioning on $|Y|$ gives
\begin{align}
    \E[g(Y)] = \E\left[\theta(R)\,g(R) + \bigl(1 - \theta(R)\bigr)\,g(-R)\right],
    \label{eq:signrep}
\end{align}
where the value of $\theta$ at $0$ plays no role, since $g(R) = g(-R)$ on $\{R = 0\}$. At $g(x) = x$, \eqref{eq:signrep} gives
\begin{align}
    \E[Y] = \E\left[\theta(R)\,R - \bigl(1 - \theta(R)\bigr)\,R\right] = 2\,\E\left[R\,\theta(R)\right] - \mu,
    \notag
\end{align}
so $Y$ is centered if and only if $\theta$ satisfies \eqref{eq:budget}. For a measurable $h \ge 0$ on $(0,\infty)$, the definition of the size-biased law $\nu$ gives
\begin{align}
    \E\left[R\,h(R)\,\one\left(R > 0\right)\right] = \mu\int h\,\diff\nu,
    \label{eq:sizebias}
\end{align}
and the same holds for $h$ of either sign when $|h|$ is $\nu$-integrable; at $h = \theta$, \eqref{eq:budget} reads $\int \theta\,\diff\nu = 1/2$. At $g = f$, which is allowed since $|f(Y)| \le |f(R)| + |f(-R)|$ and by \eqref{eq:fint}, \eqref{eq:signrep} and the definition \eqref{eq:score} of the chord slope give
\begin{align}
    \E[f(Y)]
    &= \E[f(-R)] + \E\left[\theta(R)\bigl(f(R) - f(-R)\bigr)\right]
    \notag\\
    &= \E[f(-R)] + 2\,\E\left[R\,\theta(R)\,s_f(R)\,\one\left(R > 0\right)\right]
    = \E[f(-R)] + 2\mu\int \theta\,s_f\,\diff\nu,
    \label{eq:objective}
\end{align}
the last equality by \eqref{eq:sizebias}, which applies since
\begin{align}
    \int |s_f|\,\diff\nu = \frac{\E\left[R\,|s_f(R)|\,\one\left(R > 0\right)\right]}{\mu} = \frac{\E\left[|f(R) - f(-R)|\right]}{2\mu} < \infty
    \notag
\end{align}
by \eqref{eq:fint}. Thus, over the full laws, $\E[f(Y)]$ is an affine functional of the sign rule with coefficient $2\mu s_f$, to be maximized over the centered sign rules.

Next, let $\lambda$ be a median of $s_f$ under $\nu$, a real number with
\begin{align}
    \nu\left( s_f > \lambda \right) \le \frac12,
    \qquad
    \nu\left( s_f < \lambda \right) \le \frac12 ;
    \label{eq:medianineq}
\end{align}
a median exists for every probability law on $\R$. The rule $\theta_\lambda$ of \eqref{eq:medianrule} takes values in $[0,1]$: the only value to check is $q$, and
\begin{align}
    0 \le \frac12 - \nu\left( s_f > \lambda \right)
    \le 1 - \nu\left( s_f < \lambda \right) - \nu\left( s_f > \lambda \right)
    = \nu\left( s_f = \lambda \right),
    \notag
\end{align}
the two inequalities by \eqref{eq:medianineq}, so $q \in [0,1]$ when $\nu\left( s_f = \lambda \right) > 0$. The rule is centered:
\begin{align}
    \int \theta_\lambda\,\diff\nu
    = \nu\left( s_f > \lambda \right) + q\,\nu\left( s_f = \lambda \right)
    = \nu\left( s_f > \lambda \right) + \frac12 - \nu\left( s_f > \lambda \right)
    = \frac12 ;
    \notag
\end{align}
when $\nu\left( s_f = \lambda \right) = 0$, the sets $\{s_f > \lambda\}$ and $\{s_f < \lambda\}$ have total $\nu$-mass $1$, so $\nu\left( s_f > \lambda \right)$ is at least $1/2$ by \eqref{eq:medianineq}, hence equal to $1/2$, and $\theta_\lambda$ has integral $1/2$ against $\nu$ whatever the value of $q$. Let $\theta$ be any centered sign rule. Then
\begin{align}
    \int (\theta_\lambda - \theta)\,s_f\,\diff\nu
    = \int (\theta_\lambda - \theta)(s_f - \lambda)\,\diff\nu
    \ge 0,
    \label{eq:bathtub}
\end{align}
the equality because $\theta_\lambda$ and $\theta$ both have integral $1/2$ against $\nu$, so that $\lambda(\theta_\lambda - \theta)$ has integral $0$, and the inequality because the integrand is nonnegative at every point, the rule $\theta_\lambda$ being $1$ where $s_f > \lambda$ and $0$ where $s_f < \lambda$:
\begin{align}
    (\theta_\lambda - \theta)(s_f - \lambda) =
    \begin{cases}
        (1 - \theta)(s_f - \lambda) \ge 0 & \text{where } s_f > \lambda, \\
        \theta\,(\lambda - s_f) \ge 0 & \text{where } s_f < \lambda, \\
        0 & \text{where } s_f = \lambda.
    \end{cases}
    \notag
\end{align}
Both integrals are finite since $s_f$ is $\nu$-integrable and the rules are bounded. By \eqref{eq:objective} and \eqref{eq:bathtub}, $\E[f(Y)] \le \E[f(Y_\lambda)]$ for every centered full $Y$, where $Y_\lambda$ is the full law with sign rule $\theta_\lambda$; with \eqref{eq:fullsup}, $\Ebar_\eta f = \E[f(Y_\lambda)]$, attained at $Y_\lambda$.

If a centered full $Y$ with rule $\theta$ attains $\Ebar_\eta f$, then equality holds in \eqref{eq:bathtub}, so the nonnegative integrand vanishes $\nu$-almost everywhere: $\theta = 1$ on $\{s_f > \lambda\}$ and $\theta = 0$ on $\{s_f < \lambda\}$ outside a $\nu$-null set, which is the form stated for every full maximizer. Conversely, a centered rule $\theta$ of this form equals $\theta_\lambda$ outside $\{s_f = \lambda\}$ and a $\nu$-null set, so the integrand in \eqref{eq:bathtub} vanishes $\nu$-almost everywhere, equality holds in \eqref{eq:bathtub} and the full law with rule $\theta$ is a maximizer.

Next, we prove claim (iv) of Corollary~\ref{cor:scores}, starting with the maximizers that are not full. Let $t \ge 0$ with $\eta(t) < \rho$, which exists since $\eta$ tends to $0$, and let $f(x) = (x - t)_+$. For $X \in \cls(\eta)$, by \eqref{eq:layercake} at $X$ and $\Prob(X > s) \le \eta(s)$,
\begin{align}
    \E[f(X)] = \int_t^\infty \Prob(X > s)\,\diff s \le \int_t^\infty \eta(s)\,\diff s,
    \notag
\end{align}
with equality if and only if $\Prob(X > s) = \eta(s)$ for almost every $s \ge t$, hence for every $s \ge t$ by right-continuity. Equality holds at $X^\star$, since $\eta \le \rho$ on $[t,\infty)$ gives $\Prob(X^\star > s) = \eta(s)$ there by \eqref{eq:witness}. We define $m$ and compare it with $\mu/2$:
\begin{align}
    m \coloneqq \E\left[X^\star\one\left(X^\star > t\right)\right],
    \qquad \text{so that, by \eqref{eq:witnessmeans},} \qquad
    \frac{\mu}{2} - m = \E\left[X^\star\,\one\left(0 < X^\star \le t\right)\right] > 0,
    \notag
\end{align}
the inequality because $\Prob(0 < X^\star \le t)$, which is $\rho - \eta(t)$ by \eqref{eq:witness} and $\rho < \eta(0)$, is positive. Here $\rho < \eta(0)$ because $\eta \le \eta(0)$, so $\rho \ge \eta(0)$ would make $\eta \wedge \rho$ equal to $\eta$, of integral $\mu$, not $\mu/2$ as required by \eqref{eq:split}. We define the factor $b$ and the variable $X'$ by
\begin{align}
    b \coloneqq \frac{2m}{\mu} \in [0,1),
    \qquad
    X' \coloneqq X^\star\,\one\left(X^\star > t\right) + b\,X^\star\,\one\left(X^\star < 0\right).
    \notag
\end{align}
Then $|X'| \le |X^\star|$, so $\Prob(|X'| > s) \le \eta(s)$ for every $s \ge 0$, and, by \eqref{eq:witnessmeans} and the choice of $b$,
\begin{align}
    \E[X'] = m - \frac{b\mu}{2} = 0,
    \qquad
    \E\left[|X'|\right] = m + \frac{b\mu}{2} = 2m.
    \notag
\end{align}
Also, $\Prob(X' > s) = \Prob(X^\star > s)$ for $s \ge t$, since $X' > 0$ only on $\{X^\star > t\}$, where $X' = X^\star$, so that $\Prob(X' > s) = \eta(s)$ there. So $X' \in \cls(\eta)$ attains $\Ebar_\eta f$. It is not full: $\E\left[|X'|\right] = 2m$, which is below $\mu = \E[R]$, whereas $\E\left[|Y|\right] = \E[R]$ for every full $Y$.

For $f(x) = |x|$, the chord slope vanishes, and \eqref{eq:value} gives $\Ebar_\eta|x| = \E[R] = \mu$. A maximizer $X$ thus satisfies, by \eqref{eq:layercake} at $|X|$,
\begin{align}
    \int_0^\infty \Prob(|X| > t)\,\diff t = \mu = \int_0^\infty \eta(t)\,\diff t,
    \qquad
    \Prob(|X| > t) \le \eta(t) \ \text{ for every } t \ge 0,
    \notag
\end{align}
so that $\Prob(|X| > t) = \eta(t)$ for almost every $t \ge 0$, hence for every $t \ge 0$, both sides being right-continuous: every maximizer of $|x|$ is full.

For $f(x) = (x - t)_+$ with $t \in [0, a_\rho)$, let $X$ be a maximizer, so that $\SL_X(t) = \SL_\Up(t)$ by Proposition~\ref{prop:witnesses}, and let $p(s) \coloneqq \Prob(X > s)$ for $s \ge 0$. Since $\eta > \rho$ on $[0, a_\rho)$, the clipped envelope $\eta \wedge \rho$ equals $\rho$ on $[0, t]$. If $p(t) > \rho$, then
\begin{align}
    \int_0^t p(s)\,\diff s \ge t\,p(t) \ge \rho t = \int_0^t \bigl(\eta(s) \wedge \rho\bigr)\,\diff s,
    \notag
\end{align}
and equality in \eqref{eq:casehigh} forces $p$ to have integral $\mu/2$. If $p(t) \le \rho$, equality in \eqref{eq:caselow} forces $p = \eta \wedge \rho$ almost everywhere on $[t, a_\rho)$, where $\eta \wedge \rho$ is $\rho$, hence $p \ge \rho$ on $[0, t]$ by monotonicity, and
\begin{align}
    \int_0^\infty p(s)\,\diff s \ge \rho t + \int_t^\infty \bigl(\eta(s) \wedge \rho\bigr)\,\diff s = \frac{\mu}{2},
    \notag
\end{align}
by \eqref{eq:split}. In both cases $\E\left[|X|\right]$, twice the integral of $p$ by \eqref{eq:halfmass}, is at least $\mu$, so $X$ is full by the argument just given for $|x|$.

It remains to prove the duality. Let $\theta$ be a centered sign rule, $Y$ the full law with rule $\theta$, and $\lambda \in \R$. By \eqref{eq:signrep} at $g(x) = x$ and the centering,
\begin{align}
    \E\left[\theta(R)\,\lambda R - \bigl(1 - \theta(R)\bigr)\,\lambda R\right] = \lambda\,\E[Y] = 0,
    \notag
\end{align}
so that, taking the difference between \eqref{eq:signrep} at $g = f$ and this identity,
\begin{align}
    \E[f(Y)]
    &= \E\left[\theta(R)\bigl(f(R) - \lambda R\bigr) + \bigl(1 - \theta(R)\bigr)\bigl(f(-R) + \lambda R\bigr)\right]
    \notag\\
    &\le \E\left[\max\bigl\{f(R) - \lambda R,\ f(-R) + \lambda R\bigr\}\right] \eqqcolon \Gamma(\lambda),
    \label{eq:weakduality}
\end{align}
the inequality because $\theta(R) \in [0,1]$, so that the integrand is a convex combination of the two branches, which is at most the larger one; all expectations are finite by \eqref{eq:fint} and the integrability of $R$. The difference of the two branches is
\begin{align}
    \bigl(f(R) - \lambda R\bigr) - \bigl(f(-R) + \lambda R\bigr) = 2R\bigl(s_f(R) - \lambda\bigr)
    \notag
\end{align}
on $\{R > 0\}$, and $0$ on $\{R = 0\}$. Let $\lambda$ be a median. By the last display, the first branch exceeds the second exactly where $s_f(R) > \lambda$, and the rule $\theta_\lambda$ equals $1$ there; the second exceeds the first exactly where $s_f(R) < \lambda$, and $\theta_\lambda$ equals $0$ there; where $s_f(R) = \lambda$ or $R = 0$ the two branches coincide. So the integrand in \eqref{eq:weakduality} equals the maximum of the two branches when $\theta = \theta_\lambda$, and \eqref{eq:weakduality} is an equality for $Y_\lambda$. Hence
\begin{align}
    \Ebar_\eta f = \E[f(Y_\lambda)] = \Gamma(\lambda) \le \Gamma(\lambda')
    \qquad \text{for every } \lambda' \in \R,
    \notag
\end{align}
the first equality by \eqref{eq:fullsup}, \eqref{eq:objective} and \eqref{eq:bathtub}, the second by the equality case just proved, and the inequality by \eqref{eq:weakduality} at the centered rule $\theta_\lambda$ and the multiplier $\lambda'$. This proves the first equality in \eqref{eq:value}, and that the minimum is attained at every median.

Conversely, every minimizer of $\Gamma$ is a median. For real $a_1$ and $a_2$,
\begin{align}
    a_1 \vee a_2 = a_2 + (a_1 - a_2)_+ = \frac{a_1 + a_2}{2} + \frac{|a_1 - a_2|}{2}.
    \label{eq:maxtwo}
\end{align}
By the first expression in \eqref{eq:maxtwo}, with $a_1$ and $a_2$ the two branches $f(R) - \lambda R$ and $f(-R) + \lambda R$, and by the difference of the branches and \eqref{eq:sizebias},
\begin{align}
    \Gamma(\lambda)
    &= \E\left[f(-R) + \lambda R\right] + \E\left[2R\bigl(s_f(R) - \lambda\bigr)_+\one\left(R > 0\right)\right]
    \notag\\
    &= \E[f(-R)] + \mu\Bigl(\lambda + 2\int (s_f - \lambda)_+\,\diff\nu\Bigr).
    \label{eq:gammaformula}
\end{align}
For each real $s$, the function $\lambda \mapsto (s - \lambda)_+$ is convex and $1$-Lipschitz, with left derivative $-\one\left(s \ge \lambda\right)$ and right derivative $-\one\left(s > \lambda\right)$ at $\lambda$. By \eqref{eq:gammaformula} and dominated convergence under $\nu$, $\Gamma$ is convex on $\R$, with one-sided derivatives
\begin{align}
    \Gamma'_-(\lambda) = \mu\Bigl(1 - 2\,\nu\left( s_f \ge \lambda \right)\Bigr),
    \qquad
    \Gamma'_+(\lambda) = \mu\Bigl(1 - 2\,\nu\left( s_f > \lambda \right)\Bigr).
    \notag
\end{align}
A convex function on $\R$ is minimal at $\lambda$ if and only if $\Gamma'_-(\lambda) \le 0$ and $\Gamma'_+(\lambda) \ge 0$, which reads $\nu\left( s_f \ge \lambda \right) \ge 1/2$ and $\nu\left( s_f > \lambda \right) \le 1/2$; the first condition is $\nu\left( s_f < \lambda \right) \le 1/2$, and the two together are \eqref{eq:medianineq}. So the minimizers of $\Gamma$ are exactly the medians.

Finally, with the same $a_1$ and $a_2$, on $\{R > 0\}$,
\begin{align}
    \frac{a_1 + a_2}{2} = \frac{f(R) + f(-R)}{2},
    \qquad
    \frac{|a_1 - a_2|}{2} = R\,\bigl|s_f(R) - \lambda\bigr|,
    \notag
\end{align}
and both sides of the second identity vanish on $\{R = 0\}$; so the second expression in \eqref{eq:maxtwo} and \eqref{eq:sizebias} give, for every real $\lambda$,
\begin{align}
    \Gamma(\lambda) = \frac{\E[f(R)] + \E[f(-R)]}{2} + \mu\int \bigl|s_f(r) - \lambda\bigr|\,\nu(\diff r),
    \notag
\end{align}
and the second formula in \eqref{eq:value} follows by taking the minimum over $\lambda$.
\end{proof}

\begin{proof}[Proof of Corollary~\ref{cor:scores}]
Claim (iv) is established in the proof of Theorem~\ref{thm:value} above. For claim (i), let $f$ be convex, even and integrable at the envelope. Then $s_f = 0$ by \eqref{eq:score}, and \eqref{eq:objective} gives $\E[f(Y)] = \E[f(-R)] = \E[f(R)]$ for every full $Y$; by \eqref{eq:fullsup}, this is $\Ebar_\eta f$. For $p \ge 1$,
\begin{align}
    R^p = \int_0^\infty p\,t^{p-1}\one\left(R > t\right)\,\diff t,
    \qquad
    \E\left[R^p\right] = p\int_0^\infty t^{p-1}\eta(t)\,\diff t,
    \notag
\end{align}
the second identity by the first and Tonelli's theorem.

For claim (iii), let $f$ be convex and integrable at the envelope, with $s_f$ nondecreasing. We first compute the sign rule of $X^\star$. The point $a_\rho$ is positive and finite. Indeed, if $a_\rho = 0$, then $\eta \wedge \rho = \eta$, whose integral is $\mu$, and if $a_\rho = \infty$, then $\eta \wedge \rho = \rho$, whose integral is infinite, while the integral of $\eta \wedge \rho$ is $\mu/2$ by \eqref{eq:split}. Since $\eta(a_\rho) \le \rho < \eta(s)$ for $s < a_\rho$, \eqref{eq:witness} gives
\begin{align}
    \Prob(X^\star < -a_\rho) = 0,
    \qquad
    \Prob(0 < X^\star < a_\rho) = 0.
    \notag
\end{align}
So a version $\theta^\star$ of the sign rule of $X^\star$ is $1$ on $(a_\rho, \infty)$ and $0$ on $(0, a_\rho)$, and it is centered, since $X^\star$ is centered. If $\Prob(R = a_\rho) > 0$, the value $\theta^\star(a_\rho)$ is the ratio of $\Prob(X^\star = a_\rho)$ to $\Prob(|X^\star| = a_\rho)$. By \eqref{eq:witness}, the first is the jump of $\eta \wedge \rho$ at $a_\rho$ and the second is the jump of $\eta$ there:
\begin{align}
    \Prob(X^\star = a_\rho) = \rho - \eta(a_\rho),
    \qquad
    \Prob(|X^\star| = a_\rho) = \Prob(R = a_\rho) = \eta(a_\rho-) - \eta(a_\rho),
    \notag
\end{align}
since $\eta \wedge \rho = \rho$ on $[0, a_\rho)$ and $\eta(a_\rho) \le \rho \le \eta(a_\rho-)$, which gives
\begin{align}
    \theta^\star(a_\rho) = \frac{\rho - \eta(a_\rho)}{\eta(a_\rho-) - \eta(a_\rho)} \in [0, 1].
    \label{eq:thetastaratom}
\end{align}

Let $\lambda^\star \coloneqq s_f(a_\rho)$. Since $s_f$ is nondecreasing, $\{s_f > \lambda^\star\} \subset (a_\rho, \infty)$, where $\theta^\star = 1$, and $\{s_f < \lambda^\star\} \subset (0, a_\rho)$, where $\theta^\star = 0$. Hence
\begin{align}
    \nu\left( s_f > \lambda^\star \right) \le \int \theta^\star\,\diff\nu = \frac12,
    \qquad
    \nu\left( s_f < \lambda^\star \right) \le \int (1 - \theta^\star)\,\diff\nu = \frac12,
    \notag
\end{align}
so $\lambda^\star$ is a median of $s_f$ under $\nu$.
The law $X^\star$ is full by Proposition~\ref{prop:witnesses}, and its sign rule is centered and equals $1$ on $\{s_f > \lambda^\star\}$ and $0$ on $\{s_f < \lambda^\star\}$, so $X^\star$ is a maximizer by Theorem~\ref{thm:value}. The chord slopes of $x_+^p$ and of $e^{\beta x}$ are, for $r > 0$,
\begin{align}
    \frac{r^{p-1}}{2}
    \qquad \text{and} \qquad
    \frac{\sinh(\beta r)}{r} = \beta\sum_{k \ge 0} \frac{(\beta r)^{2k}}{(2k+1)!},
    \notag
\end{align}
both nondecreasing in $r$ for $p \ge 1$ and $\beta > 0$.

\medskip
Finally, for claim (ii), let $t \ge 0$. The chord slope of $(x - t)_+$ displayed in Corollary~\ref{cor:scores} is nondecreasing, so $X^\star$ maximizes $(x - t)_+$ by claim (iii), proved above. For centered $X$, the first identity in \eqref{eq:reflect} at $-X$ and $u = t$ gives
\begin{align}
    \E\left[(t - X)_+\right] = \SL_{-X}(-t) = t + \SL_X(t),
    \notag
\end{align}
so the two hinges differ by the constant $t$ over the class, and $X^\star$ maximizes $(t - x)_+$ as well. For $t \le 0$, the two hinges at $x = -y$ are hinges at the nonnegative threshold $-t$:
\begin{align}
    (x - t)_+ = \bigl((-t) - y\bigr)_+,
    \qquad
    (t - x)_+ = \bigl(y - (-t)\bigr)_+ .
    \notag
\end{align}
Since $-X \in \cls(\eta)$ whenever $X \in \cls(\eta)$, the case $t \ge 0$ applied to $-X$ shows that $-X^\star$ maximizes the two hinges at the threshold $t$.
\end{proof}

\section{The price of one law}
\label{sec:proofprice}

\begin{proof}[Proof of Theorem~\ref{thm:price}]
Write $\tau \coloneqq 2(\eta \wedge \rho)$ for the two-sided tail of $\Up$ and $\widetilde\tau \coloneqq \eta \wedge 2\rho$ for that of $\Upflat$. We first prove the identities \eqref{eq:deltaidentities}, then the three equalities in \eqref{eq:price}, one at a time, then the formula \eqref{eq:regretformula}, deduced from Lemma~\ref{lem:lipdiff}, and finally the regret of $S$.

At every $t \ge 0$, one of three cases occurs:
\begin{align}
    &\text{where } \eta \le \rho: & (\tau,\ \widetilde\tau,\ \tau - \eta) &= (2\eta,\ \eta,\ \eta),
    \notag\\
    &\text{where } \rho < \eta \le 2\rho: & (\tau,\ \widetilde\tau,\ \tau - \eta) &= (2\rho,\ \eta,\ 2\rho - \eta),
    \notag\\
    &\text{where } \eta > 2\rho: & (\tau,\ \widetilde\tau,\ \tau - \eta) &= (2\rho,\ 2\rho,\ 2\rho - \eta).
    \notag
\end{align}
In the first two cases $\tau - \widetilde\tau$ and $\tau - \eta$ coincide and are nonnegative, and in the third $\tau - \widetilde\tau$ vanishes while $\tau - \eta$ is negative. The three cases give, pointwise on $[0,\infty)$,
\begin{align}
    \widetilde\tau \le \tau,
    \qquad
    \widetilde\tau \le \eta,
    \qquad
    \tau - \widetilde\tau = (\tau - \eta)_+ ,
    \qquad
    \eta - \widetilde\tau = (\eta - 2\rho)_+ .
    \notag
\end{align}
Also $\tau$ and $\eta$ both have integral $\mu$, the first by \eqref{eq:split}. Hence
\begin{align}
    \Delta_\eta
    = \int_0^\infty (\eta - 2\rho)_+
    = \int_0^\infty (\eta - \widetilde\tau)
    = \mu - \int_0^\infty \widetilde\tau
    = \int_0^\infty (\tau - \widetilde\tau)
    = \int_0^\infty (\tau - \eta)_+
    = \frac12\int_0^\infty |\tau - \eta|,
    \label{eq:deltachain}
\end{align}
the second equality by the pointwise identity for $\eta - \widetilde\tau$ above, the third and the fourth by these two integrals, the next by the pointwise identity for $\tau - \widetilde\tau$, and the last because $\tau - \eta$ has integral $0$ and by the second identity in \eqref{eq:posparts}. All integrals are finite, the three functions being integrable. By the monotonicity and right-continuity of $\eta$, $\eta > 2\rho$ on $[0, a_{2\rho})$ and $\eta \le 2\rho$ on $[a_{2\rho}, \infty)$, with $a_{2\rho}$ as in \eqref{eq:priceobjects}; by the three cases,
\begin{align}
    \tau - \eta < 0 \ \text{ on } [0, a_{2\rho}),
    \qquad
    \tau - \eta \ge 0 \ \text{ on } [a_{2\rho}, \infty),
    \qquad
    \int_{a_{2\rho}}^\infty (\tau - \eta) = \int_0^\infty (\tau - \eta)_+ = \Delta_\eta,
    \label{eq:gapg}
\end{align}
the last equality by \eqref{eq:deltachain}. The laws $\Up$, $\Upflat$ and $S$ are symmetric and integrable, with two-sided tails $\tau$, $\widetilde\tau$ and $\eta$. By Lemma~\ref{lem:wsymm},
\begin{align}
    \Wone(\Up, \Upflat) = \int_0^\infty |\tau - \widetilde\tau| = \int_0^\infty (\tau - \widetilde\tau) = \Delta_\eta,
    \qquad
    \Wone(\Up, S) = \int_0^\infty |\tau - \eta| = 2\Delta_\eta,
    \notag
\end{align}
the second equality by $\widetilde\tau \le \tau$, and the third and the last by \eqref{eq:deltachain}. This proves \eqref{eq:deltaidentities}.

For the first equality in \eqref{eq:price}, let $f \in \Fone$. Since $f$ is Lipschitz and the laws are integrable, all expectations below are finite. By \eqref{eq:lub1}, $\E[f(X)] \le \E[f(\Up)]$ for every $X \in \cls(\eta)$, so $\Ebar_\eta f \le \E[f(\Up)]$. Since $\widetilde\tau \le \eta$, $\Upflat$ is an element of the class, so $\E[f(\Upflat)] \le \Ebar_\eta f$. The second bound in \eqref{eq:lipbound}, the elementary half of the Kantorovich--Rubinstein duality \citep{villani2009optimal}, holds for integrable $X$ and $Y$ because, for every pair with $X' \sim X$ and $Y' \sim Y$,
\begin{align}
    \bigl|\E[f(X)] - \E[f(Y)]\bigr| \le \E\left[|f(X') - f(Y')|\right] \le \Lip(f)\,\E\left[|X' - Y'|\right],
    \notag
\end{align}
and the infimum of the right side over such pairs is $\Lip(f)\,\Wone(X, Y)$. With this bound, the two bounds above give
\begin{align}
    0 \le \E[f(\Up)] - \Ebar_\eta f \le \E[f(\Up)] - \E[f(\Upflat)] \le \Wone(\Up, \Upflat) = \Delta_\eta,
    \label{eq:gapupper}
\end{align}
the last equality by \eqref{eq:deltaidentities}. The loss $g_\eta$ of \eqref{eq:priceobjects} is convex and $1$-Lipschitz, so $g_\eta \in \Fone$. For $X \in \cls(\eta)$, by \eqref{eq:layercake} at $|X|$ and the tail bound,
\begin{align}
    \E[g_\eta(X)] = \int_{a_{2\rho}}^\infty \Prob(|X| > t)\,\diff t \le \int_{a_{2\rho}}^\infty \eta(t)\,\diff t,
    \notag
\end{align}
with equality at $X = S$, whose two-sided tail is $\eta$. So $\Ebar_\eta g_\eta$ is the integral of $\eta$ over $[a_{2\rho}, \infty)$; likewise $\E[g_\eta(\Up)]$ is that of $\tau$, and
\begin{align}
    \E[g_\eta(\Up)] - \Ebar_\eta g_\eta = \int_{a_{2\rho}}^\infty (\tau - \eta) = \Delta_\eta
    \label{eq:gapgeta}
\end{align}
by \eqref{eq:gapg}, the shaded area of Figure~\ref{fig:price}, right. With \eqref{eq:gapupper}, this proves the first equality in \eqref{eq:price}, and the maximum is attained at $g_\eta$.

Next, let $X \in \cls(\eta)$. By \eqref{eq:lipbound} for $g_\eta$ and \eqref{eq:gapgeta},
\begin{align}
    \Wone(\Up, X) \ge \E[g_\eta(\Up)] - \E[g_\eta(X)] \ge \E[g_\eta(\Up)] - \Ebar_\eta g_\eta = \Delta_\eta.
    \label{eq:distlower}
\end{align}
Equality holds in \eqref{eq:distlower} at $X = \Upflat$, by \eqref{eq:deltaidentities}. This is the second equality in \eqref{eq:price}.

Turning to the regret, for $f \in \Fone$, by \eqref{eq:gapupper},
\begin{align}
    \Ebar_\eta f - \E[f(\Upflat)] \le \E[f(\Up)] - \E[f(\Upflat)] \le \Delta_\eta,
    \notag
\end{align}
so $\reg_\eta(\Upflat) \le \Delta_\eta$. Now let $Y \in \cls(\eta)$, and consider the two elements of $\Fone$
\begin{align}
    f_\pm(x) \coloneqq |x \mp a_{2\rho}|,
    \qquad x \in \R.
    \notag
\end{align} For every $X \in \cls(\eta)$ and $t \in \R$,
\begin{align}
    \E\left[|X - t|\right] = 2\SL_X(t) + t \le 2\SL_\Up(t) + t = \E\left[|\Up - t|\right],
    \label{eq:absloss}
\end{align}
the two equalities by the second identity in \eqref{eq:reflect} at $X$ and at $\Up$, both centered, and the inequality by \eqref{eq:lub1} with \eqref{eq:slcriterion}; equality holds at $X = X^\star$ when $t \ge 0$ and at $X = -X^\star$ when $t \le 0$, by Proposition~\ref{prop:witnesses}. Hence $\Ebar_\eta f_\pm = \E[f_\pm(\Up)]$. For real $x$, since $a_{2\rho} \ge 0$,
\begin{align}
    \frac{|x - a_{2\rho}| + |x + a_{2\rho}|}{2} = |x| \vee a_{2\rho} = a_{2\rho} + g_\eta(x).
    \notag
\end{align}
Therefore, averaging over the two signs,
\begin{align}
    \frac12\sum_{\pm}\Bigl[\Ebar_\eta f_\pm - \E[f_\pm(Y)]\Bigr]
    &= \frac12\sum_{\pm}\Bigl[\E[f_\pm(\Up)] - \E[f_\pm(Y)]\Bigr]
    = \E[g_\eta(\Up)] - \E[g_\eta(Y)]
    \notag\\
    &\ge \E[g_\eta(\Up)] - \Ebar_\eta g_\eta = \Delta_\eta,
    \label{eq:regretlower}
\end{align}
the first equality by $\Ebar_\eta f_\pm = \E[f_\pm(\Up)]$, the second by the identity just stated, the inequality because $Y \in \cls(\eta)$, and the last equality by \eqref{eq:gapgeta}. By \eqref{eq:regretlower}, one of the two brackets is at least $\Delta_\eta$, and $\reg_\eta(Y) \ge \Delta_\eta$. This proves the last equality in \eqref{eq:price}, with the minimum attained at $\Upflat$.

For \eqref{eq:regretformula}, let $Y \in \cls(\eta)$. By \eqref{eq:regret} and \eqref{eq:ebar}, $\reg_\eta(Y)$ is the supremum of $\E[f(X)] - \E[f(Y)]$ over $f \in \Fone$ and $X \in \cls(\eta)$ jointly, and the two suprema can be taken in either order. By Lemma~\ref{lem:lipdiff} at $A = X$ and $B = Y$, both centered,
\begin{align}
    \reg_\eta(Y)
    = \sup_{X \in \cls(\eta)}\ 2\sup_{t \in \R}\bigl[\SL_X(t) - \SL_Y(t)\bigr]
    = 2\sup_{t \in \R}\Bigl[\sup_{X \in \cls(\eta)}\SL_X(t) - \SL_Y(t)\Bigr]
    = 2\sup_{t \in \R}\bigl[\SL_\Up(t) - \SL_Y(t)\bigr],
    \notag
\end{align}
the last equality because the supremum of $\SL_X$ over $X \in \cls(\eta)$ is $\SL_\Up$, by \eqref{eq:lub1}, \eqref{eq:slcriterion} and \eqref{eq:join}. This proves \eqref{eq:regretformula}, the last claim of Theorem~\ref{thm:price}.

Finally, both $\Up$ and $S$ are symmetric and centered, so, by \eqref{eq:reflect} at each, $\SL_\Up - \SL_S$ takes the same value at $t$ and at $-t$, and the supremum in \eqref{eq:regretformula} can be taken over $t \ge 0$. For $t \ge 0$,
\begin{align}
    \SL_\Up(t) - \SL_S(t) = \frac12\int_t^\infty \tau - \frac12\int_t^\infty \eta = \frac12\int_t^\infty (\tau - \eta),
    \notag
\end{align}
the first term by \eqref{eq:slupsilon} and the second by \eqref{eq:symm} and \eqref{eq:layercake} at $|S|$. By the sign of $\tau - \eta$ in \eqref{eq:gapg}, this function of $t$ is nondecreasing on $[0, a_{2\rho}]$ and nonincreasing on $[a_{2\rho}, \infty)$, so its supremum is its value at $a_{2\rho}$, which is $\Delta_\eta/2$ by \eqref{eq:gapg}. Hence $\reg_\eta(S) = \Delta_\eta$, and $S$ also attains the last minimum in \eqref{eq:price}.
\end{proof}

\begin{proof}[Proof of Corollary~\ref{cor:zeroprice}]
We prove the characterization of the zero price, then the bound $\mu/2$, and finally compute the price of $\eta_\delta$. Let
\begin{align}
    \tau \coloneqq 2(\eta \wedge \rho),
    \qquad
    \widetilde\tau \coloneqq \eta \wedge 2\rho
    \notag
\end{align}
be the two-sided tails of $\Up$ and of $\Upflat$.

\medskip
By the last expression in \eqref{eq:deltachain}, $\Delta_\eta = 0$ if and only if $\tau = \eta$ almost everywhere on $[0,\infty)$, hence everywhere, both functions being right-continuous. If $\tau = \eta$ everywhere, then $\tau \le \eta$ and $\Up \in \cls(\eta)$. Conversely, if $\Up \in \cls(\eta)$, then $\tau \le \eta$ with the same integral, so $\tau = \eta$ almost everywhere and $\Delta_\eta = 0$. With Proposition~\ref{prop:rectangle}, this proves the first claim:
\begin{align}
    \Delta_\eta = 0
    \quad \Longleftrightarrow \quad
    \Up \in \cls(\eta)
    \quad \Longleftrightarrow \quad
    \eta \text{ is rectangular}.
    \notag
\end{align}

\medskip
Next, $\Delta_\eta \ge 0$ by \eqref{eq:deltachain}. For the strict upper bound, $\widetilde\tau \ge \eta \wedge \rho$ pointwise, with strict inequality on the set $\{\eta > \rho\}$. This set has positive Lebesgue measure, since otherwise $\eta \wedge \rho$ would equal $\eta$ almost everywhere, and $\Psi(\rho)$ would be $\mu$ instead of $\mu/2$. Hence, by the definition \eqref{eq:split} of $\rho$ and by \eqref{eq:deltachain},
\begin{align}
    \int_0^\infty \widetilde\tau > \int_0^\infty (\eta \wedge \rho) = \frac{\mu}{2},
    \qquad
    \Delta_\eta = \mu - \int_0^\infty \widetilde\tau < \frac{\mu}{2}.
    \notag
\end{align}
\medskip
For the envelope $\eta = \eta_\delta$ of the statement, which is nonincreasing and right-continuous with values in $[0,1]$, the integral and the function $\Psi$ are
\begin{align}
    \mu = 1 + \delta^2\,\frac{1 - \delta}{\delta^2} = 2 - \delta,
    \qquad
    \Psi(u) = u + \delta^2\,\frac{1 - \delta}{\delta^2} = u + 1 - \delta
    \quad \text{for } \delta^2 \le u \le 1.
    \notag
\end{align}
The equation $\Psi(u) = \mu/2$ then reads $u + 1 - \delta = 1 - \delta/2$. Its solution $u = \delta/2$ lies in $[\delta^2, 1]$ because $\delta \le 1/2$, and, since the split level is unique, $\rho = \delta/2$. Then $2\rho = \delta$, which exceeds $\delta^2$, so that, by \eqref{eq:defect},
\begin{align}
    \bigl(\eta_\delta(t) - 2\rho\bigr)_+ = (1 - \delta)\,\one\left(t < 1\right),
    \quad t \ge 0,
    \qquad
    \Delta_{\eta_\delta} = \int_0^\infty \bigl(\eta_\delta(t) - 2\rho\bigr)_+\,\diff t = 1 - \delta .
    \notag
\end{align}
\end{proof}

\begin{proof}[Verification of the gap of the square loss]
Let $\E\left[R^2\right] < \infty$ and let $\tau = 2(\eta \wedge \rho)$ be the two-sided tail of $\Up$. By Tonelli's theorem, as for $\E\left[R^p\right]$ in Corollary~\ref{cor:scores}, at $|\Up|$ and at $R$,
\begin{align}
    \E\left[\Up^2\right] - \E\left[R^2\right]
    = \int_0^\infty 2t\,\bigl(\tau(t) - \eta(t)\bigr)\,\diff t
    = 2\int_0^\infty (t - a_{2\rho})\bigl(\tau(t) - \eta(t)\bigr)\,\diff t,
    \notag
\end{align}
the integrals being finite since $\tau \le 2\eta$, and the second equality because $\tau - \eta$ has integral $0$, by \eqref{eq:split}. By \eqref{eq:gapg}, $\tau - \eta$ is negative on $[0, a_{2\rho})$ and nonnegative on $[a_{2\rho}, \infty)$, so the integrand is nonnegative. It vanishes almost everywhere only if $\tau = \eta$ almost everywhere, which by \eqref{eq:deltachain} means $\Delta_\eta = 0$, and this holds only for a rectangular envelope, by Corollary~\ref{cor:zeroprice}.
\end{proof}

\section{Stability}
\label{sec:proofstability}

\begin{proof}[Proof of Theorem~\ref{thm:stability}]
Put $\bar\eta \coloneqq \eta \wedge \rho_\eta$ and $\bar\zeta \coloneqq \zeta \wedge \rho_\zeta$, the two clipped envelopes, of integrals $\mu_\eta/2$ and $\mu_\zeta/2$ by \eqref{eq:split}. The proof compares $\bar\eta$ and $\bar\zeta$ directly, without bounding the difference of the split levels, through the pointwise bound \eqref{eq:clipexcess} below. Suppose $\rho_\zeta \le \rho_\eta$ and let $t \ge 0$ with $\bar\zeta(t) > \bar\eta(t)$. At such a point,
\begin{align}
    \bar\eta(t) < \bar\zeta(t) \le \rho_\zeta \le \rho_\eta,
    \notag
\end{align}
so $\bar\eta(t)$, which is $\eta(t) \wedge \rho_\eta$, is below $\rho_\eta$, and this forces $\bar\eta(t) = \eta(t)$, while $\bar\zeta(t) \le \zeta(t)$ always. Hence, when $\rho_\zeta \le \rho_\eta$,
\begin{align}
    (\bar\zeta - \bar\eta)_+ \le (\zeta - \eta)_+ \qquad \text{pointwise on } [0,\infty).
    \label{eq:clipexcess}
\end{align}
Also, for real $x$,
\begin{align}
    |x| = x_+ + x_-,
    \qquad
    x = x_+ - x_-,
    \qquad
    |x| = x + 2x_- ,
    \notag
\end{align}
and the first two, with $\eta - \zeta$ in place of $x$, give, after integration over $[0, \infty)$,
\begin{align}
    \|\eta - \zeta\|_1 = \int_0^\infty (\eta - \zeta)_+ + \int_0^\infty (\zeta - \eta)_+ ,
    \qquad
    \mu_\eta - \mu_\zeta = \int_0^\infty (\eta - \zeta)_+ - \int_0^\infty (\zeta - \eta)_+ ,
    \label{eq:posnegparts}
\end{align}
so that $|\mu_\eta - \mu_\zeta| \le \|\eta - \zeta\|_1$.

For \eqref{eq:stab1}, both $\Up_\eta$ and $\Up_\zeta$ are symmetric and integrable, with two-sided tails $2\bar\eta$ and $2\bar\zeta$, so Lemma~\ref{lem:wsymm} gives the equality in \eqref{eq:stab1}:
\begin{align}
    \Wone(\Up_\eta, \Up_\zeta) = \int_0^\infty |2\bar\eta - 2\bar\zeta| = 2\int_0^\infty |\bar\eta - \bar\zeta| .
    \notag
\end{align}
Suppose first $\rho_\zeta \le \rho_\eta$. Replacing $x$ by $\bar\eta - \bar\zeta$ in the third identity above and integrating,
\begin{align}
    \int_0^\infty |\bar\eta - \bar\zeta|
    = \int_0^\infty (\bar\eta - \bar\zeta) + 2\int_0^\infty (\bar\zeta - \bar\eta)_+
    \le \frac{\mu_\eta - \mu_\zeta}{2} + 2\int_0^\infty (\zeta - \eta)_+ ,
    \label{eq:stabcore}
\end{align}
the inequality by \eqref{eq:split} and \eqref{eq:clipexcess}. By \eqref{eq:posnegparts}, the right side of \eqref{eq:stabcore} equals
\begin{align}
    \frac12\int_0^\infty (\eta - \zeta)_+ - \frac12\int_0^\infty (\zeta - \eta)_+ + 2\int_0^\infty (\zeta - \eta)_+
    &= \frac12\int_0^\infty (\eta - \zeta)_+ + \frac32\int_0^\infty (\zeta - \eta)_+
    \notag\\
    &= \|\eta - \zeta\|_1 - \frac{\mu_\eta - \mu_\zeta}{2}
    \le \|\eta - \zeta\|_1 + \frac{|\mu_\eta - \mu_\zeta|}{2},
    \notag
\end{align}
the last equality by \eqref{eq:posnegparts} again.
Multiplying by $2$ gives the first inequality in \eqref{eq:stab1}, and $|\mu_\eta - \mu_\zeta| \le \|\eta - \zeta\|_1$ gives the second. The case $\rho_\eta \le \rho_\zeta$ is symmetric, since the bounds are symmetric in $\eta$ and $\zeta$.

For the first bound in \eqref{eq:stab2}, let $f$ be convex with $\Lip(f) \le K$. If $K = 0$, then $f$ is constant and both sides of the first bound in \eqref{eq:stab2} vanish; let $K > 0$. By \eqref{eq:score} and $\Lip(f) \le K$,
\begin{align}
    |s_f(r)| = \frac{|f(r) - f(-r)|}{2r} \le \frac{2Kr}{2r} = K,
    \qquad r > 0,
    \notag
\end{align}
so the law of $s_f$ under the size-biased law $\nu_\eta$ of $R_\eta$ is supported in $[-K, K]$ and its medians lie in $[-K, K]$; likewise under the size-biased law $\nu_\zeta$ of $R_\zeta$. By Theorem~\ref{thm:value}, the minimum in \eqref{eq:value} is attained at a median, which lies in $[-K, K]$, so that, with
\begin{align}
    h_\lambda(r) \coloneqq \max\bigl\{f(r) - \lambda r,\ f(-r) + \lambda r\bigr\},
    \qquad r \ge 0,
    \notag
\end{align}
the first formula in \eqref{eq:value} reads
\begin{align}
    \Ebar_\eta f = \min_{|\lambda| \le K} \E\left[h_\lambda(R_\eta)\right],
    \qquad
    \Ebar_\zeta f = \min_{|\lambda| \le K} \E\left[h_\lambda(R_\zeta)\right].
    \notag
\end{align}
For $|\lambda| \le K$, each of the two branches of $h_\lambda$ is $2K$-Lipschitz on $[0,\infty)$, as the sum of a $K$-Lipschitz and a $|\lambda|$-Lipschitz function, hence so is their maximum $h_\lambda$, and so is $x \mapsto h_\lambda(|x|)$ on $\R$. Since $R_\eta$ and $R_\zeta$ are nonnegative, the second bound in \eqref{eq:lipbound}, whose proof uses only the Lipschitz property, and \eqref{eq:envdist} give, for every $|\lambda| \le K$,
\begin{align}
    \bigl|\E[h_\lambda(R_\eta)] - \E[h_\lambda(R_\zeta)]\bigr|
    \le 2K\,\Wone(R_\eta, R_\zeta) = 2K\,\|\eta - \zeta\|_1 .
    \notag
\end{align}
Two functions of $\lambda$ on $[-K, K]$ that differ by at most $b$ at every point have minima that differ by at most $b$; this gives the first bound in \eqref{eq:stab2}.

For the second bound in \eqref{eq:stab2}, the laws $\Up_\eta$ and $\Up_\zeta$ are centered, so Lemma~\ref{lem:lipdiff} at $A = \Up_\eta$, $B = \Up_\zeta$ and at $A = \Up_\zeta$, $B = \Up_\eta$ gives
\begin{align}
    \sup_{f \in \Fone}\bigl|\E[f(\Up_\eta)] - \E[f(\Up_\zeta)]\bigr|
    = 2\sup_{t \in \R}\bigl|\SL_{\Up_\eta}(t) - \SL_{\Up_\zeta}(t)\bigr|
    = 2\sup_{t \ge 0}\bigl|\SL_{\Up_\eta}(t) - \SL_{\Up_\zeta}(t)\bigr|,
    \label{eq:stabsup}
\end{align}
the last equality because both laws are symmetric, so that, by \eqref{eq:reflect} at each, $\SL_{\Up_\eta} - \SL_{\Up_\zeta}$ takes the same value at $u$ and at $-u$. For $t \ge 0$, by \eqref{eq:slupsilon} for each envelope,
\begin{align}
    \SL_{\Up_\eta}(t) - \SL_{\Up_\zeta}(t) = \int_t^\infty (\bar\eta - \bar\zeta).
    \notag
\end{align}
Suppose $\rho_\zeta \le \rho_\eta$. On the one hand, by \eqref{eq:clipexcess} and \eqref{eq:posnegparts},
\begin{align}
    \int_t^\infty (\bar\zeta - \bar\eta) \le \int_t^\infty (\bar\zeta - \bar\eta)_+ \le \int_0^\infty (\zeta - \eta)_+ \le \|\eta - \zeta\|_1 .
    \notag
\end{align}
On the other hand,
\begin{align}
    \int_t^\infty (\bar\eta - \bar\zeta)
    &= \int_0^\infty (\bar\eta - \bar\zeta) - \int_0^t (\bar\eta - \bar\zeta)
    = \frac{\mu_\eta - \mu_\zeta}{2} + \int_0^t (\bar\zeta - \bar\eta)
    \notag\\
    &\le \frac{\mu_\eta - \mu_\zeta}{2} + \int_0^\infty (\zeta - \eta)_+
    = \frac12\int_0^\infty (\eta - \zeta)_+ + \frac12\int_0^\infty (\zeta - \eta)_+
    = \frac12\,\|\eta - \zeta\|_1 ,
    \label{eq:stabconvex}
\end{align}
the second equality by \eqref{eq:split}, the inequality by \eqref{eq:clipexcess}, and the last two equalities by \eqref{eq:posnegparts}. Together with the first of these two bounds, \eqref{eq:stabconvex} gives $|\SL_{\Up_\eta}(t) - \SL_{\Up_\zeta}(t)| \le \|\eta - \zeta\|_1$ for every $t \ge 0$ when $\rho_\zeta \le \rho_\eta$; the case $\rho_\eta \le \rho_\zeta$ is symmetric. With \eqref{eq:stabsup}, this is the last bound in \eqref{eq:stab2}.

It remains to prove sharpness. Let $\varepsilon \in (0, 1/3)$, and let $\eta_0$ and $\eta_\varepsilon$ be the envelopes of the statement, of integrals $1$ and $1 + \varepsilon$, with $\|\eta_0 - \eta_\varepsilon\|_1 = \varepsilon$. For these envelopes, the function $\Psi$ of the proof of Theorem~\ref{thm:lub} is given by
\begin{align}
    \Psi_{\eta_0}(u) = u, \quad u \in [0,1],
    \qquad
    \Psi_{\eta_\varepsilon}(u) = u + \varepsilon, \quad u \in [\varepsilon, 1].
    \notag
\end{align}
So $\rho_0 \coloneqq \rho_{\eta_0} = 1/2$, and the equation $\Psi_{\eta_\varepsilon}(u) = (1 + \varepsilon)/2$ has the solution $u = (1 - \varepsilon)/2$, which is at least $\varepsilon$ because $\varepsilon \le 1/3$; since the split level is unique, $\rho_\varepsilon \coloneqq \rho_{\eta_\varepsilon} = (1 - \varepsilon)/2$. The two-sided tails of the least upper bounds are
\begin{align}
    2(\eta_0 \wedge \rho_0) = \one\left(t < 1\right),
    \qquad
    2(\eta_\varepsilon \wedge \rho_\varepsilon) = (1 - \varepsilon)\,\one\left(t < 1\right) + 2\varepsilon\,\one\left(1 \le t < 2\right),
    \notag
\end{align}
the second because $\varepsilon \le \rho_\varepsilon$. By Lemma~\ref{lem:wsymm},
\begin{align}
    \Wone(\Up_{\eta_0}, \Up_{\eta_\varepsilon}) = \int_0^1 \varepsilon\,\diff t + \int_1^2 2\varepsilon\,\diff t = 3\varepsilon = 3\,\|\eta_0 - \eta_\varepsilon\|_1 .
    \notag
\end{align}
Let $f(x) = |x - 1|$, which is convex and $1$-Lipschitz. For an envelope $\eta$, \eqref{eq:absloss} at $t = 1$, with equality at $X^\star$, and \eqref{eq:slupsilon} give
\begin{align}
    \Ebar_\eta f = \E\left[|\Up_\eta - 1|\right] = 2\SL_{\Up_\eta}(1) + 1 = 2\int_1^\infty (\eta \wedge \rho_\eta) + 1 .
    \notag
\end{align}
For $\eta_0$ the integral vanishes and the value is $1$; for $\eta_\varepsilon$ the integral is that of $\varepsilon \wedge \rho_\varepsilon$ over $[1,2]$, which is $\varepsilon$, and the value is $1 + 2\varepsilon$. Hence $\Ebar_{\eta_\varepsilon} f - \Ebar_{\eta_0} f$ and $\E[f(\Up_{\eta_\varepsilon})] - \E[f(\Up_{\eta_0})]$ are both $2\varepsilon$, which is $2\|\eta_0 - \eta_\varepsilon\|_1$: both bounds in \eqref{eq:stab2} are attained with $K = 1$.
\end{proof}

\section{Benchmarks}
\label{sec:proofbench}

\begin{proof}[Proof of Corollary~\ref{cor:dilation}]
If $\E\left[|B|\right] = 0$, then $\cls(B, c) = \{\delta_0\}$ and there is nothing to prove. Let $\E\left[|B|\right] > 0$, and put
\begin{align}
    T_B(t) \coloneqq \Prob(|B| > t),
    \qquad
    \eta(t) \coloneqq 1 \wedge c\,T_B(t),
    \qquad t \ge 0.
    \notag
\end{align}
By Section~\ref{sec:bench}, $\eta$ is an envelope and $\cls(B, c) = \cls(\eta)$. Let $\rho$ be the split level of $\eta$ and put $\kappa \coloneqq 2c \vee 1$, which is at least $1$. For $u \ge 0$,
\begin{align}
    \SL_{\kappa B}(u) = \kappa\,\SL_B(u/\kappa) \ge \kappa\,\SL_B(u) \ge 2c\,\SL_B(u),
    \label{eq:benchbound}
\end{align}
the equality by the scaling identity in \eqref{eq:layercake}, the first inequality because $u/\kappa \le u$ and $\SL_B$ is nonincreasing, and the second because $\kappa \ge 2c$ and $\SL_B \ge 0$. For $t \ge 0$,
\begin{align}
    \SL_\Up(t)
    = \int_t^\infty (\eta \wedge \rho)
    \le c\int_t^\infty T_B
    = c\,\E\left[(|B| - t)_+\right]
    = 2c\,\SL_B(t)
    \le \SL_{\kappa B}(t),
    \label{eq:posbranch}
\end{align}
the first equality by \eqref{eq:slupsilon}, the first inequality by $\eta \wedge \rho \le \eta$ and $\eta \le c\,T_B$, the second equality by \eqref{eq:layercake} at $|B|$, the third by \eqref{eq:symm} at the symmetric $B$, and the last inequality by \eqref{eq:benchbound}. The law of $\kappa B$ is symmetric and integrable, so \eqref{eq:posbranch} and the last assertion of Proposition~\ref{prop:witnesses} give $X \lecx \kappa B$ for every $X \in \cls(\eta)$.

Next, let $X \in \cls(\eta)$ have a symmetric law; it is integrable with $\E[X] = 0$ by Lemma~\ref{lem:calculus}. For $t \ge 0$,
\begin{align}
    \SL_X(t)
    = \frac12\,\E\left[(|X| - t)_+\right]
    = \frac12\int_t^\infty \Prob(|X| > s)\,\diff s
    \le \frac{c}{2}\int_t^\infty T_B
    = c\,\SL_B(t)
    \le \SL_{(c \vee 1)B}(t),
    \notag
\end{align}
the first equality by \eqref{eq:symm} at $X$, the second by \eqref{eq:layercake} at $|X|$, the inequality by the tail bound $\Prob(|X| > s) \le c\,T_B(s)$, the third equality by \eqref{eq:layercake} at $|B|$ and \eqref{eq:symm} at $B$, and the last inequality by \eqref{eq:benchbound} with $c \vee 1$ in place of $\kappa$ and $c$ in place of $2c$. For $u > 0$, by \eqref{eq:reflect} at the two symmetric and centered laws $X$ and $(c \vee 1)B$,
\begin{align}
    \SL_X(-u) = u + \SL_X(u) \le u + \SL_{(c \vee 1)B}(u) = \SL_{(c \vee 1)B}(-u).
    \notag
\end{align}
Hence $\SL_X \le \SL_{(c \vee 1)B}$ on $\R$ with equal means, and $X \lecx (c \vee 1)B$ by \eqref{eq:slcriterion}.

Finally, we prove the comparison $X \lecx 2\xi X$ used after Corollary~\ref{cor:dilation}, for an integrable centered $X$ and a sign $\xi$ uniform on $\{-1, 1\}$ and independent of $X$. Let $X'$ be a copy of $X$, with $X$, $X'$ and $\xi$ independent. Then $X \lecx X - X'$ \citep[Theorem 3.A.34]{shaked2007stochastic}. The law of $X - X'$ is symmetric, so $X - X'$ has the law of
\begin{align}
    \xi(X - X') = \frac12\,(2\xi X) + \frac12\,(-2\xi X'),
    \notag
\end{align}
an average of two variables with the law of $2\xi X$, and this average is dominated by $2\xi X$ \citep[Theorem 3.A.36]{shaked2007stochastic}. Hence $X \lecx 2\xi X$; this is the argument of \citet[Lemma 6.3]{ledoux1991probability}.
\end{proof}

\begin{proof}[Proof of Proposition~\ref{prop:sharp}]
For (i), let $c \le 1$, let $B$ be uniform on $\{-1, 1\}$, and let $X$ have mass $c/2$ at each of $\pm 1$ and $1 - c$ at $0$. The law of $X$ is symmetric, hence centered, and
\begin{align}
    \Prob(|X| > t) = c\,\one\left(t < 1\right) = c\,\Prob(|B| > t),
    \qquad t \ge 0,
    \notag
\end{align}
so $X \in \cls(B, c)$. Let $\kappa \in (0,1)$ and $t \in (\kappa, 1)$. Then
\begin{align}
    \SL_X(t) = \frac{c}{2}\,(1 - t) > 0 = \SL_{\kappa B}(t),
    \notag
\end{align}
since $X - t$ is positive only on $\{X = 1\}$, while $\kappa B \le \kappa$ and $\kappa < t$. By \eqref{eq:slcriterion}, $X \not\lecx \kappa B$.

For (ii), let $\alpha > 1$, and let $B$ be the symmetric law with two-sided tail $T_B(t) = 1 \wedge t^{-\alpha}$, $t \ge 0$. Then, by \eqref{eq:layercake} at $|B|$,
\begin{align}
    \E\left[|B|\right] = 1 + \int_1^\infty t^{-\alpha}\,\diff t = \frac{\alpha}{\alpha - 1},
    \notag
\end{align}
and, for $t \ge 1$, by \eqref{eq:symm} and \eqref{eq:layercake} at $|B|$,
\begin{align}
    \SL_B(t) = \frac12\int_t^\infty s^{-\alpha}\,\diff s = \frac{t^{1 - \alpha}}{2(\alpha - 1)} .
    \label{eq:paretomass}
\end{align}
Put $t_1 \coloneqq 1 \vee c^{1/\alpha}$. Since $c\,t^{-\alpha} \le 1$ for $t \ge t_1$, the envelope of $\cls(B, c)$ satisfies
\begin{align}
    \eta(t) = 1 \wedge c\,T_B(t) = c\,t^{-\alpha},
    \qquad t \ge t_1.
    \notag
\end{align} Let $\rho$ be its split level and $a_\rho \coloneqq \inf\{t \ge 0 \colon \eta(t) \le \rho\}$, as in Section~\ref{sec:lub}, which is finite since $\eta$ tends to $0$; by monotonicity and right-continuity, $\eta \le \rho$ on $[a_\rho, \infty)$. Let $\kappa' > 0$ and $t \ge a_\rho \vee t_1 \vee \kappa'$. Then
\begin{align}
    \SL_{X^\star}(t) &= \SL_\Up(t) = \int_t^\infty (\eta \wedge \rho) = \int_t^\infty \eta = \int_t^\infty c\,s^{-\alpha}\,\diff s = \frac{c\,t^{1 - \alpha}}{\alpha - 1},
    \notag\\
    \SL_{\kappa' B}(t) &= \kappa'\,\SL_B(t/\kappa') = \frac{\kappa'^{\alpha}\,t^{1 - \alpha}}{2(\alpha - 1)},
    \label{eq:paretotransforms}
\end{align}
the first equality by Proposition~\ref{prop:witnesses}, the second by \eqref{eq:slupsilon}, the third by $\eta \le \rho$ on $[t, \infty)$, the fourth by $t \ge t_1$, and the last two by the scaling identity in \eqref{eq:layercake} and \eqref{eq:paretomass} at $t/\kappa' \ge 1$. If $X^\star \lecx \kappa' B$, then $\SL_{X^\star}(t) \le \SL_{\kappa' B}(t)$ by \eqref{eq:slcriterion}, and \eqref{eq:paretotransforms} gives $2c \le \kappa'^\alpha$. So no $\kappa' < (2c)^{1/\alpha}$ satisfies $X \lecx \kappa' B$ for every $X \in \cls(B, c)$. For the symmetric full element $S$, whose two-sided tail is $\eta$, and $t$ at least $t_1 \vee \kappa'$, by \eqref{eq:symm} and \eqref{eq:layercake} at $|S|$,
\begin{align}
    \SL_S(t) = \frac12\int_t^\infty \eta = \frac{c\,t^{1 - \alpha}}{2(\alpha - 1)},
    \notag
\end{align}
so $S \lecx \kappa' B$ forces $c \le \kappa'^\alpha$ by \eqref{eq:paretotransforms}: no $\kappa' < c^{1/\alpha}$ is valid for the symmetric elements. For (iii), since $b^{1/\alpha} \to b$ as $\alpha \downarrow 1$ for $b > 0$, the Pareto benchmarks exclude every factor below $2c$ for the class and every factor below $c$ for its symmetric elements; when $c \le 1$, part (i) excludes every factor below $1$, already for a symmetric element. Together, no factor below $2c \vee 1$ is valid for every benchmark, and no factor below $c \vee 1$ is valid for the symmetric elements of every benchmark.

Finally, for (iv), let $\kappa > 0$ and fix an integer $N > \kappa$. Let $B$ and $X$ be given by
\begin{align}
    \Prob(B = -N) = \frac{1}{N + 1},
    \qquad
    \Prob(B = 1) = \frac{N}{N + 1},
    \qquad
    X \coloneqq -B.
    \notag
\end{align} Both are centered, since $\E[B] = 0$ by the choice of the two masses, and they have the same two-sided tail. Since $B \le 1$, $\kappa B \le \kappa$ and $\E\left[(\kappa B - \kappa)_+\right] = 0$, while
\begin{align}
    \E\left[(X - \kappa)_+\right] = \frac{N - \kappa}{N + 1} > 0,
    \notag
\end{align}
since $X = N$ with probability $1/(N + 1)$ and $X = -1$ otherwise. So $\SL_X(\kappa) > \SL_{\kappa B}(\kappa)$, and $X \not\lecx \kappa B$ by the criterion \eqref{eq:slcriterion}.
\end{proof}

The next lemma turns the tangent line \eqref{eq:tangentline} into a lower bound on $d$.

\begin{lem}[Tangent lower bound]
\label{lem:tangent}
Let $\eta$ be an envelope with integral $\mu$ and split level $\rho$, and let $B$ be a benchmark whose right tail $u \mapsto \Prob(B > u)$ is continuous and strictly decreasing from $1/2$ to $0$ on $[0,\infty)$; let $z$ be the unique $z \ge 0$ with $\Prob(B > z) = \rho$. If $\Up \lecx dB$ for some $d > 0$, then
\begin{align}
    d \ge \frac{\mu}{2\,\E\left[B\,\one\left(B > z\right)\right]}.
    \label{eq:tangentbound}
\end{align}
\end{lem}

\begin{proof}
If $\Up \lecx dB$, then $\SL_{dB} \ge \SL_\Up$ by \eqref{eq:slcriterion}, so, by \eqref{eq:tangentline}, the function
\begin{align}
    k(t) \coloneqq \SL_{dB}(t) + \rho t,
    \qquad t \ge 0,
    \notag
\end{align}
satisfies $k \ge \mu/2$ on $[0,\infty)$. By Lemma~\ref{lem:calculus}, $k$ is convex with right derivative
\begin{align}
    k'_+(t) = \rho - \Prob(dB > t) = \rho - \Prob\Bigl(B > \frac{t}{d}\Bigr),
    \notag
\end{align}
which is negative for $t < dz$ and positive for $t > dz$, since the right tail of $B$ is strictly decreasing with value $\rho$ at $z$. Thus $k$ is minimal at $dz$: the line \eqref{eq:tangentline} lies below $\SL_{dB}$ exactly when it does so at $dz$, and is tangent to $\SL_{dB}$ there when $k(dz) = \mu/2$. From $k \ge \mu/2$ at $t = dz$,
\begin{align}
    \frac{\mu}{2} \le k(dz) = d\,\SL_B(z) + \rho\,dz = d\,\E\left[(B - z)_+\right] + dz\,\Prob(B > z) = d\,\E\left[B\,\one\left(B > z\right)\right],
    \label{eq:tangenth}
\end{align}
the first equality by the scaling identity in \eqref{eq:layercake}, the second by $\Prob(B > z) = \rho$, and the third because $(B - z)_+ + z\,\one\left(B > z\right)$ is $B\,\one\left(B > z\right)$. This is \eqref{eq:tangentbound}.
\end{proof}

\begin{proof}[Verification of Example~\ref{ex:classical}]
For the exponential envelope,
\begin{align}
    \eta(t) =
    \begin{cases}
        1 & \text{if } 0 \le t \le \log 2, \\
        2e^{-t} & \text{if } t > \log 2,
    \end{cases}
    \qquad
    \mu = 1 + \log 2 .
    \notag
\end{align}
For $r \in (0, 1/2]$, the set $\{\eta > r\}$ is $[0, \log(2/r))$, so that
\begin{align}
    \Psi(r) = r\log(2/r) + \int_{\log(2/r)}^\infty 2e^{-t}\,\diff t = r\log(2/r) + r,
    \notag
\end{align}
which gives the split equation of Example~\ref{ex:classical}. The right tail $\Prob(L > u) = e^{-u}/2$ is continuous and strictly decreasing from $1/2$ to $0$ on $[0,\infty)$, so that
\begin{align}
    z = \log\frac{1}{2\rho},
    \qquad
    \E\left[L\,\one\left(L > z\right)\right] = \frac12\int_z^\infty u e^{-u}\,\diff u = \frac{(1 + z)e^{-z}}{2} = \rho(1 + z).
    \notag
\end{align}

For the Gaussian envelope,
\begin{align}
    \eta(t) =
    \begin{cases}
        1 & \text{if } 0 \le t \le \sqrt{2\log 2}, \\
        2e^{-t^2/2} & \text{if } t > \sqrt{2\log 2},
    \end{cases}
    \qquad
    \int_x^\infty e^{-s^2/2}\,\diff s = \sqrt{2\pi}\,\overline\Phi(x),
    \quad x \in \R,
    \notag
\end{align}
so that the integral and the function $\Psi$ are
\begin{align}
    \mu &= \sqrt{2\log 2} + 2\sqrt{2\pi}\,\overline\Phi\bigl(\sqrt{2\log 2}\bigr),
    \notag\\
    \Psi(r) &= r\sqrt{2\log(2/r)} + 2\sqrt{2\pi}\,\overline\Phi\bigl(\sqrt{2\log(2/r)}\bigr),
    \qquad r \in (0, 1/2].
    \notag
\end{align}
The right tail $\overline\Phi$ of $G$ is continuous and strictly decreasing from $1/2$ to $0$ on $[0,\infty)$, and
\begin{align}
    \E\left[G\,\one\left(G > z\right)\right] = \varphi(z).
    \notag
\end{align}
For the value of $\sigma_\star^2$ in Section~\ref{sec:sums}, let $a_\rho = \sqrt{2\log(2/\rho)}$. By \eqref{eq:witness}, the law of $X^\star$ for the Gaussian envelope has the density
\begin{align}
    2|x|\,e^{-x^2/2}\,\one\left(x \in (-a_\rho, -\sqrt{2\log 2}) \cup (a_\rho, \infty)\right),
    \qquad x \in \R,
    \notag
\end{align}
and no other mass. The function $\beta \mapsto 2\beta^{-2}\log \E\left[e^{\beta X^\star}\right]$ tends to $\E\left[(X^\star)^2\right] = 2 + 2\log 2$ as $\beta \downarrow 0$, and its maximum is computed numerically.

In both cases, with $B = L$ or $B = G$, the lower bound of Example~\ref{ex:classical} reads
\begin{align}
    d \ge \frac{\mu}{2\rho(1 + z)} = d_{\mathrm E} \quad \text{for } B = L,
    \qquad
    d \ge \frac{\mu}{2\varphi(z)} = d_{\mathrm G} \quad \text{for } B = G,
    \notag
\end{align}
with $d_{\mathrm E}$ and $d_{\mathrm G}$ given by \eqref{eq:dE} and \eqref{eq:dG}, while Theorems 16 and 1 of \citet{davispower2026sharp} give $X \lecx d_{\mathrm E} L$ and $X \lecx d_{\mathrm G} G$ for every $X \in \cls(\eta)$. At $d = d_{\mathrm E}$ and at $d = d_{\mathrm G}$, equality holds in \eqref{eq:tangentbound}, so \eqref{eq:tangenth} gives $\SL_{dB}(dz) = \mu/2 - \rho\,dz$. Numerically,
\begin{align}
    d_{\mathrm E}\,z &\approx 1.043, & a_\rho &= \log(2/\rho) \approx 1.937 && \text{for the exponential envelope},
    \notag\\
    d_{\mathrm G}\,z &\approx 0.625, & a_\rho &= \sqrt{2\log(2/\rho)} \approx 1.803 && \text{for the Gaussian envelope}.
    \notag
\end{align}
So $dz \le a_\rho$ in both cases, and \eqref{eq:tangentline} and Proposition~\ref{prop:witnesses} give
\begin{align}
    \Ebar_\eta (x - dz)_+ = \SL_\Up(dz) = \frac{\mu}{2} - \rho\,dz = \SL_{dB}(dz),
    \notag
\end{align}
so the expectation of this hinge at $dB$ equals its upper expectation. The other values in Example~\ref{ex:classical} are computed numerically from these formulas.
\end{proof}

\section{Sums of independent elements}
\label{sec:proofsums}

\begin{proof}[Proof of Proposition~\ref{prop:mgf}]
We treat \eqref{eq:mgfstar} when $e^{\beta x}$ is integrable at the envelope, then when it is not, and finally the symmetric elements.

\medskip
Suppose first that $e^{\beta x}$ is integrable at the envelope. Its chord slope at the radius $r > 0$ is nondecreasing in $r$:
\begin{align}
    s(r) = \frac{e^{\beta r} - e^{-\beta r}}{2r} = \frac{\sinh(\beta r)}{r} .
    \notag
\end{align}
Claim (iii) of Corollary~\ref{cor:scores}, proved in Appendix~\ref{sec:proofvalue}, therefore gives $\Ebar_\eta\, e^{\beta x} = \E[e^{\beta X^\star}]$. Since $X \in \cls(\eta)$ if and only if $-X \in \cls(\eta)$, the suprema of $\E[e^{-\beta X}]$ and of $\E[e^{\beta X}]$ over the class coincide:
\begin{align}
    \Ebar_\eta\, e^{-\beta x} = \sup_{X \in \cls(\eta)} \E\left[e^{\beta (-X)}\right] = \Ebar_\eta\, e^{\beta x} = \E\left[e^{\beta X^\star}\right] .
    \notag
\end{align}

\medskip
Suppose now that $e^{\beta x}$ is not integrable at the envelope. Since $e^{-\beta r} \le 1$, this means that $\E[e^{\beta R}] = +\infty$. By \eqref{eq:witness}, $\Prob(X^\star < -t) = 0$ for $t \ge a_\rho$, so that $X^\star = |X^\star|$ on the event $\{|X^\star| > a_\rho\}$, and $|X^\star|$ has the law of $R$. Keeping only this event in the expectation gives
\begin{align}
    \E\left[e^{\beta X^\star}\right] \ge \E\left[e^{\beta |X^\star|}\,\one\left(|X^\star| > a_\rho\right)\right] = \E\left[e^{\beta R}\,\one\left(R > a_\rho\right)\right] \ge \E\left[e^{\beta R}\right] - e^{\beta a_\rho} = +\infty .
    \notag
\end{align}
As $X^\star$ and $-X^\star$ belong to the class, the three quantities in \eqref{eq:mgfstar} are $+\infty$.

\medskip
For \eqref{eq:mgfsymm}, let $X \in \cls(\eta)$ have a symmetric law. Since $X$ and $-X$ have the same law,
\begin{align}
    \E\left[e^{\beta X}\right] = \E\Bigl[\frac{e^{\beta X} + e^{-\beta X}}{2}\Bigr] = \E\left[\cosh(\beta X)\right] = \E\left[\cosh(\beta |X|)\right] \in (0, +\infty] .
    \notag
\end{align}
By \eqref{eq:class}, $|X| \lest R$, where $\lest$ is the usual stochastic order, and $\cosh(\beta\,\cdot)$ is nondecreasing on $[0, \infty)$, so that \citep[(1.A.7)]{shaked2007stochastic}
\begin{align}
    \E\left[\cosh(\beta |X|)\right] \le \E\left[\cosh(\beta R)\right] .
    \notag
\end{align}
Equality holds at $X = S$, whose law is symmetric with $|S| \sim R$, so the supremum in \eqref{eq:mgfsymm} is $\E[\cosh(\beta R)] = \E[e^{\beta S}]$. Finally, $S \in \cls(\eta)$, so that $\E[e^{\beta S}] \le \Ebar_\eta\, e^{\beta x} = \E[e^{\beta X^\star}]$ by \eqref{eq:mgfstar}.
\end{proof}

\begin{proof}[Proof of Corollary~\ref{cor:sums}]
We first bound the moment generating function of the sum, then apply the Markov inequality, and finally identify the exponent through Cramér's theorem.

\medskip
Let $\beta \ge 0$. The variables $e^{\beta X_1}, \dots, e^{\beta X_N}$ are positive and independent, and Tonelli's theorem gives
\begin{align}
    \E\Bigl[e^{\beta \sum_{i=1}^N X_i}\Bigr] = \prod_{i=1}^N \E\left[e^{\beta X_i}\right],
    \label{eq:mgfprod}
\end{align}
both sides being in $(0, +\infty]$. Each factor is at most the corresponding factor of the extremal element of its envelope:
\begin{align}
    \E\left[e^{\beta X_i}\right] \le \E\left[e^{\beta X_i^\star}\right],
    \qquad i \in \{1, \dots, N\}.
    \notag
\end{align}
For $\beta > 0$, this is Proposition~\ref{prop:mgf} for the envelope $\eta_i$, and for $\beta = 0$ both sides equal $1$. Inserting these bounds in \eqref{eq:mgfprod} gives the first bound in \eqref{eq:sumbound}. When every $X_i$ has the law of $X_i^\star$, the factors in \eqref{eq:mgfprod} are those of the bound, and equality holds.

\medskip
For the second bound in \eqref{eq:sumbound}, let $x \in \R$ and $\beta > 0$. The Markov inequality, applied to the positive variable $e^{\beta \sum_i X_i}$, and then the first bound give
\begin{align}
    \Prob\Bigl(\sum_{i=1}^N X_i \ge x\Bigr) = \Prob\Bigl(e^{\beta \sum_{i=1}^N X_i} \ge e^{\beta x}\Bigr) \le e^{-\beta x}\,\E\Bigl[e^{\beta \sum_{i=1}^N X_i}\Bigr] \le e^{-\beta x}\prod_{i=1}^N \E\left[e^{\beta X_i^\star}\right].
    \notag
\end{align}
For $\beta = 0$, the right side equals $1$, and the bound is trivial.

\medskip
When $\eta_i = \eta$ for every $i$, the extremal elements all have the law of $X^\star$, and the second bound with $x = Nt$ reads
\begin{align}
    \Prob\Bigl(\sum_{i=1}^N X_i \ge Nt\Bigr) \le e^{-\beta Nt}\,\Bigl(\E\left[e^{\beta X^\star}\right]\Bigr)^N = \exp\Bigl(-N\Bigl(\beta t - \log \E\left[e^{\beta X^\star}\right]\Bigr)\Bigr),
    \qquad \beta \ge 0.
    \notag
\end{align}
Taking the infimum of the right side over $\beta \ge 0$ gives \eqref{eq:sumcramer}, by the definition \eqref{eq:cramerstar} of $\Lambda_\eta$.

\medskip
For the lower tails, the variables $-X_1, \dots, -X_N$ are independent, and $-X_i \in \cls(\eta_i)$ for every $i$, since the class is symmetric. The sum is at most $-x$ exactly when the sum of the $-X_i$ is at least $x$:
\begin{align}
    \Prob\Bigl(\sum_{i=1}^N X_i \le -x\Bigr) = \Prob\Bigl(\sum_{i=1}^N (-X_i) \ge x\Bigr).
    \notag
\end{align}
The bounds just proved therefore apply to the $-X_i$, with the same extremal elements.

\medskip
It remains to prove \eqref{eq:cramerlimit}. We first relate $\Lambda_\eta$ to the Cramér transform of $X^\star$. Let
\begin{align}
    \phi(\beta) \coloneqq \E\left[e^{\beta X^\star}\right] \in (0, +\infty],
    \qquad
    \Lambda(t) \coloneqq \sup_{\beta \in \R}\bigl(\beta t - \log \phi(\beta)\bigr),
    \qquad \beta, t \in \R.
    \notag
\end{align}
The Cramér transform $\Lambda$ takes the supremum over every real $\beta$, and $\Lambda_\eta$ over $\beta \ge 0$ only. Since $\E[X^\star] = 0$, the Jensen inequality gives $\log \phi(\beta) \ge \beta\,\E[X^\star] = 0$ for every $\beta$, so that
\begin{align}
    \beta t - \log \phi(\beta) \le \beta t \le 0 = 0 \cdot t - \log \phi(0),
    \qquad t \ge 0, \ \beta < 0.
    \notag
\end{align}
The negative values of $\beta$ thus do no better than $\beta = 0$, and $\Lambda = \Lambda_\eta$ on $[0, \infty)$. Since $\log \phi \ge 0$ and $\phi(0) = 1$, also $\Lambda(0) = 0$.

\medskip
Next, $\Lambda$ is finite where the envelope is positive. Let
\begin{align}
    t_\eta \coloneqq \sup\bigl\{s \ge 0 \colon \eta(s) > 0\bigr\} \in (0, \infty].
    \notag
\end{align}
By the monotonicity and the right-continuity of $\eta$, $\eta(t) > 0$ if and only if $t < t_\eta$. Let $0 \le s < s' < t_\eta$. By \eqref{eq:witness}, $\Prob(X^\star > s') = \eta(s') \wedge \rho$, so that, keeping only the event $\{X^\star > s'\}$ in the expectation,
\begin{align}
    \phi(\beta) \ge e^{\beta s'}\,\Prob(X^\star > s') = e^{\beta s'}\bigl(\eta(s') \wedge \rho\bigr),
    \qquad \beta \ge 0 .
    \notag
\end{align}
Taking logarithms, the nonnegative values of $\beta$ give at most a finite value at $s$:
\begin{align}
    \beta s - \log \phi(\beta) \le -\beta(s' - s) - \log\bigl(\eta(s') \wedge \rho\bigr) \le -\log\bigl(\eta(s') \wedge \rho\bigr),
    \qquad \beta \ge 0 .
    \notag
\end{align}
The negative values of $\beta$ give at most $0$, by the previous paragraph, and $\beta = 0$ gives $0$, so that
\begin{align}
    0 \le \Lambda(s) \le -\log\bigl(\eta(s') \wedge \rho\bigr) < \infty,
    \qquad 0 \le s < t_\eta .
    \notag
\end{align}
So $\Lambda$ is finite on $[0, t_\eta)$. As a supremum of affine functions of $t$, it is convex, hence continuous on $(0, t_\eta)$, and, being convex, nonnegative and zero at the origin, it is nondecreasing on $[0, \infty)$.

\medskip
Let now $S_N \coloneqq \sum_{i=1}^N X_i$ for independent copies $X_1, \dots, X_N$ of $X^\star$, and let $t \in (0, t_\eta)$, that is, $t > 0$ with $\eta(t) > 0$. Cramér's theorem in dimension one \citep[Section 2.2.1]{dembo2010large}, which holds without any assumption on $\phi$, bounds the probabilities of the closed set $[t, \infty)$ and of the open set $(t, \infty)$:
\begin{align}
    \limsup_{N \to \infty} \frac{1}{N}\log \Prob(S_N \ge Nt) &\le -\inf_{s \ge t} \Lambda(s) = -\Lambda(t),
    \notag\\
    \liminf_{N \to \infty} \frac{1}{N}\log \Prob(S_N > Nt) &\ge -\inf_{s > t} \Lambda(s) = -\Lambda(t).
    \notag
\end{align}
The first equality holds since $\Lambda$ is nondecreasing on $[0, \infty)$, and the second since it is also continuous at $t$. Since $\Prob(S_N \ge Nt) \ge \Prob(S_N > Nt)$ and $\Lambda(t) = \Lambda_\eta(t)$, the two bounds give \eqref{eq:cramerlimit}:
\begin{align}
    -\Lambda_\eta(t) \le \liminf_{N \to \infty} \frac{1}{N}\log \Prob(S_N \ge Nt) \le \limsup_{N \to \infty} \frac{1}{N}\log \Prob(S_N \ge Nt) \le -\Lambda_\eta(t).
    \notag
\end{align}

\medskip
When $t_\eta < \infty$, $X^\star \le t_\eta$ almost surely by \eqref{eq:witness}, and the sum reaches $Nt_\eta$ only when every summand equals $t_\eta$:
\begin{align}
    \Prob(S_N \ge Nt) = \Prob(X^\star = t_\eta)^N \ \text{ if } t = t_\eta,
    \qquad
    \Prob(S_N \ge Nt) = 0 \ \text{ if } t > t_\eta .
    \notag
\end{align}
These thresholds are therefore left out of \eqref{eq:cramerlimit}.
\end{proof}

\begin{proof}[Proof of Proposition~\ref{prop:sumlub}]
We first recall why $L_N$ exists, then treat the large thresholds, and finally the two limits. Throughout, a sum of elements is the sum $W = X_1 + \dots + X_N$ of independent elements $X_1, \dots, X_N$ of $\cls(\eta)$, and $\Up_1, \dots, \Up_N$ are independent copies of $\Up$.

\medskip
A sum of elements $W$ is centered. By Theorem~\ref{thm:lub}, $X_i \lecx \Up_i$ for every $i$, and the convex order is preserved by sums of independent variables \citep[Theorem 3.A.12(d)]{shaked2007stochastic}, so $W \lecx \Up_1 + \dots + \Up_N$. The laws of the sums of elements thus have a common mean and an upper bound, hence a least upper bound $L_N$, whose stop-loss transform is the supremum of theirs \citep[Proposition 3.9]{brueckerhoff2022shadow}. Since $\Up_1 + \dots + \Up_N$ is an upper bound, $L_N \lecx \Up_1 + \dots + \Up_N$, and \eqref{eq:slcriterion} gives, for every sum of elements $W$,
\begin{align}
    \SL_W(t) \le \SL_{L_N}(t) = \sup_{W'} \SL_{W'}(t) \le \SL_{\Up_1 + \dots + \Up_N}(t),
    \qquad t \in \R,
    \label{eq:sumsandwich}
\end{align}
the supremum being over the sums of elements $W'$.

\medskip
Suppose that $\eta$ vanishes on $[T, \infty)$, and let $t \ge (N - 1)T$. By \eqref{eq:witness} and \eqref{eq:upsilon}, $X^\star \le T$ and $\Up \le T$ almost surely. Let $y_1, \dots, y_N$ be real numbers, all at most $T$, whose sum exceeds $t$. Then every $y_j$ is positive, since the other $N - 1$ numbers have a sum at most $(N - 1)T$:
\begin{align}
    y_j > t - \sum_{i \ne j} y_i \ge (N - 1)T - (N - 1)T = 0,
    \qquad j \in \{1, \dots, N\}.
    \notag
\end{align}
For all real numbers $y_1, \dots, y_N$ at most $T$, therefore,
\begin{align}
    \Bigl(\sum_{i=1}^N y_i - t\Bigr)_+ = \Bigl(\sum_{i=1}^N y_i - t\Bigr)_+ \prod_{i=1}^N \one\left(y_i > 0\right).
    \notag
\end{align}
The stop-loss transform at $t$ of a sum of independent variables, all at most $T$, thus depends only on the restrictions of their laws to $(0, \infty)$. Since $\Up$ is symmetric, \eqref{eq:upsilon} and \eqref{eq:witness} give
\begin{align}
    \Prob(\Up > s) = \eta(s) \wedge \rho = \Prob(X^\star > s),
    \qquad s \ge 0,
    \notag
\end{align}
so the laws of $\Up$ and $X^\star$ have the same restriction to $(0, \infty)$, and
\begin{align}
    \SL_{X_1^\star + \dots + X_N^\star}(t) = \SL_{\Up_1 + \dots + \Up_N}(t) .
    \notag
\end{align}
The sum of the $X_i^\star$ is a sum of elements, so \eqref{eq:sumsandwich} at $W = X_1^\star + \dots + X_N^\star$ gives \eqref{eq:sumlubtail}.

\medskip
Suppose now that $\E[R^2] < \infty$, and fix $t \in \R$. By the scaling identity in \eqref{eq:layercake} and \eqref{eq:sumsandwich},
\begin{align}
    \SL_{L_N/\sqrt N}(t) = \sup_{W} \SL_{W/\sqrt N}(t),
    \label{eq:supscaled}
\end{align}
the supremum being over the sums of $N$ elements. We use two standard facts. If centered variables $V_k$ converge in law to $V$ and $\sup_k \E[V_k^2] < \infty$, then the variables $(V_k - t)_+$ are uniformly integrable and
\begin{align}
    \lim_{k \to \infty} \SL_{V_k}(t) = \SL_V(t),
    \label{eq:uiconv}
\end{align}
see \citet[Section 25]{billingsley1995probability}. For $0 \le a \le b$, $aG \lecx bG$ \citep[Theorem 3.A.18]{shaked2007stochastic}, so that $\SL_{aG}(t) \le \SL_{bG}(t)$.

\medskip
For the lower bound, let $W_N$ be the sum of $N$ independent copies of the symmetric full element $S$, which are centered with variance $\E[S^2] = \sigma_R^2$. By the central limit theorem, $W_N/\sqrt N$ converges in law to $\sigma_R G$, and its second moment is $\sigma_R^2$. So \eqref{eq:uiconv} and \eqref{eq:supscaled} give
\begin{align}
    \liminf_{N \to \infty} \SL_{L_N/\sqrt N}(t) \ge \lim_{N \to \infty} \SL_{W_N/\sqrt N}(t) = \SL_{\sigma_R G}(t) .
    \notag
\end{align}

\medskip
For the upper bound, we argue by contradiction. If the upper limit of the left side of \eqref{eq:supscaled} exceeded $\SL_{\sigma_R G}(t)$, there would be $\epsilon > 0$, integers $N_k \to \infty$ and, for every $k$, independent elements $X_{k,1}, \dots, X_{k,N_k}$ such that
\begin{align}
    \SL_{V_k}(t) \ge \SL_{\sigma_R G}(t) + \epsilon,
    \qquad
    V_k \coloneqq \frac{1}{\sqrt{N_k}} \sum_{i=1}^{N_k} X_{k,i} .
    \label{eq:cltcontra}
\end{align}
By \eqref{eq:class}, $|X_{k,i}| \lest R$, so that $\E[g(|X_{k,i}|)] \le \E[g(R)]$ for every nonnegative nondecreasing $g$ on $[0,\infty)$ \citep[(1.A.7)]{shaked2007stochastic}. With $g(r) = r^2$, the variance of $V_k$ satisfies
\begin{align}
    v_k \coloneqq \E[V_k^2] = \frac{1}{N_k} \sum_{i=1}^{N_k} \E[X_{k,i}^2] \le \sigma_R^2,
    \notag
\end{align}
and, along a subsequence, $v_k$ converges to some $v \in [0, \sigma_R^2]$. Two cases occur.

If $v = 0$, then
\begin{align}
    \bigl|\SL_{V_k}(t) - (-t)_+\bigr| \le \E\left[|V_k|\right] \le \sqrt{v_k} \longrightarrow 0,
    \notag
\end{align}
since $x \mapsto (x - t)_+$ is $1$-Lipschitz, and $(-t)_+ \le \SL_{\sigma_R G}(t)$ by Jensen's inequality. This contradicts \eqref{eq:cltcontra}.

If $v > 0$, we check the Lindeberg condition for the rows $X_{k,1}, \dots, X_{k,N_k}$, whose sums have variance $N_k v_k$. For $\delta > 0$ and $a_k \coloneqq \delta\sqrt{N_k v_k}$, the function $g(r) = r^2\,\one\left(r > a_k\right)$ is nondecreasing on $[0, \infty)$. The comparison with $R$ just used therefore gives
\begin{align}
    \frac{1}{N_k v_k} \sum_{i=1}^{N_k} \E\left[X_{k,i}^2\,\one\left(|X_{k,i}| > a_k\right)\right]
    \le \frac{1}{v_k}\,\E\left[R^2\,\one\left(R > a_k\right)\right] \longrightarrow 0,
    \notag
\end{align}
by dominated convergence, since $a_k \to \infty$ and $\E[R^2] < \infty$. By the Lindeberg central limit theorem \citep[Section 27]{billingsley1995probability}, $V_k/\sqrt{v_k}$ converges in law to $G$, hence $V_k$ to $\sqrt v\,G$. Since $\E[V_k^2] \le \sigma_R^2$, \eqref{eq:uiconv} and $\sqrt v \le \sigma_R$ give
\begin{align}
    \lim_{k \to \infty} \SL_{V_k}(t) = \SL_{\sqrt v\,G}(t) \le \SL_{\sigma_R G}(t),
    \notag
\end{align}
which again contradicts \eqref{eq:cltcontra}. This proves the first limit in \eqref{eq:sumlubclt}.

\medskip
The variables $\Up_i$ are independent and centered, with the same law and with variance $\sigma_\Up^2$, which is finite since the two-sided tail of $\Up$ is at most $2\eta$. The central limit theorem and \eqref{eq:uiconv} give the second limit in \eqref{eq:sumlubclt}. By the verification of the gap of the square loss in Appendix~\ref{sec:proofprice}, $\sigma_\Up > \sigma_R$ unless $\eta$ is rectangular. Finally, for $a > 0$, with the density $\varphi$ and the right tail $\overline\Phi$ of $G$,
\begin{align}
    \SL_{aG}(t) = a\,\varphi(t/a) - t\,\overline\Phi(t/a),
    \qquad
    \frac{\partial}{\partial a}\,\SL_{aG}(t) = \varphi(t/a) > 0,
    \notag
\end{align}
so $a \mapsto \SL_{aG}(t)$ is increasing, and the second limit is larger than the first at every $t$ when $\eta$ is not rectangular. For every large $N$, the transforms of $L_N$ and of $\Up_1 + \dots + \Up_N$ then differ at $t\sqrt N$, and the two laws differ.
\end{proof}

\begin{proof}[Proof of Corollary~\ref{cor:contraction}]
We first reduce \eqref{eq:cxvector} to a nonnegative convex function, then replace the coordinates one at a time, and finally deduce \eqref{eq:contraction} from the symmetry of the least upper bounds. Both inequalities involve only the laws of $X \coloneqq (X_1, \dots, X_N)$ and $\Up \coloneqq (\Up_1, \dots, \Up_N)$, so we may assume that the $2N$ variables $X_1, \dots, X_N, \Up_1, \dots, \Up_N$ are independent.

\medskip
Let $\Phi \colon \R^N \to \R$ be convex. Since $\Phi$ is convex and finite, it lies above an affine function equal to it at the origin: there is $b \in \R^N$ such that the function $h$ below is convex and nonnegative,
\begin{align}
    h(y) \coloneqq \Phi(y) - \Phi(0) - \langle b, y \rangle \ge 0,
    \qquad y \in \R^N.
    \notag
\end{align}
The coordinates of $X$ and $\Up$ are integrable and centered, so that $\E[\langle b, X \rangle] = \E[\langle b, \Up \rangle] = 0$, and the expectations of $\Phi$ are those of $h$ up to the constant $\Phi(0)$:
\begin{align}
    \E[\Phi(X)] = \Phi(0) + \E[h(X)],
    \qquad
    \E[\Phi(\Up)] = \Phi(0) + \E[h(\Up)],
    \qquad
    \E[h(X)], \E[h(\Up)] \in [0, \infty].
    \notag
\end{align}
Both sides of \eqref{eq:cxvector} are thus well defined in $(-\infty, \infty]$, and it suffices to prove that
\begin{align}
    \E[h(X)] \le \E[h(\Up)].
    \label{eq:hreduced}
\end{align}

\medskip
To replace the coordinates one at a time, let $Z^{(k)}$, for $k \in \{0, \dots, N\}$, be the vector whose first $k$ coordinates are those of $\Up$ and whose other coordinates are those of $X$:
\begin{align}
    Z^{(k)} \coloneqq \bigl(\Up_1, \dots, \Up_k, X_{k+1}, \dots, X_N\bigr),
    \qquad
    Z^{(0)} = X,
    \qquad
    Z^{(N)} = \Up .
    \notag
\end{align}
Fix $k \in \{1, \dots, N\}$. The vectors $Z^{(k-1)}$ and $Z^{(k)}$ differ only in their $k$-th coordinate, which is $X_k$ for the first and $\Up_k$ for the second. Their other $N - 1$ coordinates form a vector $W$, independent of $X_k$ and of $\Up_k$. For $w \in \R^{N-1}$, let $h_w(x)$ be the value of $h$ at the point whose $k$-th coordinate is $x$ and whose other coordinates are those of $w$. The function $h_w$ is convex and nonnegative on $\R$, and $X_k \lecx \Up_k$ by Theorem~\ref{thm:lub}, so that \eqref{eq:cx} gives
\begin{align}
    \E\left[h_w(X_k)\right] \le \E\left[h_w(\Up_k)\right] \in [0, \infty],
    \qquad w \in \R^{N-1}.
    \notag
\end{align}
Let $P_W$ be the law of $W$. By independence and Tonelli's theorem, which applies since $h \ge 0$, integrating this inequality against $P_W$ gives
\begin{align}
    \E\bigl[h\bigl(Z^{(k-1)}\bigr)\bigr]
    = \int \E\left[h_w(X_k)\right] P_W(\diff w)
    \le \int \E\left[h_w(\Up_k)\right] P_W(\diff w)
    = \E\bigl[h\bigl(Z^{(k)}\bigr)\bigr].
    \notag
\end{align}
Chaining these $N$ inequalities from $Z^{(0)} = X$ to $Z^{(N)} = \Up$ gives \eqref{eq:hreduced}:
\begin{align}
    \E[h(X)] = \E\bigl[h\bigl(Z^{(0)}\bigr)\bigr] \le \E\bigl[h\bigl(Z^{(1)}\bigr)\bigr] \le \dots \le \E\bigl[h\bigl(Z^{(N)}\bigr)\bigr] = \E[h(\Up)].
    \notag
\end{align}
When both expectations of $\Phi$ are finite, this is the induction in the proof of \citet[Theorem 7.A.24]{shaked2007stochastic}; the reduction to the nonnegative $h$ removes the integrability assumption.

\medskip
For \eqref{eq:contraction}, let $x_1, \dots, x_N$ be vectors of a normed space, and let $F \colon [0, \infty) \to \R$ be convex and nondecreasing. We apply \eqref{eq:cxvector} to the function
\begin{align}
    \Phi(y) \coloneqq F\bigl(\|L y\|\bigr),
    \qquad
    L y \coloneqq \sum_{i=1}^N y_i\,x_i,
    \qquad y \in \R^N.
    \notag
\end{align}
For $y, y' \in \R^N$ and $\lambda \in [0, 1]$, the linearity of $L$, the triangle inequality and the monotonicity of $F$ give the first inequality below, and the convexity of $F$ the second:
\begin{align}
    \Phi\bigl(\lambda y + (1 - \lambda) y'\bigr)
    \le F\bigl(\lambda\|L y\| + (1 - \lambda)\|L y'\|\bigr)
    \le \lambda\,\Phi(y) + (1 - \lambda)\,\Phi(y').
    \notag
\end{align}
So $\Phi$ is convex, and \eqref{eq:cxvector} gives
\begin{align}
    \E\biggl[F\biggl(\biggl\|\sum_{i=1}^N X_i\,x_i\biggr\|\biggr)\biggr] \le \E\biggl[F\biggl(\biggl\|\sum_{i=1}^N \Up_i\,x_i\biggr\|\biggr)\biggr].
    \label{eq:normstep}
\end{align}
It remains to write the right side with random signs. The variables $\Up_i$ are independent, with symmetric laws, so $(\Up_1, \dots, \Up_N)$ is a symmetric sequence in the sense of \citet[p.~96]{ledoux1991probability}: if $\varepsilon_1, \dots, \varepsilon_N$ are independent uniform signs, independent of $\Up$, then, given the signs, the variables $\varepsilon_i\Up_i$ are independent with the laws of the $\Up_i$, so that
\begin{align}
    \bigl(\varepsilon_1\Up_1, \dots, \varepsilon_N\Up_N\bigr) \sim \bigl(\Up_1, \dots, \Up_N\bigr).
    \notag
\end{align}
Let $\operatorname{sgn}(x)$ be the sign of $x$, with $\operatorname{sgn}(0) \coloneqq 1$, and let $\varepsilon'_i \coloneqq \varepsilon_i\operatorname{sgn}(\Up_i)$. Given $\Up$, the variables $\varepsilon'_1, \dots, \varepsilon'_N$ are independent uniform signs, independent of $\Up$, hence of $|\Up_1|, \dots, |\Up_N|$, and
\begin{align}
    \varepsilon_i\Up_i = \varepsilon'_i\,|\Up_i|,
    \qquad
    \bigl(\Up_1, \dots, \Up_N\bigr) \sim \bigl(\varepsilon'_1|\Up_1|, \dots, \varepsilon'_N|\Up_N|\bigr),
    \notag
\end{align}
as in the proof of \citet[Lemma 4.5]{ledoux1991probability}. The right side of \eqref{eq:normstep} depends only on the law of $(\Up_1, \dots, \Up_N)$, so that
\begin{align}
    \E\biggl[F\biggl(\biggl\|\sum_{i=1}^N \Up_i\,x_i\biggr\|\biggr)\biggr] = \E\biggl[F\biggl(\biggl\|\sum_{i=1}^N \varepsilon'_i\,|\Up_i|\,x_i\biggr\|\biggr)\biggr].
    \notag
\end{align}
The pair formed by the signs $\varepsilon'_i$ and the weights $|\Up_i|$ has the law of the pair in \eqref{eq:contraction}, and \eqref{eq:normstep} with this identity gives \eqref{eq:contraction}.
\end{proof}

Both hypotheses of \eqref{eq:contraction} are needed. For $F(t) = (1 - t)_+$, which is convex and nonincreasing, and $X_i = 0$, which belongs to every class, the left side of \eqref{eq:contraction} is $1$, and its right side is smaller as soon as $\sum_i \Up_i x_i \ne 0$ with positive probability. For the rectangular envelope $\one\left(t < 1\right)$, whose least upper bound is a uniform sign, take the dependent coefficients $X_1 = X_2 = \varepsilon$, with $\varepsilon$ a uniform sign, the vectors $x_1 = x_2 = 1$ of $\R$ and $F(t) = t^2$; then the two sides are
\begin{align*}
    \E\bigl[(X_1 + X_2)^2\bigr] = \E\bigl[(2\varepsilon)^2\bigr] = 4,
    \qquad
    \E\bigl[(\varepsilon_1 + \varepsilon_2)^2\bigr] = 2,
\end{align*}
with independent uniform signs $\varepsilon_1$ and $\varepsilon_2$ on the right.

\begin{proof}[Proof of Corollary~\ref{cor:lipschitz}]
The proof first replaces the coefficients, by Corollary~\ref{cor:contraction}, and then removes the contractions, by the theorem of \citet[Theorem 4.12]{ledoux1991probability} applied conditionally on the absolute values of the least upper bounds.

\medskip
For each $t \in T$, the map $x \mapsto \sum_i x_i\varphi_i(t_i)$ is linear on $\R^N$, and $T$ is bounded, so the supremum over $t$ is a finite convex function of $x$. A convex nondecreasing function of a finite convex function is convex, so the two functions
\begin{align*}
    \Phi_G(x) \coloneqq G\biggl(\sup_{t \in T}\sum_{i=1}^N x_i\,\varphi_i(t_i)\biggr),
    \qquad
    \Phi_F(x) \coloneqq F\biggl(\frac12\sup_{t \in T}\biggl|\sum_{i=1}^N x_i\,\varphi_i(t_i)\biggr|\biggr)
\end{align*}
are convex on $\R^N$. Corollary~\ref{cor:contraction}, applied to them, replaces each $X_i$ by $\Up_i$:
\begin{align*}
    \E\left[\Phi_G(X_1, \dots, X_N)\right] \le \E\left[\Phi_G(\Up_1, \dots, \Up_N)\right],
    \qquad
    \E\left[\Phi_F(X_1, \dots, X_N)\right] \le \E\left[\Phi_F(\Up_1, \dots, \Up_N)\right].
\end{align*}

\medskip
The variables $\Up_i$ are independent with symmetric laws, so $(\Up_1, \dots, \Up_N)$ has the law of $(\varepsilon_1|\Up_1|, \dots, \varepsilon_N|\Up_N|)$, with independent uniform signs $\varepsilon_i$, independent of the $|\Up_i|$ \citep[p.~96]{ledoux1991probability}. Fix the values $r_i \coloneqq |\Up_i|$. The maps $\psi_i(u) \coloneqq r_i\varphi_i(u/r_i)$, with $\psi_i \coloneqq 0$ when $r_i = 0$, are contractions with $\psi_i(0) = 0$, and the set $T' \coloneqq \{(r_1t_1, \dots, r_Nt_N) \colon t \in T\}$ is bounded. With $s_i = r_it_i$,
\begin{align*}
    \sum_{i=1}^N \varepsilon_i r_i\,\varphi_i(t_i) = \sum_{i=1}^N \varepsilon_i\,\psi_i(s_i),
    \qquad
    \sum_{i=1}^N \varepsilon_i r_i\,t_i = \sum_{i=1}^N \varepsilon_i\,s_i .
\end{align*}
The inequality (4.20) in the proof of \citet[Theorem 4.12]{ledoux1991probability}, for convex nondecreasing $G$, and the statement of that theorem, for $F$, give
\begin{align*}
    \E\biggl[G\biggl(\sup_{s \in T'}\sum_{i=1}^N \varepsilon_i\,\psi_i(s_i)\biggr)\biggr] &\le \E\biggl[G\biggl(\sup_{s \in T'}\sum_{i=1}^N \varepsilon_i\,s_i\biggr)\biggr],
    \\
    \E\biggl[F\biggl(\frac12\sup_{s \in T'}\biggl|\sum_{i=1}^N \varepsilon_i\,\psi_i(s_i)\biggr|\biggr)\biggr] &\le \E\biggl[F\biggl(\sup_{s \in T'}\biggl|\sum_{i=1}^N \varepsilon_i\,s_i\biggr|\biggr)\biggr] .
\end{align*}
The function $G$ lies above an affine function with nonnegative slope, and the $\Up_i$ are integrable, so the negative parts of the variables in the four expectations are integrable. Integrating over the values $r_i$, and using $\varepsilon_i r_i \sim \Up_i$ jointly, turns the right sides into those of \eqref{eq:lipsup} and \eqref{eq:lipnorm}, and the left sides into $\E[\Phi_G(\Up_1, \dots, \Up_N)]$ and $\E[\Phi_F(\Up_1, \dots, \Up_N)]$. With the first step, this proves \eqref{eq:lipsup} and \eqref{eq:lipnorm}.
\end{proof}

\begin{proof}[Proof of Proposition~\ref{prop:normfactor}]
We first show that $\kappa_N(c)$ is nondecreasing and at most $2c \vee 1$, then compute $\kappa_1(c)$, and finally prove the lower bound $\lambda_N(c)$ with an explicit sum.

\medskip
Adding a coefficient $X_{N+1} = 0$, which belongs to every class, with $x_{N+1} = 0$, turns every instance of \eqref{eq:normfactor} with $N$ coefficients into an instance with $N + 1$ coefficients, so that
\begin{align*}
    \kappa_N(c) \le \kappa_{N+1}(c),
    \qquad
    \kappa_N(c) \le 2c \vee 1,
\end{align*}
the second bound being Corollary~\ref{cor:benchform} with $K_i = c$.

\medskip
For one coefficient, let $X_1 \in \cls(B_1, c)$. If $\E[|B_1|] = 0$, then $X_1 = 0$ and there is nothing to prove. Otherwise let $\eta \coloneqq 1 \wedge c\,\Prob(|B_1| > \cdot)$, with radius $R$ and symmetric full element $S$, so that $|S|$ has the law of $R$. The two-sided tail of $X_1$ is at most that of $R$, and the function $t \mapsto F(t\,\|x_1\|)$ is nondecreasing on $[0,\infty)$, so that
\begin{align*}
    \E\bigl[F\bigl(\|X_1 x_1\|\bigr)\bigr] = \E\bigl[F\bigl(|X_1|\,\|x_1\|\bigr)\bigr] \le \E\bigl[F\bigl(R\,\|x_1\|\bigr)\bigr] = \E\bigl[F\bigl(|S|\,\|x_1\|\bigr)\bigr] .
\end{align*}
The variable $S$ is a symmetric element of $\cls(B_1, c)$, so that $S \lecx (c \vee 1)B_1$ by Corollary~\ref{cor:dilation}, and $t \mapsto F(|t|\,\|x_1\|)$ is convex on $\R$. Hence
\begin{align*}
    \E\bigl[F\bigl(|S|\,\|x_1\|\bigr)\bigr] \le \E\bigl[F\bigl((c \vee 1)\,|B_1|\,\|x_1\|\bigr)\bigr],
    \qquad
    \kappa_1(c) \le c \vee 1 .
\end{align*}
Conversely, let $\|x_1\| = 1$ and $F(s) = (s - t)_+$. If $c \le 1$, let $B_1$ be a uniform sign, and let $X_1$ take the values $\pm 1$ with probability $c/2$ each and $0$ otherwise, so that $X_1 \in \cls(B_1, c)$. For $\kappa < 1$ and $t \in (\kappa, 1)$,
\begin{align*}
    \E\bigl[(|X_1| - t)_+\bigr] = c\,(1 - t) > 0 = \E\bigl[(\kappa|B_1| - t)_+\bigr],
\end{align*}
so that $\kappa_1(c) \ge 1$. If $c > 1$ and $\alpha > 1$, Proposition~\ref{prop:sharp}(ii) gives, for every $\kappa < c^{1/\alpha}$, a symmetric Pareto benchmark $B_1$ and an element $X_1 \in \cls(B_1, c)$ with a symmetric law such that $X_1 \not\lecx \kappa B_1$. By \eqref{eq:slcriterion} there is a threshold where the stop-loss transform of $X_1$ exceeds that of $\kappa B_1$, and, by \eqref{eq:reflect} and symmetry, there is one with $t \ge 0$. For symmetric laws and $t \ge 0$, $\E[(|Y| - t)_+] = 2\SL_Y(t)$, so that
\begin{align*}
    \E\bigl[(|X_1| - t)_+\bigr] = 2\SL_{X_1}(t) > 2\SL_{\kappa B_1}(t) = \E\bigl[(\kappa|B_1| - t)_+\bigr],
\end{align*}
and $\kappa$ fails. Letting $\alpha \downarrow 1$ gives $\kappa_1(c) \ge c$. Hence $\kappa_1(c) = c \vee 1$, and, by monotonicity, $\kappa_N(c) \ge c \vee 1$ for every $N$.

\medskip
For the lower bound $\lambda_N(c)$, let $c' \coloneqq c \wedge 1$, $a \coloneqq c \vee 1$, $\delta \in (0, c'/2]$, and let $X$ take the values below, with the probabilities below:
\begin{align*}
    -1,\quad 1,\quad L,\quad 0,
    \qquad
    c'\Bigl(1 - \frac{\delta}{2}\Bigr),\quad c'\,\frac{\delta}{2} - \delta^2,\quad \delta^2,\quad 1 - c',
    \qquad
    L \coloneqq 1 + \frac{c'(1 - \delta)}{\delta^2} .
\end{align*}
These are probabilities since $\delta \le c'/2$. The variable $X$ is centered, and its two-sided tail is a step function with two steps:
\begin{align*}
    \E[X] = -c' + c'\delta - \delta^2 + L\delta^2 = 0,
    \qquad
    \Prob(|X| > t) = \eta_{c,\delta}(t) \coloneqq c'\,\one\left(t < 1\right) + \delta^2\,\one\left(1 \le t < L\right) .
\end{align*}
Let $B$ have a symmetric law with $\Prob(|B| > t) = \eta_{c,\delta}(t)/c$, a two-sided tail since $c'/c \le 1$. Then $1 \wedge c\,\Prob(|B| > \cdot) = \eta_{c,\delta}$, so that $X \in \cls(B, c)$. Let $X_1, \dots, X_N$ and $B_1, \dots, B_N$ be independent copies of $X$ and $B$, and
\begin{align*}
    S_N \coloneqq \sum_{i=1}^N X_i,
    \qquad
    T_N \coloneqq \sum_{i=1}^N B_i,
    \qquad
    D \coloneqq \{X_i \ne L \text{ for every } i\} .
\end{align*}
We test \eqref{eq:normfactor} with $x_i = 1 \in \R$ and $F(t) = t$, which requires $\E[|S_N|] \le \kappa\,\E[|T_N|]$.

\medskip
For the sum of the $X_i$, the mean $\E[S_N] = 0$ gives $\E[S_N\one\left(D^c\right)] = -\E[S_N\one\left(D\right)]$. On $D$, each $X_i$ has the conditional mean $\E[X\one\left(X \ne L\right)]/(1 - \delta^2) = -(c' - c'\delta + \delta^2)/(1 - \delta^2)$, so that
\begin{align*}
    \E\bigl[|S_N|\bigr] \ge \bigl|\E[S_N\one\left(D\right)]\bigr| + \bigl|\E[S_N\one\left(D^c\right)]\bigr| = 2\bigl|\E[S_N\one\left(D\right)]\bigr| = 2N\bigl(c' - c'\delta + \delta^2\bigr)(1 - \delta^2)^{N-1} .
\end{align*}
For the sum of the $B_i$, the variable $B\one\left(|B| \le 1\right)$ has the law of $\varepsilon\beta'$, with $\beta'$ a Bernoulli variable of mean $(c' - \delta^2)/c \le c'/c = 1/a$. For a Bernoulli variable $\beta$ of mean $1/a$ and a convex $f$, the Jensen inequality $\E[f(\varepsilon)] \ge f(0)$ gives
\begin{align*}
    \E\bigl[f(\varepsilon\beta')\bigr] &= f(0) + \E[\beta']\bigl(\E[f(\varepsilon)] - f(0)\bigr)
    \\
    &\le f(0) + \E[\beta]\bigl(\E[f(\varepsilon)] - f(0)\bigr) = \E\bigl[f(\varepsilon\beta)\bigr],
\end{align*}
that is, $\varepsilon\beta' \lecx \varepsilon\beta$. The argument of the proof of Corollary~\ref{cor:contraction}, which uses only comparisons of independent coordinates, applied to the convex function $y \mapsto |\sum_i y_i|$, and the triangle inequality give
\begin{align*}
    \E\bigl[|T_N|\bigr] &\le \E\biggl[\biggl|\sum_{i=1}^N B_i\one\left(|B_i| \le 1\right)\biggr|\biggr] + \sum_{i=1}^N \E\bigl[|B_i|\,\one\left(|B_i| = L\right)\bigr]
    \\
    &\le r_N(a) + \frac{NL\delta^2}{c} = r_N(a) + \frac{N\bigl(\delta^2 + c'(1 - \delta)\bigr)}{c} .
\end{align*}

\medskip
If $\kappa$ satisfies \eqref{eq:normfactor}, the two bounds give, for every $\delta \in (0, c'/2]$,
\begin{align*}
    \kappa \ge \frac{2N\bigl(c' - c'\delta + \delta^2\bigr)(1 - \delta^2)^{N-1}}{r_N(a) + N\bigl(\delta^2 + c'(1 - \delta)\bigr)/c} .
\end{align*}
Letting $\delta \to 0$, and using $c'/c = 1/a$ and $c'a = c$, gives
\begin{align*}
    \kappa \ge \frac{2Nc'}{r_N(a) + N/a} = \frac{2cN}{N + a\,r_N(a)} = \lambda_N(c) .
\end{align*}
Finally, the Cauchy--Schwarz inequality gives $r_N(a) \le \E[(\sum_i \varepsilon_i\beta_i)^2]^{1/2} = \sqrt{N/a}$, so that $\lambda_N(c) \ge 2c/(1 + \sqrt{a/N})$, which tends to $2c$. With $c \vee 1 \le \kappa_N(c) \le 2c \vee 1$, this gives the limit $2c \vee 1$. For $c = 1$ and $N = 2$, $r_2(1) = \E[|\varepsilon_1 + \varepsilon_2|] = 1$ and $\lambda_2(1) = 4/3$.
\end{proof}

\end{document}